\documentclass[reqno,11pt]{amsart}
\usepackage{amssymb,amsmath,amsthm,mathtools}
\usepackage{color}
\usepackage{hyperref}
\allowdisplaybreaks[4]
\let\pa=\partial
\let\ve=\varepsilon
\def\R{\mathbb{R}}
\def\Hd{{\mathcal H}^{d-1}}
\def\Id{{\rm Id}}
\def\mres{\mathbin{\llcorner}}
\def\cA{{\mathcal A}}
\def\cB{{\mathcal B}}
\def\cD{{\mathcal D}_\ve}
\def\cE{{\mathcal E}_\ve}
\def\cF{{\mathcal F}}
\def\cL{{\mathcal L}_\ve}
\def\cP{{\mathcal P}}
\def\cT{{\mathcal T}}
\def\cX{{\mathcal X}_\ve}
\newcommand{\Div}{\operatorname{div}}
\newcommand{\mean}[1]{\langle #1\rangle_\Omega}
\newcommand{\step}[2]{\smallskip\noindent{\bf Step #1.}\ {\it #2}.\enspace}
\DeclareMathOperator{\sgn}{sgn}
\DeclareMathOperator{\Lip}{Lip}
\DeclareMathOperator{\Ric}{Ric}
\DeclareMathOperator{\Op}{Op}
\DeclareMathOperator{\supp}{supp}
\DeclareMathOperator{\dist}{dist}

\numberwithin{equation}{section}
\newtheorem{theorem}{Theorem}[section]
\newtheorem{lemma}[theorem]{Lemma}
\newtheorem{proposition}[theorem]{Proposition}
\newtheorem{corollary}[theorem]{Corollary}
\theoremstyle{remark}
\newtheorem{remark}[theorem]{Remark}

\begin{document}

\title[Sharp phase convergence for Cahn--Hilliard]{Sharp phase convergence and the initial chemical layer in the Cahn--Hilliard limit}

\begin{abstract}
We consider the sharp interface limit of the Cahn--Hilliard equation with constant mobility in any dimension $d\geq2$, near a smooth interior solution of the Mullins--Sekerka flow. Let $\ve$ be the interface thickness, and $F_\ve$ and $F_*$ be the diffuse and sharp energies. We prove that, uniformly in time, the $L^1$ distance between the phase $u_\ve$ and the sharp phase $U$ is bounded by $C\big(\ve+\|u_\ve(0)-U(0)\|_{L^1}+|F_\ve(u_\ve(0))-F_*(0)|\big)$. In particular, for the centered equilibrium profile, the convergence rate is $\ve$ for the phase and $\ve^{1/2}$ for the chemical potential in $L^2_tH^1_x$, and both rates are optimal. We also study the initial chemical layer: on the timescale $t=\ve\theta$, the difference of the chemical potentials converges to a solution of the heat equation in the two initial phases, which vanishes on the initial interface. The proof is based on a relative entropy optimized over Lipschitz displacements and on harmonic tests of the conservation law. For the chemical potential, we introduce a corrected dissipation and a backward surface test.
\end{abstract}

\author{Huan Dong}
\address{School of Mathematical Sciences, Peking University, Beijing 100871, China}
\email{huandong@math.pku.edu.cn}
\maketitle

\section{Introduction}\label{sec:intro}
Phase separation in binary mixtures has attracted much attention in both analysis and applications. A classical diffuse interface model for it is the Cahn--Hilliard equation \cite{CH58}, which conserves the total mass. In this paper, we consider the Cahn--Hilliard equation with constant mobility
\begin{equation}\label{CH}
\left\{
\begin{aligned}
&\pa_tu_\ve=\Delta\mu_\ve,\quad \mu_\ve=-\ve\Delta u_\ve+\ve^{-1}W'(u_\ve) &&\text{in }\Omega\times(0,T),\\
&\pa_\nu u_\ve=\pa_\nu\mu_\ve=0 &&\text{on }\pa\Omega\times(0,T),
\end{aligned}
\right.
\end{equation}
where $\Omega\subset\R^d$ $(d\geq2)$ is a bounded connected domain with smooth boundary, $u_\ve$ is the phase, $\mu_\ve$ is the chemical potential, $\ve>0$ is the interface thickness, $T>0$, and $W$ is the double-well potential
\begin{align}\label{W}
W(s)=\frac14(s^2-1)^2,\quad W'(s)=s^3-s.
\end{align}
The equation \eqref{CH} can be regarded as the gradient flow of the energy $F_\ve$ in the $H^{-1}$ metric, where
\begin{align}\label{F}
F_\ve(u)=\int_\Omega\Big(\frac\ve2|\nabla u|^2+\frac1\ve W(u)\Big) dx,\quad
c_0=\int_{-1}^1\sqrt{2W(s)} ds=\frac{2\sqrt2}{3},\quad \sigma=\frac{c_0}{2}.
\end{align}
Here $c_0$ is the surface tension.

When $\ve\to0$, the domain $\Omega$ separates into two regions where $u_\ve$ tends to $\pm1$, respectively, and the interface between these two regions evolves by the Mullins--Sekerka flow \cite{MS63}. This asymptotic behavior is referred to as the sharp interface limit. More precisely, let $\Gamma_t=\pa\Omega_t^-\Subset\Omega$, $t\in[0,T]$, be smooth closed hypersurfaces, uniformly separated from $\pa\Omega$, and let $\Omega_t^+=\Omega\setminus\overline{\Omega_t^-}$ be the exterior phase. Let $d_\Gamma$ be the signed distance to $\Gamma_t$, positive in $\Omega_t^+$. We denote
\begin{align}\label{U}
U=\mathbf 1_{\Omega_t^+}-\mathbf 1_{\Omega_t^-},\quad n=\nabla d_\Gamma\ \text{ on }\Gamma_t,\quad H=-\Div n.
\end{align}
Then $n$ is the unit normal of $\Gamma_t$ pointing into $\Omega_t^+$, and $H$ is the mean curvature of $\Gamma_t$. For example, if $\Omega_t^-=B_R(x_0)$, then $H=-(d-1)/R$ on $\Gamma_t$. The sharp interface limit system of \eqref{CH} reads
\begin{equation}\label{MS}
\left\{
\begin{aligned}
&\Delta\bar\mu=0 &&\text{in }\Omega_t^\pm,\\
&\pa_\nu\bar\mu=0 &&\text{on }\pa\Omega,\\
&\bar\mu^+=\bar\mu^-=\sigma H,\quad V=-\frac12[\pa_n\bar\mu] &&\text{on }\Gamma_t,
\end{aligned}
\right.
\end{equation}
where $V$ is the normal velocity of $\Gamma_t$ in the direction of $n$, $\bar\mu^\pm$ are the traces of $\bar\mu$ on $\Gamma_t$ from $\Omega_t^\pm$, and for $f$ smooth up to $\Gamma_t$ from both sides,
$$
[f]=f^+-f^-\quad\text{on }\Gamma_t.
$$ System \eqref{MS} is a free boundary problem: $\bar\mu$ is harmonic in the two phases; on $\Gamma_t$, the trace of $\bar\mu$ is proportional to the mean curvature, and the jump of $\pa_n\bar\mu$ gives the normal velocity.

For a smooth solution of \eqref{MS}, in the sense of distributions, we have
\begin{align}\label{dtU}
\pa_tU=-2V\,\Hd\mres\Gamma_t=\Delta_N\bar\mu,
\end{align}
where $\Delta_N$ is the Neumann Laplacian, i.e.,
$$
\langle\Delta_Na,\phi\rangle=-\int_\Omega\nabla a\cdot\nabla\phi dx,\quad a,\phi\in H^1(\Omega).
$$
Let $F_*(t)=c_0\Hd(\Gamma_t)$ be the sharp energy. By the first variation of the area and integration by parts in the two phases, one has
\begin{align*}
F_*'&=-c_0\int_{\Gamma_t}HV dS=-2\int_{\Gamma_t}\bar\mu V dS,\\
\int_\Omega|\nabla\bar\mu|^2 dx&=-\int_{\Gamma_t}\bar\mu\,[\pa_n\bar\mu] dS=2\int_{\Gamma_t}\bar\mu V dS.
\end{align*}
Thus, we have
\begin{align}\label{sharpEI}
F_*(t)+\int_0^t\|\nabla\bar\mu(s)\|_{L^2}^2 ds=F_*(0).
\end{align}
In this paper, we aim to give the sharp convergence rates from \eqref{CH} to \eqref{MS}, and to describe how the initial chemical potential relaxes.

\subsection{Background and related results}\label{subsec:previous}
The sharp interface limit of \eqref{CH} has been extensively studied. Pego \cite{Pego} derived the Mullins--Sekerka flow formally by matched asymptotic expansions. For a smooth solution of the Mullins--Sekerka flow, Alikakos--Bates--Chen \cite{ABC} rigorously justified the limit by approximate solutions of high order and the spectral estimates in \cite{AF,Chen94}. The radially symmetric case was studied in \cite{Stoth}. We also refer to \cite{CCO} for approximate solutions built from corrections to the Mullins--Sekerka motion. For a generalized Cahn--Hilliard equation, Antonopoulou--Karali--Orlandi \cite[Theorem~2.7]{AKO} compared the solution with a Hilbert expansion with the same initial data. For initial data with bounded energy, Chen \cite{Chen} developed a global compactness theory. Le \cite{Le} studied the limit by a $\Gamma$-convergence approach to gradient flows, and Kroemer--Laux \cite{KL22} studied the Hele--Shaw limit with disparate mobilities.

The sharp interface limit has also been studied for vector-valued phase transition problems. For the matrix-valued Allen--Cahn equation, Fei--Lin--Wang--Zhang \cite{FLWZ} proved, by matched asymptotic expansions and a spectral lower bound for the linearized operator, that the sharp interface limit is a two-phase flow: the interface evolves by mean curvature flow, and in the two bulk regions the solution follows the harmonic map heat flow into the two connected components of the orthogonal group. This solves the Keller--Rubinstein--Sternberg problem in this setting. Dong--Wang \cite{DW} proved the corresponding limit for a vector-valued Allen--Cahn equation, where the bulk flow takes values in a sphere. For the isotropic--nematic phase transition of liquid crystals, Fei--Wang--Zhang--Zhang \cite{FWZZ} justified the sharp interface limit of the Landau--de Gennes flow with isotropic elasticity; for anisotropic elasticity, we refer to Dong--Ren--Wang \cite{DRW} and Lin--Wang--Zhang \cite{LWZ}.

Several methods have been developed for sharp interface limits. The matched asymptotic expansion gives the formal derivation in \cite{Pego}. Together with a spectral lower bound for the linearized operator, it also gives the rigorous justification in \cite{ABC,FLWZ,FWZZ}. Compactness arguments and weak formulations of the limit problem are used in \cite{Chen,Le}. In 2020, Fischer--Laux--Simon \cite{FLS} introduced the relative entropy (or modified energy) method for the Allen--Cahn equation (see also \cite{LaSi} for the multiphase case under an energy convergence assumption). In this method, a convergence rate is obtained by differentiating a calibrated surface energy, and neither the comparison principle nor spectral estimates are needed. Since then, this method has been successfully applied to various models, such as the Allen--Cahn equation with boundary contact energy \cite{HM}, the vectorial Allen--Cahn equation \cite{FM}, the nonlocal Allen--Cahn equation with volume constraint \cite{KL} and a Navier--Stokes/Allen--Cahn system \cite{HLiu}. It is also used to prove the weak--strong uniqueness for free boundary problems \cite{FH,FHLS20}. Particularly, for the Mullins--Sekerka flow, Fischer--Hensel--Laux--Simon \cite{FHLS} proved the weak--strong uniqueness in dimensions $d=2,3$, where the harmonic potentials of two different interfaces are compared through an auxiliary potential adapted to the weak interface. We also refer to \cite{HS} for weak solutions of the Mullins--Sekerka flow as a Hilbert space gradient flow. For classical and weak solutions of the Mullins--Sekerka problem, we refer to \cite{CHY,ES} and \cite{Roeger}, respectively.

In this paper, we use the relative entropy method. The reason is that the initial relative energy is small for all initial data whose phases and energies converge; see \eqref{Ieps}. We compare an energy solution of \eqref{CH} with a smooth solution of \eqref{MS}, and make no claim on uniqueness among varifold solutions.

\subsection{Energy solutions}\label{subsec:energy-solutions}
We denote
\begin{align*}
D(a)=\int_\Omega|\nabla a|^2 dx,\quad \mean{a}=\frac1{|\Omega|}\int_\Omega a dx,
\end{align*}
and
$$
X=H^1(\Omega)\cap L^4(\Omega),\quad \|a\|_X=\|a\|_{H^1}+\|a\|_{L^4}.
$$
A pair $(u_\ve,\mu_\ve)$ is called an {\it energy solution} of \eqref{CH} if
\begin{align*}
u_\ve\in C([0,T];L^2(\Omega))\cap L^\infty(0,T;X)\cap H^1(0,T;H^1(\Omega)'),\quad \mu_\ve\in L^2(0,T;H^1(\Omega)),
\end{align*}
for a.e.\ $t\in(0,T)$,
\begin{align}\label{weak}
\pa_tu_\ve=\Delta_N\mu_\ve\ \text{ in }H^1(\Omega)',\quad
\int_\Omega\mu_\ve\phi dx=\ve\int_\Omega\nabla u_\ve\cdot\nabla\phi dx+\frac1\ve\int_\Omega W'(u_\ve)\phi dx\quad(\phi\in X),
\end{align}
and the energy inequality holds on every subinterval:
\begin{align}\label{EI}
F_\ve(u_\ve(t))+\int_{t'}^{t}D(\mu_\ve(r)) dr\leq F_\ve(u_\ve(t')),\quad 0\leq t'\leq t\leq T.
\end{align}
We call the second identity in \eqref{weak} the chemical relation, and always take the continuous representative of $u_\ve$, so that $u_\ve(t)\in X$ for every $t$. It is proved in Proposition~\ref{prop:B} that for every initial datum in $X$, there exists a unique energy solution and \eqref{EI} holds with equality. Moreover, testing the chemical relation with a truncation of $u_\ve^3$, one has for fixed $\ve$ that
\begin{align*}
u_\ve^3\in L^2(\Omega\times(0,T)),\quad u_\ve\in L^2(0,T;H^2(\Omega)),
\end{align*}
which justifies the stress identity in every dimension. We remark that no bound on these higher norms uniform in $\ve$ is used in this paper.

\subsection{The reference solution and the calibration}\label{subsec:calibration}
Throughout this paper, we impose the following assumptions on the reference solution $(\Gamma_t,\bar\mu)$ of \eqref{MS}:
\begin{itemize}
\item for $t\in[0,T]$, the interface $\Gamma_t$ is nonempty and smooth (possibly with several components), and $\Omega_t^-\Subset\Omega$;
\item $\bar\mu$ is continuous and piecewise smooth in space-time, smooth up to $\Gamma_t$ from each side, and
$$
\bar\mu,\ \nabla\bar\mu,\ \pa_t\bar\mu\in L^\infty.
$$
\end{itemize}
In particular, only the derivatives of $\bar\mu$ jump across $\Gamma_t$, so $\pa_t\bar\mu$ has no Dirac mass on the interface.

For convenience, we denote
$$
s=d_\Gamma,\quad N_r(t)=\{|s|<r\},\quad \tau=\min\{|s|,1\}.
$$
Let $0<b<1/6$ be such that $N_{6b}(t)\Subset\Omega$ lies in a uniform tubular neighborhood of $\Gamma_t$. Let $M=\Gamma_0$, and $Y_t\colon M\to\Gamma_t$ be the normal parametrization with $\pa_tY_t=Vn$. In the tube, we use the coordinates
\begin{align}\label{coords}
X_t(y,s)=Y_t(y)+s\,n(Y_t(y),t),\quad dx=j(y,t)\,J(y,s,t) dS_0(y) ds,
\end{align}
where $j$ is the surface Jacobian of $Y_t$, and $J=\det(\Id+sD_\Gamma n)$ on the tangent space at $Y_t(y)$. Differentiating
$$
n(Y_t(y),t)\cdot\pa_{y_i}Y_t(y)=0,\quad |n|^2=1
$$
in $t$ at fixed $y$ and using $\pa_tY_t=Vn$, we get
$$
\pa_t(n\circ Y_t)=-(\nabla_\Gamma V)\circ Y_t.
$$
Then we can choose a smooth velocity field $\cB$ supported in $N_{4b}$ such that
\begin{align}\label{B}
\cB(X_t(y,s),t)=\pa_tX_t(y,s)=Vn-s\nabla_\Gamma V\qquad(|s|\leq 3b).
\end{align}
In this tube, the flow of $\cB$ preserves the labels $(y,s)$, and thus
\begin{align*}
\pa^\bullet U=0\quad\text{in the sense of distributions},\quad \pa^\bullet=\pa_t+\cB\cdot\nabla.
\end{align*}

Next, we recall the surface calibration of \cite[eqs.~(6), (9), (10)]{FLS}, with the orientation in \eqref{U}. Let $\eta\in C_c^\infty((-4b,4b))$ satisfy
\begin{align*}
0\leq\eta\leq1,\quad \eta\geq\frac12\ \text{ on }[-2b,2b],\quad \eta(0)=1,\quad \eta'(0)=0,\quad 1-\eta(s)\geq c\min\{s^2,1\}.
\end{align*}
We define
\begin{align}\label{xi}
\xi(X_t(y,s),t)=\eta(s)\,n(Y_t(y),t),\quad \psi(r)=\int_{-1}^r\sqrt{2W(r')} dr',
\end{align}
where $\xi$ is extended by zero. On $\Gamma_t$, we have $\Div\xi=\eta'(0)+\eta(0)\Div n=-H$. The additive constant in $\psi$ does not affect $\nabla\psi(u)$, and we keep the normalization of the surface tension in \eqref{F}. We also fix a smooth cutoff $0\leq\chi\leq1$ supported in $(-2b,2b)$ with $\chi=1$ on $[-b,b]$. For $u\in X$, we define the calibrated energy and the error functional by
\begin{align}
G&=\mathcal G_\ve(u\,|\,\Gamma_t)=F_\ve(u)-\int_\Omega\xi\cdot\nabla\psi(u) dx,\label{G}\\
\cX(t,u)&=G+\int_\Omega\tau|u-U| dx+\ve.\label{X}
\end{align}
Since $|\xi|\leq1$, we have the pointwise inequality
$$
\xi\cdot\nabla\psi(u)\leq|\nabla\psi(u)|=\sqrt{2W(u)}\,|\nabla u|\leq\frac\ve2|\nabla u|^2+\frac1\ve W(u),
$$
which implies $G\geq0$. This inequality also underlies the $\Gamma$-convergence of $F_\ve$ to $c_0$ times the perimeter \cite{Modica,Sternberg}. For a solution $u_\ve$, we denote by
\begin{align*}
dF_\ve(t)=\Big(\frac\ve2|\nabla u_\ve|^2+\frac1\ve W(u_\ve)\Big) dx,\quad
T_\ve=\Big(\frac\ve2|\nabla u_\ve|^2+\frac1\ve W(u_\ve)\Big)\Id-\ve\nabla u_\ve\otimes\nabla u_\ve
\end{align*}
the energy measure and the diffuse stress.

\subsection{Statement of our main results}\label{subsec:main-results}
We now state the main results of this paper. Our first main result shows that all the errors are controlled by the initial relative energy.

\begin{theorem}\label{thm:main1}
Let $d\geq2$ and $M_0<\infty$, and assume that \eqref{MS} has a smooth solution as above. There exist $\eta_0>0$ and $C<\infty$ such that if $(u_\ve,\mu_\ve)$ is an energy solution of \eqref{CH} with
$$
F_\ve(u_\ve(0))\leq M_0,\quad I_\ve:=\cX(0,u_\ve(0))\leq\eta_0,
$$
then $e=u_\ve-U$ satisfies the following estimates:
\begin{align}
\sup_{0\leq t\leq T}\Big(\cX(t,u_\ve(t))+\|e(t)\|_{L^1}^2+\|e(t)\|_{L^2}^4+|F_\ve(u_\ve(t))-F_*(t)|^2\Big)&\leq CI_\ve,\label{T1-sup}\\
\|\mu_\ve-\bar\mu\|_{L^2L^2}&\leq CI_\ve^{1/2},\label{T1-mu}\\
\|\nabla(\mu_\ve-\bar\mu)\|_{L^2L^2}+\|\pa_te\|_{L^2(H^1)'}&\leq CI_\ve^{1/4}.\label{T1-grad}
\end{align}
Moreover, for all $\zeta\in C^1(\bar\Omega)$ and $\boldsymbol\zeta\in C^1(\bar\Omega;\R^{d\times d})$, it holds that
\begin{equation}\label{T1-measures}
\begin{aligned}
\sup_{0\leq t\leq T}\Big|\int_\Omega\zeta\,dF_\ve(t)-c_0\int_{\Gamma_t}\zeta dS\Big|&\leq CI_\ve^{1/2}\|\zeta\|_{C^1},\\
\sup_{0\leq t\leq T}\Big|\int_\Omega\boldsymbol\zeta:T_\ve dx-c_0\int_{\Gamma_t}\boldsymbol\zeta:(\Id-n\otimes n) dS\Big|&\leq CI_\ve^{1/2}\|\boldsymbol\zeta\|_{C^1}.
\end{aligned}
\end{equation}
In particular, as $I_\ve\to0$, the energy and stress measures converge against continuous tests, uniformly in time.
\end{theorem}

Theorem~\ref{thm:main1} allows initial displacements of order $I_\ve^{1/2}$. To keep track of the actual $L^1$ error of the initial data, we set
\begin{align}\label{Phi}
\Phi(r)=\frac{\psi(r)}{\sigma}-1,\quad Z(t)=\|u_\ve(t)-U(t)\|_{L^1},\quad J_\ve=I_\ve+Z(0).
\end{align}
Clearly, $\Phi(\pm1)=\pm1$, which is the normalization in \cite[Theorem~1]{FLS}. Our second main result gives the sharp phase convergence.

\begin{theorem}\label{thm:main2}
Under the assumptions of Theorem~\ref{thm:main1}, after decreasing $\eta_0$ if necessary, $e=u_\ve-U$ satisfies the following estimates for every $1\leq r\leq4$:
\begin{align}
\sup_{0\leq t\leq T}\big(\|e(t)\|_{L^r}^r+\|\Phi(u_\ve(t))-U(t)\|_{L^1}\big)&\leq C_rJ_\ve,\label{T2-phase}\\
\sup_{0\leq t\leq T}\Big|\int_\Omega\zeta\,dF_\ve(t)-c_0\int_{\Gamma_t}\zeta dS\Big|&\leq CJ_\ve\|\zeta\|_{C^1(\bar\Omega)}\qquad(\zeta\in C^1(\bar\Omega)),\label{T2-energy}\\
\|\mu_\ve-\bar\mu\|_{L^2H^1}+\|\pa_te\|_{L^2(H^1)'}&\leq CJ_\ve^{1/2}.\label{T2-mu}
\end{align}
Moreover, the following lower bound holds at every time:
\begin{align}\label{T2-lower}
\inf_{0\leq t\leq T}\min\big\{\|e(t)\|_{L^r}^r,\ \|\Phi(u_\ve(t))-U(t)\|_{L^1}\big\}\geq c_r\ve.
\end{align}
\end{theorem}

With the help of Theorem~\ref{thm:main2} and the analysis of the initial chemical layer in Section~\ref{sec:layer}, we obtain the following sharp rates for the centered profile.

\begin{corollary}\label{cor:centered}
Let the initial data be given by
\begin{align}\label{centered}
u_\ve(0)=\chi(s)\tanh\big(s/(\sqrt2\ve)\big)+(1-\chi(s))U(0),\quad s=d_{\Gamma_0}.
\end{align}
Then for every $1\leq r\leq4$, uniformly for $0\leq t\leq T$,
\begin{align}\label{C3-phase}
\|u_\ve(t)-U(t)\|_{L^r}^r\simeq\ve,\quad \|\Phi(u_\ve(t))-U(t)\|_{L^1}\simeq\ve,
\end{align}
and for fixed $T>0$,
\begin{align}
\sup_{0\leq t\leq T}|F_\ve(u_\ve(t))-F_*(t)|&\simeq\ve,\label{C3-energy}\\
\|\mu_\ve-\bar\mu\|_{L^2L^2}\simeq\|\nabla(\mu_\ve-\bar\mu)\|_{L^2L^2}\simeq\|\pa_te\|_{L^2(H^1)'}&\simeq\ve^{1/2},\label{C3-mu}
\end{align}
where the implicit constants are independent of $\ve$. These conclusions also hold for stationary reference solutions.
\end{corollary}

We give some remarks on the main results.

\begin{remark}
(i) In terms of $v_\ve=-\mu_\ve$, the limiting Hele--Shaw variable is $v=-\bar\mu$, which is harmonic in both phases, satisfies $\pa_\nu v=0$ on $\pa\Omega$, and
$$
v^\pm=-\sigma H,\quad V=\frac12[\pa_nv]\quad\text{on }\Gamma_t.
$$
Note that we assume neither equal initial masses nor a bound on the initial chemical potential.

(ii) The initial error satisfies
\begin{align}\label{Ieps}
I_\ve\leq C\big(\ve+|F_\ve(u_\ve(0))-F_*(0)|+\|u_\ve(0)-U(0)\|_{L^1}\big).
\end{align}
Indeed, it is easy to check that
\begin{align*}
F_*=-\int_\Omega\psi(U)\Div\xi dx,\quad |\psi(r)-\psi(\sgn r)|\leq CW(r),\quad |\sgn u-U|\leq2|u-U|,
\end{align*}
where the bound of $|\psi(r)-\psi(\sgn r)|$ follows by integrating from the nearer well. Integrating by parts in \eqref{G}, we get \eqref{Ieps}. In particular, we have qualitative convergence as long as the initial phases and energies converge.

(iii) If the energy is bounded, we have
\begin{align}\label{Jeps}
J_\ve\simeq\ve+\|u_\ve(0)-U(0)\|_{L^1}+|F_\ve(u_\ve(0))-F_*(0)|.
\end{align}
The upper bound is just \eqref{Ieps}. To get the lower bound, we integrate by parts in \eqref{G} again and find
\begin{align*}
|F_\ve(u)-F_*|\leq G+C\|\psi(u)-\psi(U)\|_{L^1}\leq G+C\big(\ve+\|u-U\|_{L^1}\big).
\end{align*}
By \eqref{Jeps}, the rate in Theorem~\ref{thm:main2} is equivalent to $\ve$ plus the initial errors in phase and energy.

(iv) Let $q(z)=\tanh(z/\sqrt2)$, which satisfies $q'=\sqrt{2W(q)}$. For the data \eqref{centered}, we take $s=\ve z$. Using the exponential tails of $q$ and $1-\eta(s)=O(s^2)$, we get
\begin{align*}
G(0)+\int_\Omega\tau|e(0)| dx=O(\ve^2),\quad Z(0)=O(\ve),\quad I_\ve=\ve+O(\ve^2),\quad J_\ve=O(\ve).
\end{align*}
Then \eqref{C3-phase} and all the upper bounds in Corollary~\ref{cor:centered} follow from Theorem~\ref{thm:main2}. The matching lower bounds for the energy and the chemical potential will be proved in Section~\ref{sec:layer}.

(v) In Proposition~\ref{prop:displaced}, we consider the larger class $I_\ve=O(\ve)$, which allows initial displacements of order $\ve^{1/2}$.
\end{remark}

\subsection{Main difficulties and key ideas}\label{subsec:ideas}
The proof of our main results consists of three steps: first, we derive a differential inequality for a relative entropy, which gives Theorem~\ref{thm:main1}; second, we test the conservation law with harmonic functions, which gives Theorem~\ref{thm:main2}; and finally, we analyze the initial chemical layer, which gives the matching lower bounds in Corollary~\ref{cor:centered}. In each step, we encounter new difficulties.

In the first step, as in \cite{FLS}, we differentiate a calibrated energy along the flow. The new difficulty comes from the chemical potential: if the interface is displaced by a distance $h$, the squared $L^2$ distance between the potential gradients can be of order $|h|$, while the geometric relative energy of a smooth displacement is of order $h^2$. A key point in this step is to compensate the jump of the normal derivative of $\bar\mu$ on $\Gamma_t$ by the term $e\cB$. More precisely, we prove in Section~\ref{sec:entropy} that
$$
\int_0^T\|\nabla(\mu_\ve-\bar\mu)+e\cB\|_{L^2}^2 dt\leq CI_\ve.
$$
Another key point in the first step is the choice of the relative entropy. Integrating along the normals, we obtain a height $h$ on $M$ with
\begin{align*}
|\nabla_Mh|\leq f_2+f_1,\quad \|f_2\|_{L^2(M)}^2+\|f_1\|_{L^1(M)}\lesssim R,
\end{align*}
where $R$ is given in \eqref{R}. After a convolution at scale $R^{1/2}$, the $L^2(M)$ norm of $f_1$ is only bounded by $R^{1-\frac{d-1}4}$, which is larger than $R^{1/2}$ for $d\geq4$. For this reason, the relative entropy \eqref{Eeps} is defined by taking the maximum over all heights $g$ with
$$
\|g\|_{L^\infty}\leq b/4,\quad \Lip_M(g)\leq1.
$$
We will see from \eqref{active-loc} and Lemma~\ref{lem:grad} that any maximizer $g$ satisfies
$$
\|g-h\|_{L^1(M)}+\|\nabla_Mg\|_{L^2(M)}^2\lesssim R.
$$
Thus, the errors which are only small in $L^1$ always appear together with the factor $|\nabla_Mg|\leq1$. Moreover, the class of heights does not depend on $t$, so the maximum can be differentiated at a fixed maximizer (see Lemma~\ref{lem:envelope}).

The second step is also nontrivial. From $B\lesssim I_\ve$ (see \eqref{R} for $B$), one only gets $Z\lesssim I_\ve^{1/2}$, while $Z(0)=O(\ve)$ for centered data. To propagate the initial phase error, we test the conservation law $\pa_te=\Delta_N(\mu_\ve-\bar\mu)$ with harmonic functions. For a function $f$ on $\Gamma_t$, let $H_tf$ be its harmonic extension, and
$$
\Lambda_tf=\pa_n(H_tf)^--\pa_n(H_tf)^+.
$$
Then by Green's formula in the two phases, we have
\begin{align*}
\frac{d}{dt}\int_\Omega e\,H_tf dx=-\int_{\Gamma_t}(\mu_\ve-\bar\mu)\,\Lambda_tf dS+\int_\Omega e\,\pa_t(H_tf) dx.
\end{align*}
The surface term can be computed by the diffuse stress (see Lemma~\ref{lem:trace}). Its leading part is cancelled if $f$ approximately solves the backward equation
$$
\dot f+\frac\sigma2\Delta_\Gamma\Lambda_tf=0,
$$
where $\dot f$ is the time derivative along the normal motion of $\Gamma_t$; see Lemma~\ref{lem:backward}. In this argument, the diffuse interface need not be a graph.

Finally, we study the initial chemical layer. For the uncorrected equilibrium profile \eqref{centered}, one has $|\mu_\ve(0)|\leq Ce^{-c|s|/\ve}$ with $s=d_{\Gamma_0}$, while $\bar\mu(0)\not\equiv0$; see Section~\ref{sec:layer}. Thus these data are excluded by any comparison which needs close initial chemical potentials. On the timescale $t=\ve\theta$, we show that $(\mu_\ve-\bar\mu)(\ve\theta)$ converges to the solution $p$ of
$$
\pa_\theta p=2\Delta p\ \ \text{in }\Omega_0^\pm,\quad p=0\ \ \text{on }\Gamma_0,\quad \pa_\nu p=0\ \ \text{on }\pa\Omega,\quad p(0)=-\bar\mu(0);
$$
see Theorem~\ref{thm:layer}.

The paper is organized as follows. In Section~\ref{sec:entropy}, we derive the differential inequality for the relative entropy and prove Theorem~\ref{thm:main1}. Theorem~\ref{thm:main2} is proved in Section~\ref{sec:harmonic} by harmonic testing. In Section~\ref{sec:layer}, we study the initial chemical layer, which shows the sharpness of the main results. In Appendix~\ref{app:layers}, we examine two simpler comparison functionals. In Appendix~\ref{app:fixed}, we construct the energy solutions at fixed $\ve$.

\subsection{Notations}
\begin{itemize}
\item For $1\leq p\leq\infty$, $\|\cdot\|_{L^p}$ denotes the norm of $L^p(\Omega)$, and we write
\begin{align*}
\|f\|_{L^qL^p}=\|f\|_{L^q(0,T;L^p(\Omega))},\quad \|f\|_{L^2H^1}=\|f\|_{L^2(0,T;H^1(\Omega))},\quad \|f\|_{L^2(H^1)'}=\|f\|_{L^2(0,T;H^1(\Omega)')}.
\end{align*}
\item $\Hd$ is the $(d-1)$-dimensional Hausdorff measure, and $dS$ and $dS_0$ are the surface measures on $\Gamma_t$ and $M$, respectively.
\item We denote by $C$ and $c$ constants depending only on the reference solution on $[0,T]$, the dimension, the domain, the fixed cutoffs and the energy bound $M_0$, which may be different from line to line. We write $f\lesssim g$ if $f\leq Cg$, and $f\simeq g$ if $f\lesssim g$ and $g\lesssim f$.
\end{itemize}

\section{Relative entropy and the differential inequality}\label{sec:entropy}
In this section, we prove Theorem~\ref{thm:main1} and the differential inequality of Theorem~\ref{thm:diff}.

\subsection{Basic estimates}\label{subsec:basic}
Fix $t\in[0,T]$ and $0<\ve\leq1$. Let $u\in X$ with $F_\ve(u)\leq M_0$, and let
$$
e=u-U,\quad Z=\|u-U\|_{L^1},\quad z_0=\sgn u\quad(\sgn0=1),
$$
and
\begin{align}\label{R}
B=\int_\Omega\tau|z_0-U| dx,\quad R=G+B+\ve.
\end{align}
We use $R$ only for spatial estimates. We also set
\begin{align*}
a_1=\ve^{1/2}|\nabla u|,\quad a_2=\ve^{-1/2}\sqrt{2W(u)},\quad n_\ve=\frac{\nabla u}{|\nabla u|},
\end{align*}
where $n_\ve$ is an arbitrary unit vector if $\nabla u=0$. Then we have
\begin{align*}
\nabla\psi(u)=a_1a_2\,n_\ve,\quad \frac\ve2|\nabla u|^2+\frac1\ve W(u)=\frac12(a_1^2+a_2^2),\quad T_\ve=\frac12(a_1^2+a_2^2)\Id-a_1^2\,n_\ve\otimes n_\ve,
\end{align*}
and
\begin{align}\label{pointwise}
\frac12(a_1^2+a_2^2)-\xi\cdot\nabla\psi(u)=\frac12(a_1-a_2)^2+a_1a_2(1-\xi\cdot n_\ve).
\end{align}
Integrating \eqref{pointwise} and completing the square with $|\xi|\leq1$, we obtain
\begin{align}
&G=\frac12\int_\Omega(a_1-a_2)^2 dx+\int_\Omega a_1a_2(1-\xi\cdot n_\ve) dx,\label{Gsplit}\\
&\int_\Omega\big|\sqrt{2W(u)}-\ve\,\xi\cdot\nabla u\big|^2 dx\leq 2\ve G.\label{CS}
\end{align}
Notice that
\begin{align*}
\int_\Omega\xi\cdot\nabla u dx=-\int_\Omega u\Div\xi dx=O_{M_0}(1),\quad |u-z_0|\leq\sqrt2\sqrt{2W(u)},\quad |\psi(u)-\psi(z_0)|\leq CW(u).
\end{align*}
It follows from \eqref{CS} that
\begin{align}\label{wells}
\|u-z_0\|_{L^1}+\|\psi(u)-\sigma(u+1)\|_{L^1}\leq C\big(\sqrt{\ve G}+\ve\big),\quad \|u-z_0\|_{L^2}^2\leq 4M_0\ve.
\end{align}
In particular, we have
\begin{align}\label{Requiv}
C^{-1}R\leq\cX\leq CR,\quad Z+\|u-U\|_{L^2}^2\leq CR^{1/2}.
\end{align}
For the second inequality, we split at $|s|=r<b$ to get
$$
|\{z_0\neq U\}|\leq Cr+B/r.
$$
If $B^{1/2}<b$, we take $r=B^{1/2}$; otherwise, we use the bounded volume. The $L^2$ estimate follows from $|z_0-U|^2=2|z_0-U|$ and \eqref{wells}.

Notice that
\begin{align*}
1-\xi\cdot n_\ve\geq c_1\big(\tau^2+|n_\ve-\xi|^2\big),\quad a_1^2\leq2a_1a_2+(a_1-a_2)^2.
\end{align*}
Then we deduce from \eqref{Gsplit} that
\begin{align}\label{Gcontrol}
\int_\Omega\Big((a_1-a_2)^2+a_1^2\big(\tau^2+|n_\ve-\xi|^2\big)\Big) dx\leq CG,
\end{align}
which along with the Cauchy--Schwarz inequality gives
\begin{align}\label{Tapprox}
\Big\|T_\ve-\frac12(a_1^2+a_2^2)(\Id-\xi\otimes\xi)\Big\|_{L^1}\leq C\int_\Omega\Big(a_1^2|n_\ve-\xi|+(a_1+a_2)|a_1-a_2|\Big) dx\leq CG^{1/2}.
\end{align}

Now we show that $t\mapsto\cX(t,u_\ve(t))$ is continuous along energy solutions. By Proposition~\ref{prop:B}, $F_\ve(u_\ve(t))$ is continuous in $t$. For the calibration term, we have
\begin{align}\label{xipsi}
\int_\Omega\xi\cdot\nabla\psi(u) dx=-\int_\Omega\psi(u)\Div\xi dx.
\end{align}
Since $u_\ve\in C([0,T];L^2(\Omega))\cap L^\infty(0,T;L^4(\Omega))\subset C([0,T];L^3(\Omega))$ and
$$
|\psi(a)-\psi(b)|\leq C(1+a^2+b^2)|a-b|,
$$
the right-hand side of \eqref{xipsi} is continuous in $t$.

\subsection{The relative entropy}\label{subsec:rel-entropy}
On $M$, we use the initial metric, the area measure $dS_0$ and the intrinsic distance on each component. Let
$$
\cA=\{g\in C(M):\ \|g\|_{L^\infty}\leq b/4,\ \Lip_M(g)\leq1\},
$$
which is a compact convex subset of $C(M)$. We write $V(y,t)=V(Y_t(y),t)$ and
\begin{align*}
\delta=\ve^{1/2},\quad \phi_\ve(s)=(s^2+\ve^2)^{1/2},\quad w(y,s)=S_\delta\big[j(\cdot)J(\cdot,s)e(\cdot,s)\big](y),
\end{align*}
where $S_\delta$ is given by Lemma~\ref{lem:smooth} (for small $\ve$), and $S_\delta^*$ is its adjoint in $L^2(M,dS_0)$. Both of them act only in $y$. For $\lambda,A>0$ fixed later and $g\in\cA$, we define
\begin{align}
L_g(y,s)&=\chi(s)\Big[\lambda g(y)+V(y)\big(\phi_\ve(s)-\phi_\ve(s-g(y))\big)\Big],\label{Lg}\\
K_g(X_t(y,s),t)&=\bar\mu(X_t(y,s),t)+(S_\delta^*L_g)(y,s),\quad K_g=\bar\mu\ \text{ off }N_{2b},\label{Kg}\\
C_g(t)&=\int_Mj\Big[\lambda g^2-2V\int_0^g(\phi_\ve(r)-\ve) dr\Big] dS_0,\label{Cg}\\
\cP_g(t,e)&=\int_\Omega eK_g dx+C_g(t),\quad E_g(t,u)=F_\ve(u)-F_*(t)-\cP_g(t,e)+A\ve.\label{Pg}
\end{align}
The relative entropy is defined as
\begin{align}\label{Eeps}
\cE(t,u)=\max_{g\in\cA}E_g(t,u).
\end{align}
We say that $g$ is {\it active} if it minimizes $g\mapsto\cP_g(t,e)$ on $\cA$. As the pairing is continuous in $g$ for the uniform norm and $\cA$ is compact, there exists an active height. Now we explain the choice of $K_g$ and $C_g$. In the coordinates \eqref{coords}, one has $U=\sgn s$ and $[\pa_n\bar\mu]=-2V$, so $\pa_n(\bar\mu+V|s|)$ does not jump. Since $\phi_\ve(s)\approx|s|$, for $\chi=1$ and without $S_\delta^*$, we have
$$
K_g\approx\bar\mu+V|s|-V|s-g|+\lambda g,
$$
whose kink lies on $\{s=g\}$. The term $\lambda g$ and the term $\lambda g^2$ in \eqref{Cg} make $\cP_g$ coercive in $g$; see Section~\ref{subsec:coercivity}.

Let $L_r$ be the function in \eqref{Lg} with constant height $r$. As $S_\delta^*$ is the adjoint of $S_\delta$, $\cP_g$ can be rewritten as
\begin{equation}\label{PgF}
\begin{aligned}
\cP_g(t,e)&=\int_\Omega e\bar\mu dx+\int_M\cF(y,g(y)) dS_0,\\
\cF(y,r)&=j\Big[\lambda r^2-2V\int_0^r(\phi_\ve(r')-\ve) dr'\Big]+\int_{-2b}^{2b}w(y,s)L_r(y,s) ds.
\end{aligned}
\end{equation}
For $h\in\cA$, let $U_h(y,s)=\sgn(s-h(y))$ and $w_h=j(U_h-U)$. For the profile $U_h$, direct calculation shows that
\begin{align*}
\pa_r\int_{-2b}^{2b}w_hL_r ds\Big|_{r=h}&=-2j\int_0^h\big(\lambda+V\phi_\ve'(s-h)\big) ds\\
&=-2j\big(\lambda h-V(\phi_\ve(h)-\ve)\big),
\end{align*}
and this is cancelled by the $r$-derivative of the first term in $\cF$. Moreover, by the lower bound \eqref{dra-h}, for $\lambda$ large, $r=h(y)$ is the unique minimizer of $\cF(y,\cdot)$ with $w=w_h$. For the solution itself, it is enough that it is close to such profiles in an integrated $L^1$ sense.

\begin{theorem}\label{thm:diff}
Let $d\geq2$ and $M_0<\infty$. There exist $\lambda$, $A$ and constants $\delta_*,c,C>0$ with the following properties. Whenever $F_\ve(u)\leq M_0$ and $\cX(t,u)\leq\delta_*$, we have
\begin{align}\label{coerc}
c\,\cX(t,u)\leq\cE(t,u)\leq C\,\cX(t,u).
\end{align}
For $\ve$ sufficiently small and energy solutions with this energy bound, the function $t\mapsto\cE(t,u_\ve(t))$ is absolutely continuous. Moreover, for a.e.\ $t$ with $\cX(t,u_\ve(t))\leq\delta_*$, we have
\begin{align}
\cE'+c\,\cD&\leq C\,\cE,\label{diffineq}\\
\cD&:=\|\mu_\ve-\bar\mu\|_{L^2}^2+\|\nabla(\mu_\ve-\bar\mu)+e\cB\|_{L^2}^2,\label{Deps}
\end{align}
and, at the same times, for every active $g$,
\begin{align}\label{diffineq-g}
\cE'+c\,\|\mu_\ve-K_g\|_{H^1(\Omega)}^2\leq C\,\cE.
\end{align}
\end{theorem}

We give some remarks on Theorem~\ref{thm:diff}.

\begin{remark}
(i) On the strip between two nearby interfaces, the correction $e\cB$ cancels the leading change in the normal derivative of the sharp potential.

(ii) The quantity $\cD$ in \eqref{Deps} depends only on the solution and the reference solution. Thus, we do not need to select an active height when we integrate it in time.

(iii) The surface calibration in \eqref{G} is used to measure the initial error and to control the tilt, and the optimized pairing \eqref{Eeps} is used for the differential inequality. Two simpler choices are examined in Appendix~\ref{app:layers}, where we compute their initial derivatives.
\end{remark}

\subsection{Proof of Theorem~\ref{thm:main1}}\label{subsec:proof-main1}
Now we are in a position to prove Theorem~\ref{thm:main1} by admitting Theorem~\ref{thm:diff}.

\begin{proof}[Proof of Theorem~\ref{thm:main1}]
\step{1}{Proof of \eqref{T1-sup}}
Let $I_\ve<\delta_*/2$, and let
\begin{align*}
t_*=\sup\big\{t\in[0,T]:\ \cX(r,u_\ve(r))<\delta_*/2\ \text{ for all }r\in[0,t]\big\}.
\end{align*}
By the continuity of $t\mapsto\cX(t,u_\ve(t))$ and $F_\ve(u_\ve(t))\leq M_0$, Theorem~\ref{thm:diff} applies on $[0,t_*]$. Multiplying \eqref{diffineq} by $e^{-Ct}$ and integrating in time, we get by \eqref{coerc} that
\begin{align}\label{gronwall}
\sup_{0\leq t\leq t_*}\cX(t,u_\ve(t))+\int_0^{t_*}\cD(t) dt\leq C_TI_\ve.
\end{align}
If $I_\ve\leq\eta_0$ with $C_T\eta_0<\delta_*/2$, then $t_*=T$ by \eqref{gronwall} and continuity. Therefore, the phase estimates in \eqref{T1-sup} follow from \eqref{Requiv}. Moreover, by \eqref{wells}, we have
\begin{align*}
|F_\ve(u)-F_*|\leq G+\|\Div\xi\|_{L^\infty}\|\psi(u)-\psi(U)\|_{L^1}\leq C\big(G+\ve+\|u-U\|_{L^1}\big),
\end{align*}
which yields the energy estimate in \eqref{T1-sup}.

\step{2}{Proof of \eqref{T1-mu} and \eqref{T1-grad}}
It follows from \eqref{Deps} and \eqref{gronwall} that \eqref{T1-mu} holds and
\begin{align}\label{corrdiss}
\int_0^T\|\nabla(\mu_\ve-\bar\mu)+e\cB\|_{L^2}^2 dt\leq CI_\ve.
\end{align}
Thanks to \eqref{T1-sup}, we have
$$
\int_0^T\|e\cB\|_{L^2}^2 dt\leq CI_\ve^{1/2},
$$
which along with \eqref{corrdiss} gives the gradient bound in \eqref{T1-grad}. Then the bound of $\pa_te$ follows from $\pa_te=\Delta_N(\mu_\ve-\bar\mu)$.

\step{3}{Proof of \eqref{T1-measures}}
For every $\zeta\in C^1(\bar\Omega)$, we have
\begin{align*}
\Big|\int_\Omega\zeta\,\frac12(a_1^2+a_2^2) dx-c_0\int_{\Gamma_t}\zeta dS\Big|\leq\|\zeta\|_{L^\infty}G+\|\Div(\zeta\xi)\|_{L^\infty}\|\psi(u)-\psi(U)\|_{L^1}\leq C\|\zeta\|_{C^1}I_\ve^{1/2}.
\end{align*}
Then \eqref{T1-measures} follows by applying this estimate to the entries of $\boldsymbol\zeta(\Id-\xi\otimes\xi)$ and using \eqref{Tapprox}. The total variations are bounded, so the convergence against continuous space-time tests follows by approximation.
\end{proof}

Note that \eqref{gronwall} also holds on any interval $[t',T]$, with $I_\ve$ replaced by $\cX(t',u_\ve(t'))$ and with the same constants, since the coordinates on $M$ and the smoothing kernels are fixed.

We prove Theorem~\ref{thm:diff} in the rest of this section. The coercivity \eqref{coerc} follows from the spatial estimates in Lemmas~\ref{lem:columns}--\ref{lem:smooth}, and the active heights are estimated in Lemmas~\ref{lem:grad} and~\ref{lem:Kg}. The differential inequality is then a consequence of the stress identity (Lemmas~\ref{lem:firstvar} and~\ref{lem:bulk}) and Lemma~\ref{lem:envelope}, where the maximum is differentiated.

\subsection{Estimates on normal lines}\label{subsec:normal-lines}
We fix the time and omit it. On normal lines, we write $u(y,s)=u(X_t(y,s))$, and similarly for other functions. The norms $\|\cdot\|_{L^p(M)}$ are taken with respect to $dS_0$. In the tube, $j$, $J$, $j^{-1}$ and $J^{-1}$ are uniformly bounded. Let
\begin{align*}
I=(-2b,2b),\quad u_c=\max\{-1,\min\{1,u\}\},\quad z=\Phi(u_c)=\frac{\psi(u_c)}{\sigma}-1,
\end{align*}
and define the heights
\begin{align}\label{heights}
h_u(y)=-\frac12\int_I\chi(s)J(y,s)e(y,s) ds,\quad h_z(y)=-\frac12\int_I\chi(s)J(y,s)(z-U)(y,s) ds.
\end{align}

\begin{lemma}\label{lem:columns}
Assume that $F_\ve(u)\leq M_0$ and $0<\ve\leq1$. Then we have
\begin{align}
\Big\|\int_I|u-z| ds\Big\|_{L^2(M)}+\|h_u-h_z\|_{L^2(M)}&\leq C\big(\sqrt{\ve G}+\ve\big),\label{col1}\\
\Big\|\int_I|e| ds\Big\|_{L^2(M)}^2+\|h_u\|_{L^2(M)}^2&\leq CR,\label{col2}\\
\int_{N_b}\big|u-\sgn(s-h_u(y))\big| dx&\leq CR,\label{col3}
\end{align}
and there exist nonnegative functions $f_2,f_1$ on $M$ such that
\begin{align}\label{col4}
|\nabla_Mh_z|+\int_I|\nabla_Mz| ds\leq f_2+f_1,\quad \|f_2\|_{L^2(M)}^2+\|f_1\|_{L^1(M)}\leq CR.
\end{align}
Moreover, for every fixed $0<a<b$,
\begin{align}\label{Pa}
P_a:=\int_{\Omega\setminus N_a}|z_0-U| dx\leq Ca^{-2}Z^{1/d}R.
\end{align}
\end{lemma}

\begin{proof}
\step{1}{Proof of \eqref{col1} and \eqref{col2}}
For the quartic potential, we have
$$
|u-z|\leq C\sqrt{2W(u)},\quad 1-|z|=|z-z_0|\leq CW(u).
$$
Let $\beta(s)\geq0$ be a smooth cutoff with $\beta=1$ on $[-2b,2b]$ and $\supp\beta\subset(-3b,3b)$. On each normal line, we have $\xi\cdot\nabla u=\eta\,\pa_su$, and then
$$
\int\beta\,\xi\cdot\nabla u ds=-\int(\beta\eta)'u ds,
$$
which is bounded in $L^2(M)$ by the uniform $L^2(\Omega)$ bound on $u$. Using \eqref{CS} and the Cauchy--Schwarz inequality, we obtain
\begin{align*}
\Big\|\int_I|u-z| ds\Big\|_{L^2(M)}\lesssim\Big\|\int\beta\big(\sqrt{2W(u)}-\ve\,\xi\cdot\nabla u\big) ds\Big\|_{L^2(M)}+\ve\Big\|\int(\beta\eta)'u ds\Big\|_{L^2(M)}\lesssim\sqrt{\ve G}+\ve,
\end{align*}
which gives \eqref{col1}. Next, every function $0\leq w\leq2$ on $(-r,r)$ satisfies
\begin{align}\label{massmoment}
\Big(\int_{-r}^rw ds\Big)^2\leq C\int_{-r}^r|s|\,w ds.
\end{align}
In fact, let $\rho=\frac18\int_{-r}^rw ds$. Then by $w\leq2$, we have
\begin{align*}
\int_{\{|s|<\rho\}}w ds\leq4\rho,\quad \int_{-r}^r|s|\,w ds\geq\rho\int_{\{\rho\leq|s|<r\}}w ds\geq4\rho^2.
\end{align*}
Taking $w=|z_0-U|$ in \eqref{massmoment} on each normal line and using
$$
\int_\Omega|z-z_0| dx\leq C\ve,\quad |z-z_0|\leq1,
$$
we obtain \eqref{col2}.

\step{2}{Proof of \eqref{col4}}
Set
$$
q(y)=\int_I\big(|\nabla z|-\pa_sz\big) ds.
$$
In the tube, $\nabla z$ is parallel to $\nabla\psi(u)$, and
\begin{align*}
|\nabla z|-\eta\,\pa_sz\geq\frac12\big(|\nabla z|-\pa_sz\big),\quad \sigma|\nabla z|\leq|\nabla\psi(u)|.
\end{align*}
Thus, by the tilt part of $G$, we have
$$
\int_Mq dS_0\leq CG.
$$
Since $z$ is absolutely continuous on a.e.\ normal line, we have
$$
\int_I|\nabla z| ds\leq2+q,
$$
which along with $|\nabla_Mz|^2\leq C|\nabla z|\big(|\nabla z|-\pa_sz\big)$ and the Cauchy--Schwarz inequality implies
$$
\int_I|\nabla_Mz| ds\leq C\big(q^{1/2}+q\big).
$$
By \eqref{heights}, we also have
\begin{align*}
|\nabla_Mh_z|\leq C\int_I\big(|\nabla_Mz|+|z-U|\big) ds,\quad \Big\|\int_I|z-U| ds\Big\|_{L^2(M)}^2\leq CR.
\end{align*}
This proves \eqref{col4} with
$$
f_2=C\Big(q^{1/2}+\int_I|z-U| ds\Big),\quad f_1=Cq.
$$

\step{3}{Proof of \eqref{col3}}
Fix $0<r\leq b$. On each normal line, we set
\begin{align*}
h_r=\frac12\int_{-r}^r(U-z) ds,\quad \hat z(s)=\max_{-r\leq s'\leq s}z(s').
\end{align*}
It is easy to see that
\begin{align*}
0\leq\hat z-z\leq\int_{-r}^r(\pa_sz)_- ds\leq\frac q2,\quad \sgn\hat z=\sgn(s-\gamma)\ \text{ a.e.\ for some }\gamma\in[-r,r],
\end{align*}
and hence
\begin{align*}
2|\gamma-h_r|\leq\int_{-r}^r|z-\sgn(s-\gamma)| ds\leq\int_{-r}^r(1-|z|) ds+2rq.
\end{align*}
Then we change the threshold from $\gamma$ to $h_r$ and replace $z$ by $z_0$ to get, for $r\leq b$,
\begin{align}\label{threshold}
\int_{N_r}|z_0-\sgn(s-h_r)| dx\leq C(\ve+rG).
\end{align}
For $r=b$, thanks to $|J-1|\leq C|s|$ and $\chi=1$ on $[-b,b]$, we have
$$
\|h_z-h_b\|_{L^1(M)}\leq C(B+\ve),
$$
where the contribution from outside $N_b$ is included. Combining \eqref{col1} with \eqref{wells}, one has
$$
\|h_u-h_b\|_{L^1(M)}+\|u-z_0\|_{L^1}\leq CR.
$$
Combining these estimates with $\int_{-b}^b|\sgn(s-a)-\sgn(s-a')| ds\leq2|a-a'|$ for $a,a'\in\R$, we get \eqref{col3}.

\step{4}{Proof of \eqref{Pa}}
Let $\zeta$ be a cutoff with $\zeta=0$ on $N_{a/2}$, $\zeta=1$ outside $N_a$ and $|\nabla\zeta|\leq C/a$. Note that
\begin{align*}
|\zeta(z-U)|\geq1\ \text{ on }\{z_0\neq U\}\setminus N_a,\quad |\{z_0\neq U\}|\leq Z.
\end{align*}
Then H\"older's inequality and the Sobolev inequality in $W^{1,1}$ give
\begin{align*}
P_a\leq CZ^{1/d}\|\zeta(z-U)\|_{W^{1,1}(\Omega)}\leq Ca^{-2}Z^{1/d}(G+B+\ve).
\end{align*}
Here the term with $DU$ vanishes, and we used the following bounds, which follow from $1-|\xi|\geq ca^2$ outside $N_{a/2}$:
\begin{align*}
\int_{\Omega\setminus N_{a/2}}|\nabla z| dx\leq Ca^{-2}G,\quad \int_{\Omega\setminus N_{a/2}}|z-U| dx\leq C(a^{-1}B+\ve).
\end{align*}
\end{proof}

\subsection{A Lipschitz comparison height}\label{subsec:Lip-height}
The function $f_1$ in \eqref{col4} is only controlled in $L^1$. So we need to modify $h_z$ on a set of small measure.

\begin{lemma}\label{lem:Lip}
Assume the same conditions as in Lemma~\ref{lem:columns}. If $R$ is sufficiently small, then there exists $h\in\cA$ such that
\begin{align}\label{Lip1}
\|h\|_{H^1(M)}^2+\|h-h_u\|_{L^1(M)}+\int_{N_b}\big|u-\sgn(s-h(y))\big| dx\leq CR.
\end{align}
Moreover, it holds that
\begin{align}\label{Lip2}
\|h\|_{L^\infty}\leq CR^{1/(d+1)},\quad B\leq C\|h\|_{L^2(M)}^2+CR^{1+1/(6d)}.
\end{align}
\end{lemma}

\begin{proof}
Denote $w=h_z$. By \eqref{col1}, \eqref{col2} and \eqref{col4}, we have
\begin{align*}
\|w\|_{L^2(M)}^2\leq CR,\quad \|w-h_u\|_{L^2(M)}\leq CR,\quad |\nabla_Mw|\leq f_2+f_1.
\end{align*}

\step{1}{The pointwise Lipschitz bound}
For small $r_0>0$, let $\mathcal M$ be the maximal operator over geodesic balls of radius at most $4r_0$. Let $x,y$ be Lebesgue points with $r=\dist_M(x,y)<r_0$. By the $L^1$ Poincar\'e inequality on $B_{2^{-k}r}(x)$, $B_{2^{-k}r}(y)$ and $B_{2r}(x)$, and a telescoping sum of the averages, we have
\begin{align}\label{ptLip}
|w(x)-w(y)|\leq Cr\big(\mathcal M(|\nabla_Mw|)(x)+\mathcal M(|\nabla_Mw|)(y)\big).
\end{align}

\step{2}{Construction of the good set}
For small $\kappa>0$, let
\begin{align*}
E=\big\{\mathcal M(|\nabla_Mw|)\leq\kappa,\ |w|\leq\min\{r_0/4,\,b/4\}\big\},\quad D=M\setminus E.
\end{align*}
By \eqref{ptLip}, $w|_E$ is $1$-Lipschitz. Using $\mathcal M(f_2)^2\leq\mathcal M(f_2^2)$, the weak $(1,1)$ bound for $\mathcal M$ \cite[Chapter~I]{Stein} and \eqref{col4}, we obtain
\begin{align*}
|D|\leq C\big(\|w\|_{L^2(M)}^2+\kappa^{-2}\|f_2\|_{L^2(M)}^2+\kappa^{-1}\|f_1\|_{L^1(M)}\big)\leq CR.
\end{align*}

\step{3}{Construction of $h$}
On each component of $M$, let
\begin{align*}
h(y)=\max\Big\{-\frac b4,\ \min\Big\{\frac b4,\ \inf_{x\in E}\big(w(x)+\dist_M(x,y)\big)\Big\}\Big\},
\end{align*}
where $x$ ranges over the same component. For $R$ small, each component meets $E$, and thus
\begin{align*}
h\in\cA,\quad h=w\ \text{ on }E,\quad \nabla_Mh=\nabla_Mw\ \text{ a.e.\ on }E.
\end{align*}
Since $|\nabla_Mh|\leq1$, it holds that
\begin{align*}
|\nabla_Mh|^2\leq|\nabla_Mh|(f_2+f_1)\leq\frac12|\nabla_Mh|^2+\frac12f_2^2+f_1,\quad\text{i.e.,}\quad |\nabla_Mh|^2\leq 2f_2^2+2f_1\quad\text{on }E.
\end{align*}
On $D$, the functions $h$, $\nabla_Mh$ and $w$ are all bounded. Thus,
\begin{align*}
\|h\|_{H^1(M)}^2\leq CR,\quad \|h-h_u\|_{L^1(M)}\leq C|D|+\|w-h_u\|_{L^1(M)}\leq CR.
\end{align*}
Then \eqref{Lip1} follows from \eqref{col3} and $\int_{-b}^b|\sgn(s-h)-\sgn(s-h_u)| ds\leq2|h-h_u|$.

\step{4}{Proof of \eqref{Lip2}}
Set $\ell=\|h\|_{L^\infty}$. From $\Lip_M(h)\leq1$, $\|h\|_{L^2(M)}^2\leq CR$ and a compactness argument, we know that $\ell\to0$ as $R\to0$, uniformly in $u$. Assume $\ell>0$ and take $y_0$ with $|h(y_0)|=\ell$. For $R$ small, we have
\begin{align*}
|h|\geq\ell/2\ \text{ on }B_{\ell/2}(y_0),\quad |B_{\ell/2}(y_0)|\geq c\ell^{d-1},
\end{align*}
and thus
$$
\ell^{d+1}\leq C\int_{B_{\ell/2}(y_0)}h^2 dS_0\leq CR.
$$
Let $0<a<b$. Inserting $U_h$ in the moment on $N_a$, we get by \eqref{Lip1} and \eqref{wells} that
\begin{align*}
\int_{N_a}\tau|z_0-U| dx\leq\int_{N_a}\tau|U_h-U| dx+a\int_{N_a}|z_0-U_h| dx\leq C\int_Mh^2 dS_0+CaR.
\end{align*}
Then \eqref{Pa} and $Z\leq CR^{1/2}$ (see \eqref{Requiv}) give
\begin{align*}
B\leq C\|h\|_{L^2(M)}^2+CaR+Ca^{-2}Z^{1/d}R\leq C\|h\|_{L^2(M)}^2+CaR+Ca^{-2}R^{1+1/(2d)},
\end{align*}
where $C$ is independent of $a$. Taking $a=R^{1/(6d)}$, we obtain \eqref{Lip2}.
\end{proof}

\subsection{Smoothing on the fixed surface}\label{subsec:smoothing}
Integrals over $M\times I$ are taken with respect to $dS_0 ds$.

\begin{lemma}\label{lem:smooth}
There exist positive linear operators $S_\delta$ $(0<\delta<\delta_0)$ on $M$ with smooth kernels and $S_\delta1=1$ such that for $S\in\{S_\delta,S_\delta^*\}$,
\begin{align}
\|Sf\|_{L^p(M)}&\leq C\|f\|_{L^p(M)}\quad(p\in\{1,2,\infty\}),\quad \|Sf\|_{H^1(M)}\leq C\|f\|_{H^1(M)},\nonumber\\
\|Sf-f\|_{L^1(M)}&\leq C\delta\big(\|f\|_{L^1(M)}+\|\nabla_Mf\|_{L^1(M)}\big)\qquad(f\in W^{1,1}(M)).\label{transl}
\end{align}
Moreover, let $\delta=\ve^{1/2}$, $w=S_\delta[jJe]$, and let $h$ be given by Lemma~\ref{lem:Lip}. Then there exist $\tilde f_2,\tilde f_1\geq0$ on $M$ such that
\begin{equation}\label{smooth1}
\begin{aligned}
&\Big\|\int_I|w| ds\Big\|_{L^2(M)}\leq CR^{1/2},\\
&\int_I|\nabla_Mw| ds\leq\tilde f_2+\tilde f_1,\quad \|\tilde f_2\|_{L^2(M)}^2+\|\tilde f_1\|_{L^1(M)}\leq CR,
\end{aligned}
\end{equation}
and
\begin{align}\label{smooth2}
\|w-jJe\|_{L^1(M\times I)}+\|w-w_h\|_{L^1(M\times I)}\leq CR.
\end{align}
\end{lemma}

\begin{proof}
\step{1}{Construction of $S_\delta$}
Let $\gamma_i\colon O_i\subset\R^{d-1}\to M$ be a finite atlas with surface densities $J_i$, let $(\chi_i)$ be a subordinate smooth partition of unity, and let $\varrho\geq0$ be an even mollifier of mass one supported in the unit ball. For $F_i=f\circ\gamma_i$, let
\begin{align*}
S_\delta f=\sum_i\chi_i\,(\varrho_\delta*F_i)\circ\gamma_i^{-1},\quad
S_\delta^*f=\sum_i\Big(J_i^{-1}\,\varrho_\delta*\big(J_i(\chi_i\circ\gamma_i)F_i\big)\Big)\circ\gamma_i^{-1},
\end{align*}
where $(\varrho_\delta*F)(x)=\int\varrho(z)F(x-\delta z) dz$ and each summand is extended by zero outside its chart. Here $\delta_0$ is so small that the $3\delta_0$-neighborhoods of $\supp(\chi_i\circ\gamma_i)$ are compact in $O_i$. By a change of variables, $S_\delta^*$ is the adjoint of $S_\delta$.

\step{2}{Estimates of the kernels}
Let $k$ be the kernel of $S_\delta$ or $S_\delta^*$. Then we have
\begin{align*}
k(x,y)=0\ \text{ if }\dist_M(x,y)>C\delta,\quad |k(x,y)|\leq C\delta^{-(d-1)},\quad |\nabla_xk(x,y)|+|\nabla_yk(x,y)|\leq C\delta^{-d}.
\end{align*}
Let
\begin{align*}
Q_\delta f(x)=\delta^{-(d-1)}\int_{\{\dist_M(x,y)\leq C\delta\}}f(y) dS_0(y),
\end{align*}
which is bounded on every $L^p(M)$. Then for $S\in\{S_\delta,S_\delta^*\}$, it holds that
\begin{align}\label{Qdelta}
|Sf|+\delta|\nabla_MSf|\leq CQ_\delta|f|,\quad |\nabla_MSf|\leq CQ_\delta\big(|f|+|\nabla_Mf|\big),
\end{align}
which gives the bounds for $S$. For \eqref{transl}, we use in each chart
\begin{align*}
F(x-\delta z)-F(x)=-\delta\int_0^1z\cdot\nabla F(x-\theta\delta z) d\theta.
\end{align*}
For $S_\delta^*$, the derivatives of $J_i(\chi_i\circ\gamma_i)$ are controlled by the zero-order term.

\step{3}{Proof of \eqref{smooth1}}
The first estimate follows from \eqref{col2}. We split
$$
jJe=v_1+v_2,\quad v_1=jJ(z-U),\quad v_2=jJ(u-z).
$$
Since $\nabla_MU=0$ in these coordinates, we deduce from \eqref{col4} and \eqref{col1} that
\begin{align*}
\int_I|\nabla_Mv_1| ds\leq C\Big(\int_I|z-U| ds+f_2+f_1\Big),\quad \Big\|\int_I|v_2| ds\Big\|_{L^2(M)}\leq C\big(\sqrt{\ve G}+\ve\big)\leq C\delta R^{1/2}.
\end{align*}
Applying the second inequality of \eqref{Qdelta} to $v_1$ and the first one to $v_2$, and integrating in $s$, we obtain
\begin{align*}
\int_I|\nabla_Mw| ds\leq CQ_\delta\Big[\int_I|z-U| ds+f_2\Big]+C\delta^{-1}Q_\delta\Big[\int_I|v_2| ds\Big]+CQ_\delta f_1=:\tilde f_2+\tilde f_1,
\end{align*}
where $\tilde f_1=CQ_\delta f_1$. Combining this with $\|\int_I|z-U| ds\|_{L^2(M)}\leq CR^{1/2}$, we get \eqref{smooth1}.

\step{4}{Proof of \eqref{smooth2}}
By \eqref{transl} for $v_1$ and the $L^1$ boundedness for $v_2$, we have
$$
\|w-jJe\|_{L^1(M\times I)}\leq C\delta\big(R^{1/2}+R\big)\leq CR.
$$
Recall that $w_h=j(U_h-U)$. We write
$$
jJe-w_h=jJ(u-U_h)+j(J-1)(U_h-U).
$$
For the first term, we use \eqref{Lip1} on $\{|s|<b\}$, and $U_h=U$, \eqref{wells} and the definition of $B$ on $\{b\leq|s|<2b\}$. Then we have
$$
\|jJ(u-U_h)\|_{L^1(M\times I)}\leq CR.
$$
As $|J-1|\leq C|s|$, the second term satisfies
$$
\|j(J-1)(U_h-U)\|_{L^1(M\times I)}\leq C\int_Mh^2 dS_0\leq CR.
$$
This proves \eqref{smooth2}.
\end{proof}

\subsection{Coercivity and the active heights}\label{subsec:coercivity}
In this subsection and the next one, we assume that $F_\ve(u)\leq M_0$, $\delta=\ve^{1/2}$ and $R$ is sufficiently small, and norms on $M$ are taken with respect to $dS_0$. The parameters are chosen in the following order: first $\lambda$ large (also satisfying the lower bound in Lemma~\ref{lem:grad}), then $A$ large, and finally the threshold for $R$ small. All small error terms below are uniform in the reference time.

Let $v_*=\sup|V|$ and $\lambda>3v_*+1$. Using $|\phi_\ve'|\leq1$ and $\phi_\ve(0)=\ve$, we have
\begin{align}\label{Lg-bounds}
|L_g|\leq(\lambda+v_*)\chi|g|,\quad (\lambda-v_*)\int_Mjg^2 dS_0\leq C_g\leq(\lambda+v_*)\int_Mjg^2 dS_0.
\end{align}
Let $g$ be active. By $L_0=0$ and $C_0=0$, we have $\cP_g\leq\cP_0=\int_\Omega e\bar\mu dx$. It follows from \eqref{smooth1} that
\begin{align}\label{g-small}
C_g\leq-\int_{M\times I}wL_g dS_0 ds\leq C(\lambda+v_*)R^{1/2}\|g\|_{L^2(M)},\quad\text{which gives}\quad \|g\|_{L^2(M)}^2\leq CR.
\end{align}
In particular, we have
$$
0\leq\cP_0(t,e)-\cP_g(t,e)\leq CR.
$$

\begin{proof}[Proof of \eqref{coerc}]
\step{1}{Proof of the upper bound}
Integrating the calibration term by parts and using $\psi(U)=\sigma(U+1)$, we have
\begin{align}\label{calib-ibp}
F_\ve(u)-F_*-\int_\Omega e\bar\mu dx=G-\int_\Omega(\bar\mu+\sigma\Div\xi)\,e dx-\int_\Omega\Div\xi\,\big(\psi(u)-\sigma(u+1)\big) dx.
\end{align}
Since $\bar\mu+\sigma\Div\xi$ vanishes on the interface and is piecewise smooth, we have $|\bar\mu+\sigma\Div\xi|\leq C\tau$. Then we get by \eqref{wells} that
\begin{align*}
\Big|F_\ve(u)-F_*-\int_\Omega e\bar\mu dx-G\Big|\leq C\big(B+\sqrt{\ve G}+\ve\big),
\end{align*}
which along with \eqref{g-small} gives $\cE\leq CR$.

\step{2}{Proof of the lower bound}
Let $h$ be the comparison height given by Lemma~\ref{lem:Lip}. Since $\cE\geq E_h$, it suffices to bound $E_h$ from below. By \eqref{smooth2} and $\|h\|_{L^\infty}=o(1)$, we have
\begin{align*}
\int_{M\times I}wL_h dS_0 ds=\int_{M\times I}w_hL_h dS_0 ds+o(R)=-2\lambda\int_Mjh^2 dS_0+o(R).
\end{align*}
Here we used $\chi=1$ on the strip and the following identity from evenness:
\begin{align*}
\int_0^h\big(\phi_\ve(s)-\phi_\ve(s-h)\big) ds=0\qquad(\text{also for }h<0).
\end{align*}
Combining this with \eqref{Lg-bounds} and Young's inequality, we obtain
$$
\cE\geq\frac34G-CB+(A-C)\ve+(\lambda-v_*)\int_Mjh^2 dS_0-o(R),
$$
where $C$ is independent of $\lambda$ and $A$. By \eqref{Lip2}, for $\lambda$ large, we have
$$
(\lambda-v_*)\int_Mjh^2 dS_0\geq(C+1)B-o(R).
$$
Taking $A$ large and then $R$ sufficiently small, we obtain $\cE\geq cR$. Then \eqref{coerc} follows from \eqref{Requiv}.
\end{proof}

Next, we locate the active heights. Let $a=\pa_r\cF$, and let $a_h$ be defined in the same way with $w_h$ in place of $w$. By the computation after \eqref{PgF}, we have $a_h(y,h(y))=0$. Thanks to $|w_h|\leq2j$, $\phi_\ve''\geq0$ and $\int_\R\phi_\ve'' ds=2$, we have
\begin{equation}\label{dra-h}
\begin{aligned}
\pa_ra_h&=2j\big(\lambda-V\phi_\ve'(r)\big)-V\int_I\chi w_h\,\phi_\ve''(s-r) ds\geq2j(\lambda-3v_*),\\
\sup_r|a-a_h|&\leq(\lambda+v_*)\int_I|w-w_h| ds.
\end{aligned}
\end{equation}
Let $g$ be active and $\ell>0$. Then $g^\ell=\max\{g-\ell,\min\{h,g+\ell\}\}\in\cA$, and hence
$$
\int_Ma(y,g)(g^\ell-g) dS_0\geq0.
$$
Since $|a(y,g)|\leq C(|g|+\int_I|w| ds)$, dividing by $\ell$ and letting $\ell\downarrow0$, we deduce from dominated convergence and \eqref{dra-h} that
\begin{align*}
0\geq\int_Ma(y,g)\sgn_0(g-h) dS_0\geq c\|g-h\|_{L^1(M)}-C\|w-w_h\|_{L^1(M\times I)},\quad \sgn_0(0)=0.
\end{align*}
Combining this with \eqref{smooth2}, \eqref{Lip1}, \eqref{wells} and $|z_0-U_g|^2=2|z_0-U_g|$, we arrive at
\begin{align}\label{active-loc}
\|g-h\|_{L^1(M)}+\int_{N_b}\big(|u-U_g|+|u-U_g|^2\big) dx\leq CR.
\end{align}

\begin{lemma}\label{lem:grad}
Let $\lambda\geq\lambda_0$, where $\lambda_0$ depends only on the fixed geometry, $V$ and the cutoffs. Then every minimizer $g$ of $g\mapsto\int_M\cF(y,g(y)) dS_0$ in $\cA$ satisfies
$$
\int_M|\nabla_Mg|^2 dS_0\leq CR.
$$
\end{lemma}

\begin{proof}
\step{1}{The estimate of $\pa_ra$}
Recall that $w=S_\delta[jJe]$. A direct computation gives
\begin{align*}
a(y,r)&=2j\big(\lambda r-V(\phi_\ve(r)-\ve)\big)+\int_I\chi w\big(\lambda+V\phi_\ve'(s-r)\big) ds,\\
\pa_ra(y,r)&=2j\big(\lambda-V\phi_\ve'(r)\big)-V\int_I\chi w\,\phi_\ve''(s-r) ds.
\end{align*}
Note that $u$ may take values outside $[-1,1]$. The calibrated energy density is nonnegative, and
\begin{align*}
\nabla\big(\psi(u)-\psi(u_c)\big)=\mathbf 1_{\{|u|>1\}}\nabla\psi(u)\qquad\text{almost everywhere.}
\end{align*}
Here we used the chain rule, which can be justified by truncation since $(1+|u|^2)|\nabla u|\in L^1$. Thus, we obtain
\begin{align}\label{Wout}
\int_{\{|u|>1\}}\frac{W(u)}{\ve} dx\leq G+\int_\Omega\xi\cdot\nabla\big(\psi(u)-\psi(u_c)\big) dx\leq G+C\ve,
\end{align}
where we used integration by parts, $|\psi(u)-\psi(u_c)|\leq CW(u)$ and the energy bound in the last step. As $S_\delta$ is positive and $S_\delta1=1$, one has
\begin{align*}
|w(y,s)|\leq C+C\,S_\delta\big[|u(\cdot,s)|\mathbf 1_{\{|u(\cdot,s)|>2\}}\big](y).
\end{align*}
Thanks to $|\phi_\ve'|\leq1$, $0\leq\phi_\ve''\leq\ve^{-1}$ and $\int_\R\phi_\ve'' ds=2$, we infer that
\begin{align}\label{dra-lower}
\pa_ra(y,r)\geq2(\inf j)\lambda-C_0-\rho(y),\quad \rho:=C\ve^{-1}S_\delta\Big[\int_I|u|\mathbf 1_{\{|u|>2\}} ds\Big],\quad \|\rho\|_{L^1(M)}\leq CR,
\end{align}
where $\rho\geq0$ is independent of $r$. Here the $L^1$ bound of $\rho$ follows from the uniform $L^1$ boundedness of $S_\delta$, $|u|\leq CW(u)$ for $|u|>2$ and \eqref{Wout}. We choose $\lambda$ so that $2(\inf j)\lambda-C_0\geq1$.

\step{2}{Construction of an admissible variation}
Let $\kappa\geq0$ be such that $\Ric_M\geq-\kappa$ as quadratic forms. We claim that
\begin{align}\label{gell}
g_\ell=e^{-\kappa\ell}\,e^{\ell\Delta_M}g\in\cA\qquad\text{for every }\ell>0.
\end{align}
By the maximum principle, we have $\|g_\ell\|_{L^\infty}\leq\|g\|_{L^\infty}$. Let $v=e^{\ell\Delta_M}g$. We first assume that $g$ is smooth. By the Bochner identity, we have
\begin{align*}
(\pa_\ell-\Delta_M)|\nabla_Mv|^2=-2|\nabla_M^2v|^2-2\Ric_M(\nabla_Mv,\nabla_Mv)\leq2\kappa|\nabla_Mv|^2.
\end{align*}
Applying the maximum principle to $e^{-2\kappa\ell}|\nabla_Mv|^2$, we get
\begin{align*}
|\nabla_Mg_\ell|=e^{-\kappa\ell}|\nabla_Mv|\leq\|\nabla_Mg\|_{L^\infty}\leq1.
\end{align*}
The case of Lipschitz $g$ follows by approximating $g$ uniformly by smooth functions with $\Lip_M\leq1+o(1)$.

\step{3}{The first variation}
Set $a_g(y)=a(y,g(y))$. For fixed $\ve>0$, the tangential smoothing and the integration in $s$ make the coefficients smooth in $(y,r)$, so $a_g\in H^1(M)$. Since $g$ is a minimizer and $\cA$ is convex, it follows from \eqref{gell} that
$$
\int_Ma_g(g_\ell-g) dS_0\geq0.
$$
Then we divide by $\ell$ and let $\ell\downarrow0$ to obtain
\begin{align}\label{heat-var}
\int_M\nabla_Ma_g\cdot\nabla_Mg dS_0\leq-\kappa\int_Ma_g\,g dS_0.
\end{align}
Here we used
\begin{align*}
\int_Ma_g\big(e^{\ell\Delta_M}g-g\big) dS_0=-\int_0^\ell\int_M\nabla_Ma_g\cdot\nabla_Me^{r\Delta_M}g dS_0 dr,
\end{align*}
and $e^{r\Delta_M}g\to g$ in $H^1(M)$, as one can see from the eigenfunction expansion.

\step{4}{The estimate of $\nabla_Mg$}
By $\|g\|_{L^2(M)}^2\leq CR$ and Lemma~\ref{lem:smooth}, we have
\begin{align*}
\|a_g\|_{L^2(M)}\leq C\Big(\|g\|_{L^2(M)}+\Big\|\int_I|w| ds\Big\|_{L^2(M)}\Big)\leq CR^{1/2}.
\end{align*}
Let $\nabla_y$ denote the partial derivative at fixed $r$. By the same lemma, we have
\begin{align*}
|(\nabla_ya)(y,g(y))|\leq C\Big(|g|+\int_I|w| ds+\int_I|\nabla_Mw| ds\Big)\leq f_2+f_1,\quad \|f_2\|_{L^2(M)}^2+\|f_1\|_{L^1(M)}\leq CR
\end{align*}
for some nonnegative functions $f_2,f_1$ on $M$. By the chain rule, we have
$$
\nabla_Ma_g=(\nabla_ya)(y,g)+\pa_ra(y,g)\nabla_Mg.
$$
Substituting this into \eqref{heat-var} and using \eqref{dra-lower} and $|\nabla_Mg|\leq1$ a.e., we obtain
$$
\begin{aligned}
\|\nabla_Mg\|_{L^2(M)}^2&\leq\|\rho\|_{L^1(M)}+\|f_1\|_{L^1(M)}+\|f_2\|_{L^2(M)}\|\nabla_Mg\|_{L^2(M)}+\kappa\|a_g\|_{L^2(M)}\|g\|_{L^2(M)}\\
&\leq\frac12\|\nabla_Mg\|_{L^2(M)}^2+CR.
\end{aligned}
$$
This completes the proof.
\end{proof}

\subsection{The translated potential}\label{subsec:translated}
The following lemma shows that $K_g$ moves the jump of $\pa_n\bar\mu$ to the diffuse interface.

\begin{lemma}\label{lem:Kg}
For every active height $g$, it holds that
\begin{align}\label{Kg-approx}
\|K_g-\bar\mu\|_{L^2}+\|\nabla(K_g-\bar\mu)+e\cB\|_{L^2}\leq CR^{1/2}.
\end{align}
\end{lemma}

\begin{proof}
The bound of $\|K_g-\bar\mu\|_{L^2}$ is a direct consequence of \eqref{Lg-bounds}, \eqref{g-small} and the $L^2$ boundedness of $S_\delta^*$.

\step{1}{The estimate of tangential derivatives}
Since $|\phi_\ve'|\leq1$, it is easy to get, for every $s$,
$$
|\nabla_ML_g(\cdot,s)|\leq C\big(|g|+|\nabla_Mg|\big).
$$
Thanks to the $H^1(M)$ bound for $S_\delta^*$ and Lemma~\ref{lem:grad}, this implies
$$
\|\nabla_M(S_\delta^*L_g)\|_{L^2(M\times I)}\leq CR^{1/2}.
$$
The term with $\chi'$ in the normal derivative can be treated in the same way.

\step{2}{The estimate of the normal derivative}
It remains to treat the term $S_\delta^*Q_g$, where
$$
Q_g(y,s)=\chi(s)V(y)\big(\phi_\ve'(s)-\phi_\ve'(s-g(y))\big).
$$
As $\int_\R\phi_\ve'' ds=2$, we know that
$$
\int_\R|\phi_\ve'(s)-\phi_\ve'(s-g)| ds\leq2|g|.
$$
We differentiate in $y$ and integrate in $s$. Then Lemma~\ref{lem:grad} and \eqref{transl} yield
$$
\begin{gathered}
\int_I\|Q_g(\cdot,s)\|_{W^{1,1}(M)} ds\leq C\big(\|g\|_{L^1(M)}+\|\nabla_Mg\|_{L^1(M)}\big)\leq CR^{1/2},\\
\|S_\delta^*Q_g-Q_g\|_{L^1(M\times I)}\leq C\delta R^{1/2}\leq CR.
\end{gathered}
$$
Since both $S_\delta^*Q_g$ and $Q_g$ are bounded, we also get
$$
\|S_\delta^*Q_g-Q_g\|_{L^2(M\times I)}^2\leq CR.
$$
Moreover, we have
\begin{align*}
\int_\R|\phi_\ve'(s)-\sgn s|^2 ds\leq2\int_0^\infty\big(1-\phi_\ve'(s)\big) ds=2\ve,
\end{align*}
and the same holds after the translation by $g(y)$. Therefore, we obtain
\begin{align*}
\|Q_g-\chi V(U-U_g)\|_{L^2(M\times I)}^2\leq C\ve,\quad \|S_\delta^*Q_g-\chi V(U-U_g)\|_{L^2(M\times I)}\leq CR^{1/2}.
\end{align*}

\step{3}{Proof of \eqref{Kg-approx}}
Since the coordinates are orthogonal in the normal direction and the tangential metrics are uniformly equivalent, we deduce from Steps~1 and~2 that
$$
\|\nabla(K_g-\bar\mu)-\chi V(U-U_g)n\|_{L^2}\leq CR^{1/2}.
$$
In $N_b$, one has
$$
\chi V(U-U_g)n+eVn=V(u-U_g)n,
$$
which is bounded by $CR^{1/2}$ in $L^2(N_b)$ by \eqref{active-loc}. Splitting through $z_0$ and using \eqref{wells}, we also have
\begin{align*}
\int_{N_b}s^2|e|^2 dx+\int_{\Omega\setminus N_b}|e|^2 dx\leq C(B+\ve).
\end{align*}
This bounds the tangential term $-se\nabla_\Gamma V$ from \eqref{B} and the contribution from outside $N_b$, where the strip term vanishes. Thus, we obtain \eqref{Kg-approx}.
\end{proof}

\subsection{The stress identity}\label{subsec:stress}
Recall that
\begin{align*}
\pa^\bullet=\pa_t+\cB\cdot\nabla,\quad \cB=Vn-s\nabla_\Gamma V\ \text{ in }N_{3b},\quad \supp\cB\subset N_{4b},
\end{align*}
where the surface fields are evaluated at the nearest point. Throughout this subsection, we assume $F_\ve(u)\leq M_0$ and write $e=u-U$, $R=G+B+\ve$. All the constants are uniform in the reference time.

\begin{lemma}\label{lem:firstvar}
For the diffuse stress, we have
\begin{align}\label{firstvar}
\Big|\int_\Omega T_\ve:\nabla\cB dx-F_*'-\int_\Omega e\big(\pa^\bullet\bar\mu+\bar\mu\Div\cB\big) dx\Big|\leq CR.
\end{align}
\end{lemma}

\begin{proof}
\step{1}{The estimate of the anisotropic part}
Notice that $n\cdot\pa_n\cB=0$ in the inner tube. Moreover, on $\Gamma$ we have
\begin{align*}
\pa_n\cB=-\nabla_\Gamma V,\quad (\nabla\cB)^Tn=\nabla_\Gamma V,\quad\text{so that}\quad \big(\nabla\cB+(\nabla\cB)^T\big)n=0.
\end{align*}
This gives
\begin{align*}
|\xi\cdot(\nabla\cB)\xi|\leq C\tau^2,\quad |(\nabla\cB+(\nabla\cB)^T)\xi|\leq C\tau,
\end{align*}
which also hold on the cutoff annulus by increasing $C$. Expanding $n_\ve=\xi+(n_\ve-\xi)$, we get
$$
|n_\ve\cdot(\nabla\cB)n_\ve|\leq C\big(\tau^2+|n_\ve-\xi|^2\big).
$$
It follows from \eqref{Gcontrol} that
$$
\Big|\int_\Omega a_1^2\,n_\ve\cdot(\nabla\cB)n_\ve dx\Big|\leq CG.
$$

\step{2}{The estimate of the isotropic part}
Let $Y=(\Div\cB)\xi$. Using \eqref{Gcontrol}, \eqref{wells} and $DU=2n\Hd\mres\Gamma$, we get by integration by parts that
\begin{align*}
\int_\Omega T_\ve:\nabla\cB dx=\int_\Omega Y\cdot\nabla\psi(u) dx+O(G)=c_0\int_\Gamma\Div\cB dS-\sigma\int_\Omega e\Div Y dx+O(G+\ve).
\end{align*}
Since $\Div\cB=-HV$ on $\Gamma$, we also have
$$
c_0\int_\Gamma\Div\cB dS=-c_0\int_\Gamma HV dS=F_*'.
$$

\step{3}{The estimate of the bulk term}
Write $S=D_\Gamma n$. In the tube, $\Div n=\operatorname{tr}\big(S(\Id+sS)^{-1}\big)$, and $\nabla_\Gamma V$ does not change along the normals. Then direct calculations show that
\begin{align}\label{divY}
\pa_n\Div\cB\big|_\Gamma=-|S|^2V-\Delta_\Gamma V,\quad \Div Y\big|_\Gamma=H^2V-|S|^2V-\Delta_\Gamma V.
\end{align}
The mean curvature evolves by
\begin{align}\label{dotH}
\pa^\bullet H=\Delta_\Gamma V+|S|^2V\qquad\text{on }\Gamma,
\end{align}
which follows from $\pa_tg_{ij}=2VS_{ij}$, $\pa_tn=-\nabla_\Gamma V$ and $H=-g^{ij}S_{ij}$. Recall that $\bar\mu|_\Gamma=\sigma H$. Then \eqref{divY} and \eqref{dotH} imply that
\begin{align*}
\big(\pa^\bullet\bar\mu+\bar\mu\Div\cB\big)^\pm=-\sigma\Div Y\qquad\text{on }\Gamma.
\end{align*}
By piecewise smoothness, we get
$$
\big|\pa^\bullet\bar\mu+\bar\mu\Div\cB+\sigma\Div Y\big|\leq C\tau.
$$
Moreover, by \eqref{wells}, one has
$$
\int_\Omega\tau|e| dx\leq B+C(G+\ve).
$$
Putting the above estimates together, we arrive at \eqref{firstvar}.
\end{proof}

\begin{lemma}\label{lem:bulk}
Let $r\in H^1(\Omega)$. Then
\begin{align}\label{bulktest}
\Big|\int_\Omega r\,e\Div\cB dx\Big|\leq CR^{1/2}\|r\|_{H^1(\Omega)}.
\end{align}
Assume in addition that $\|e\|_{L^1}$ is sufficiently small, that $u$ and $\mu$ satisfy the chemical relation at this time, and that $K\in H^1(\Omega)$ satisfies
\begin{align}\label{Kassump}
\|K-\bar\mu\|_{L^2}+\|\nabla(K-\bar\mu)+e\cB\|_{L^2}\leq C_1R^{1/2},
\end{align}
then
\begin{align}\label{mean}
|\mean{\mu-K}|\leq C\big(\|\nabla(\mu-K)\|_{L^2}+R^{1/2}\big),
\end{align}
where the constant $C$ may also depend on $C_1$.
\end{lemma}

\begin{proof}
\step{1}{Proof of \eqref{bulktest}}
Let $r(y,s)$ be the pullback of $r$ in the normal coordinates. By Lemma~\ref{lem:columns} and the one-dimensional Sobolev inequality on each normal segment, we have
\begin{align*}
\int_{N_{2b}}|re| dx\leq C\Big\|\int_I|e(\cdot,s)| ds\Big\|_{L^2(M)}\Big\|\sup_{s\in I}|r(\cdot,s)|\Big\|_{L^2(M)}\leq CR^{1/2}\|r\|_{H^1(\Omega)}.
\end{align*}
Outside $N_{2b}$, we have
\begin{align*}
\|\sgn u-U\|_{L^2(\Omega\setminus N_{2b})}^2\leq C_bB,\quad \|u-\sgn u\|_{L^2}^2\leq4\ve M_0,
\end{align*}
which gives
\begin{align*}
\int_{\Omega\setminus N_{2b}}|re| dx\leq\|e\|_{L^2(\Omega\setminus N_{2b})}\|r\|_{L^2}\leq C(B+\ve)^{1/2}\|r\|_{L^2}.
\end{align*}
This proves \eqref{bulktest}. Taking $r=1$ in the estimate of $|re|$, we also get
\begin{align}\label{ebounds}
\|e\|_{L^1}+\|e\|_{L^2}^2\leq CR^{1/2},
\end{align}
where we used $|\sgn u-U|^2=2|\sgn u-U|$ and the same bound on $u-\sgn u$ for the squared norm.

\step{2}{The estimate of $\int_\Omega T_\ve:\nabla\xi dx$}
Here an accuracy of order $R^{1/2}$ is enough. From \eqref{Tapprox}, we know that
\begin{align*}
\int_\Omega T_\ve:\nabla\xi dx=\int_\Omega\frac12(a_1^2+a_2^2)(\Id-\xi\otimes\xi):\nabla\xi dx+O(G^{1/2}).
\end{align*}
In view of \eqref{pointwise}, we may replace $\frac12(a_1^2+a_2^2)$ by $\xi\cdot\nabla\psi(u)$ on the right-hand side, up to an error $O(G)$. Then we integrate by parts as in Lemma~\ref{lem:firstvar} and use \eqref{ebounds} to get
\begin{align*}
\int_\Omega T_\ve:\nabla\xi dx=c_0\int_\Gamma\Div_\Gamma\xi dS+O(R^{1/2})=\int_\Omega U\Div(\bar\mu\xi) dx+O(R^{1/2}).
\end{align*}
Note that $R$ is bounded by a constant depending only on the energy bound and the domain. Using \eqref{Kassump}, \eqref{ebounds} and $|ue|\leq|e|+|e|^2$, we obtain
\begin{align*}
\Big|\int_\Omega u\Div(K\xi) dx-\int_\Omega U\Div(\bar\mu\xi) dx\Big|\leq C\|e\|_{L^1}+C\|u\|_{L^2}R^{1/2}+C\int_\Omega|ue| dx\leq CR^{1/2}.
\end{align*}

\step{3}{Proof of \eqref{mean}}
Let $r=\mu-K$ and $\bar r=\mean{r}$. By the identity $\Div T_\ve=\mu\nabla u$, we have
\begin{align*}
\bar r\int_\Omega u\Div\xi dx=\int_\Omega T_\ve:\nabla\xi dx-\int_\Omega u\Div(K\xi) dx-\int_\Omega u\Div\big((r-\bar r)\xi\big) dx.
\end{align*}
By Poincar\'e's inequality, we have
\begin{align*}
\Big|\int_\Omega u\Div\big((r-\bar r)\xi\big) dx\Big|\leq C\|\nabla r\|_{L^2}.
\end{align*}
For the coefficient of $\bar r$, we have
$$
\Big|\int_\Omega u\Div\xi dx+2\Hd(\Gamma)\Big|\leq C\|e\|_{L^1},
$$
which implies that this coefficient is uniformly separated from zero. Thus, \eqref{mean} follows.
\end{proof}

\subsection{Differentiation of the optimized comparison}\label{subsec:envelope}
When we differentiate a branch $E_g$, the height $g$ on $M$ is fixed. In particular, $C_g'$ only involves the time derivatives of $j$ and $V$ in \eqref{Cg}. Let
\begin{align*}
\cT_g(t,e)=\int_\Omega e\big(\pa^\bullet K_g+K_g\Div\cB\big) dx+C_g'(t).
\end{align*}

\begin{lemma}\label{lem:envelope}
For every minimizer $g$ of $\cP_g$ in the comparison neighborhood, we have
\begin{align}\label{transport}
\Big|\cT_g(t,e)-\int_\Omega e\big(\pa^\bullet\bar\mu+\bar\mu\Div\cB\big) dx\Big|\leq CR.
\end{align}
Along an energy solution, the function
$$
t\mapsto\cE(t,u(t))=\max_{g\in\cA}E_g(t,u(t))
$$
is absolutely continuous, and there is a set of full measure in $(0,T)$ on which, for every $g\in\cA$,
\begin{align}\label{Pgderiv}
\frac{d}{dt}\cP_g(t,e(t))=\big\langle\pa_tu+\cB\cdot\nabla u,\,K_g\big\rangle+\cT_g(t,e(t)),
\end{align}
and $\cE'=E_g'$ for every maximizing $g$.
\end{lemma}

\begin{proof}
\step{1}{Proof of \eqref{transport}}
Let $\Psi_t$ be the flow of $\cB$. By \eqref{B}, we have
$$
\Psi_t(X_0(y,s))=X_t(y,s)\qquad(|s|<3b).
$$
Thus, the labels $(y,s)$ in $L_g$ are transported by $\Psi_t$. Since $S_\delta^*$ acts on $M$ and $\delta$ is independent of $t$, it holds in the tube that
\begin{align*}
\pa^\bullet(K_g-\bar\mu)=S_\delta^*\Big[\chi(s)\,\pa_t(V\circ Y_t)\big(\phi_\ve(s)-\phi_\ve(s-g)\big)\Big],
\end{align*}
where $V\circ Y_t$ is the surface velocity in the fixed labels. Both $K_g-\bar\mu$ and $\pa^\bullet(K_g-\bar\mu)$ vanish outside $N_{2b}$. Thanks to $|\phi_\ve'|\leq1$ and the nonnegativity of the kernel, we have
$$
|K_g-\bar\mu|+|\pa^\bullet(K_g-\bar\mu)|\leq C\chi(s)S_\delta^*|g|.
$$
Moreover, $|\phi_\ve(r)-\ve|\leq|r|$ gives
$$
|C_g'|\leq C\|g\|_{L^2(M)}^2.
$$
Then by the $L^2(M)$ bound for $S_\delta^*$ and Lemma~\ref{lem:columns}, the left-hand side of \eqref{transport} is bounded by
\begin{align*}
C\Big\|\int_I|e(\cdot,s)| ds\Big\|_{L^2(M)}\|g\|_{L^2(M)}+C\|g\|_{L^2(M)}^2\leq CR,
\end{align*}
where we used $\|g\|_{L^2(M)}^2\leq CR$ for a minimizer; see \eqref{g-small}.

\step{2}{The time regularity of all branches}
Let
\begin{align*}
\hat e(t)=\big(e(t)\circ\Psi_t\big)\det D\Psi_t,\quad \hat K_g(t)=K_g(t)\circ\Psi_t.
\end{align*}
We claim that $\hat e\in H^1(0,T;H^1(\Omega)')$ and
\begin{align}\label{ehat}
\langle\hat e'(t),\zeta\rangle=\big\langle\pa_tu+\cB\cdot\nabla u+e\Div\cB,\ \zeta\circ\Psi_t^{-1}\big\rangle\qquad(\zeta\in H^1(\Omega)).
\end{align}
First, let $\zeta$ be smooth. By a change of variables, we have
\begin{align*}
\langle\hat e(t),\zeta\rangle=\int_\Omega e\,(\zeta\circ\Psi_t^{-1}) dx,\quad
\pa_t\big(\zeta\circ\Psi_t^{-1}\big)=-\cB\cdot\nabla\big(\zeta\circ\Psi_t^{-1}\big).
\end{align*}
Differentiating in $t$ and integrating by parts with $\cB=0$ near $\pa\Omega$, we get
\begin{align*}
\frac{d}{dt}\langle\hat e(t),\zeta\rangle&=\big\langle\pa_te,\zeta\circ\Psi_t^{-1}\big\rangle-\int_\Omega e\,\cB\cdot\nabla\big(\zeta\circ\Psi_t^{-1}\big) dx\\
&=\big\langle\pa_tu-\pa^\bullet U+\cB\cdot\nabla u+e\Div\cB,\ \zeta\circ\Psi_t^{-1}\big\rangle.
\end{align*}
Since $\pa^\bullet U=0$, we get \eqref{ehat} for smooth $\zeta$. Note that the right-hand side of \eqref{ehat} is bounded in $L^2(0,T;H^1(\Omega)')$. Then the general case follows by density.

Fix $\ve$. Then $\hat K_g$ is $C^1$ in $H^1(\Omega)$, uniformly in $g\in\cA$, and
$$
\hat K_g'=(\pa^\bullet K_g)\circ\Psi_t.
$$
Indeed, $\bar\mu\circ\Psi_t$ is differentiable in the two fixed phases, with trace $\sigma H\circ Y_t$ on the fixed interface. For fixed labels, only $V$ depends on $t$ in $K_g-\bar\mu$. Similarly, $C_g$ is $C^1$ in $t$, uniformly in $g$.

\step{3}{The derivative of the envelope}
A change of variables gives
$$
\cP_g(t,e(t))=\big\langle\hat e(t),\hat K_g(t)\big\rangle+C_g(t).
$$
Let $t$ be a time at which $\hat e$ is strongly differentiable in $H^1(\Omega)'$ and \eqref{ehat} holds. Then we get \eqref{Pgderiv} by the product rule. Note that the set of such times does not depend on $g$. In addition, for $g\in\cA$ and $0\leq t'\leq t\leq T$, we have
\begin{align*}
\big|\cP_g(t,e(t))-\cP_g(t',e(t'))\big|\leq C_\ve\int_{t'}^{t}\Big(1+\|\hat e'(r)\|_{H^1(\Omega)'}+\|\hat e(r)\|_{H^1(\Omega)'}\Big) dr.
\end{align*}
Comparing the minimizers at $t'$ and $t$, we see that $\min_{g\in\cA}\cP_g$ satisfies the same bound. Recall that
$$
\cE(t,u(t))=F_\ve(u(t))-F_*(t)-\min_{g\in\cA}\cP_g(t,e(t))+A\ve.
$$
Then the energy identity implies that $t\mapsto\cE(t,u(t))$ is absolutely continuous. Let $t$ be a time at which all these functions are differentiable, and let $g$ be active at $t$. Then the function
$$
r\mapsto\cE(r,u(r))-E_g(r,u(r))\geq0
$$
attains its minimum $0$ at $r=t$, and hence its derivative at $r=t$ is zero.
\end{proof}

\subsection{Proof of Theorem~\ref{thm:diff}}\label{subsec:proof-diff}

\begin{proof}[Proof of Theorem~\ref{thm:diff}]
We have proved the coercivity \eqref{coerc}. If $\delta_*$ is small, all the above estimates hold by \eqref{Requiv}. By Lemma~\ref{lem:envelope}, we only need to differentiate at a common regular time $t$, with a fixed height $g$ active at $t$. Denote
$$
\mu=\mu_\ve,\quad K=K_g,\quad r=\mu-K,\quad E=\cE(t,u(t)).
$$
Using the energy identity, \eqref{Pgderiv} and the diffuse equation, we have
\begin{align}\label{Ederiv}
E'=-D(\mu)+\int_\Omega\nabla\mu\cdot\nabla K dx-\int_\Omega K\cB\cdot\nabla u dx-F_*'-\cT_g.
\end{align}
By $\Div T_\ve=\mu\nabla u$ and the compact support of $\cB$, we get
\begin{align*}
-\int_\Omega K\cB\cdot\nabla u dx=\int_\Omega T_\ve:\nabla\cB dx+\int_\Omega r\,\cB\cdot\nabla u dx.
\end{align*}
By \eqref{dtU} and $\pa^\bullet U=0$, we have $\cB\cdot\nabla U=-\pa_tU=-\Delta_N\bar\mu$. Then we get by density that, for $r\in H^1(\Omega)$,
\begin{align*}
\int_\Omega r\,\cB\cdot\nabla u dx=\int_\Omega\nabla r\cdot\nabla\bar\mu dx-\int_\Omega e\Div(r\cB) dx.
\end{align*}
Using $\mu=K+r$, we arrive at the exact identity
\begin{align}\label{exactid}
E'+D(r)=\int_\Omega T_\ve:\nabla\cB dx-F_*'-\cT_g-\int_\Omega\nabla r\cdot\big(\nabla(K-\bar\mu)+e\cB\big) dx-\int_\Omega r\,e\Div\cB dx.
\end{align}
By Lemmas~\ref{lem:firstvar} and~\ref{lem:envelope}, we have
$$
\Big|\int_\Omega T_\ve:\nabla\cB dx-F_*'-\cT_g\Big|\leq CR.
$$
By \eqref{Kg-approx} and \eqref{bulktest}, the last two terms in \eqref{exactid} are bounded by $CR^{1/2}\|r\|_{H^1}$. Thanks to \eqref{mean} and Poincar\'e's inequality, one has
$$
\|r\|_{H^1}^2\leq C\big(D(r)+R\big).
$$
Then Young's inequality gives
$$
E'+\frac12D(r)\leq CR.
$$
Using the above bound of $\|r\|_{H^1}$ again, we obtain
$$
E'+c\|r\|_{H^1}^2\leq CR,
$$
which together with \eqref{coerc} and \eqref{Requiv} gives \eqref{diffineq-g}. By \eqref{Kg-approx}, we have
$$
\cD\leq2\|r\|_{H^1(\Omega)}^2+CR.
$$
Reducing $c$ and increasing $C$, we obtain \eqref{diffineq}.
\end{proof}

We conclude this section with some comments on the dependence on $d$.

\begin{remark}\label{rem:dim}
(i) By \eqref{Lip2} and \eqref{smooth2}, the two small remainders in the lower bound for the entropy are of order
$$
R^{1+1/(d+1)}\qquad\text{and}\qquad R^{1+1/(6d)}.
$$
Both can be absorbed in every fixed dimension.

(ii) In the gradient estimate, the term of size $O(R)$ in $L^1(M)$ is paired with $|\nabla_Mg|\leq1$ in \eqref{heat-var}.

(iii) A differentiated kernel is applied to the phase defect $u-z$ only once, and by \eqref{col1}, we have
$$
\delta^{-1}\Big\|\int_I|u-z| ds\Big\|_{L^2(M)}\leq CR^{1/2}.
$$

Therefore, the powers in Theorem~\ref{thm:main1} are independent of $d$, and only the smallness threshold and the constants depend on $d$.
\end{remark}

\section{Harmonic testing and the sharp phase estimate}\label{sec:harmonic}

In this section, we prove Theorem~\ref{thm:main2}. The main point is to propagate $Z(0)$ with an additive error $O(I_\ve)$. By Theorem~\ref{thm:main1} and its proof, we have, for $0\leq t\leq T$,
\begin{align}\label{six-bounds}
\ve\leq I_\ve,\quad R(t)\leq CI_\ve,\quad Z(t)\leq CI_\ve^{1/2},\quad \int_0^T\cD(t) dt\leq CI_\ve,
\end{align}
where the third bound is used only for smallness. We denote $p_\ve=\mu_\ve-\bar\mu$.

\subsection{Three key lemmas}\label{subsec:key-lemmas}
We first present three key lemmas, whose proofs are given in Sections~\ref{subsec:projection}--\ref{subsec:backward}. Let $\pi\colon N_{2b}\to\Gamma_t$ be the nearest-point projection.

\begin{lemma}\label{lem:trace}
Under the assumptions of Theorem~\ref{thm:main1}, let $Z=\|u_\ve-U\|_{L^1}$ and $z=\Phi(u_c)$, where $u_c=\max\{-1,\min\{1,u_\ve\}\}$. Then for almost every time $($with $\Gamma=\Gamma_t)$ and every smooth $\phi$ on $\Gamma$, it holds that
\begin{align}\label{weaktrace}
-\int_\Gamma p_\ve\phi dS=\frac\sigma2\int_{N_{2b}}\chi(s)(z-U)(\Delta_\Gamma\phi)\circ\pi dx+\mathcal R_t(\phi),
\end{align}
where
\begin{align}\label{Rt}
|\mathcal R_t(\phi)|\leq C(I_\ve+Z)\|\phi\|_{C^1(\Gamma)}+C(I_\ve+Z)^{1/2}\cD^{1/2}\|\phi\|_{L^\infty(\Gamma)}.
\end{align}
\end{lemma}

Fix $t$ and write $\Gamma=\Gamma_t$. For a function $\phi$ on $\Gamma$, we denote by $H_t\phi$ its harmonic extension on both sides, i.e.,
\begin{align*}
\Delta H_t\phi=0\ \text{ in }\Omega_t^\pm,\quad H_t\phi=\phi\ \text{ on }\Gamma,\quad \pa_\nu H_t\phi=0\ \text{ on }\pa\Omega.
\end{align*}
Note that the next lemma uses only $\|\phi\|_{L^\infty(\Gamma)}$, which is important for rapidly oscillating tests.

\begin{lemma}\label{lem:harm}
Assume that $F_\ve(u)\leq M_0$, $\ve\leq I_\ve\ll1$ and $R\leq CI_\ve$. Let $Z=\|u-U\|_{L^1}$ and $\alpha=1/(24d)$. Then for every smooth $\phi$ on $\Gamma$, it holds that
\begin{align}\label{harmnormal}
\Big|\int_\Omega(z-U)\,H_t\phi dx-\int_{N_{2b}}\chi(s)(z-U)\,\phi\circ\pi dx\Big|\leq C\|\phi\|_{L^\infty(\Gamma)}\,I_\ve^{\alpha}(I_\ve+Z).
\end{align}
Here the constant is uniform in $t$, and depends also on the bound for $R/I_\ve$.
\end{lemma}

For a smooth function $f$ on $\Gamma$, let
\begin{align*}
\Lambda_tf=\pa_n(H_tf)^--\pa_n(H_tf)^+,\quad \dot f\circ Y_t=\pa_t(f\circ Y_t),\quad \Delta_\Gamma=\Div_\Gamma\nabla_\Gamma.
\end{align*}
It is clear that $\int_\Gamma f\,\Lambda_tf dS\geq0$, where $\dot f$ denotes the time derivative of $f$ at a fixed label on $M$.

\begin{lemma}\label{lem:backward}
Assume that $0\leq t_0<t_1\leq T$, $t_1-t_0\leq\frac12$ and $0<\ell\leq\frac12$. Let
$$
q=t_1-t+\ell^3,\quad k=q^{-1/3}\qquad(t_0\leq t\leq t_1).
$$
For every real measurable $f_1$ on $\Gamma_{t_1}$ with $|f_1|\leq1$, there exists a smooth real surface function $f(t)$, $t_0\leq t\leq t_1$, such that $($with $\Gamma=\Gamma_t)$
\begin{align}
\|f\|_{L^\infty}+k^{-3}\|\dot f\|_{L^\infty}&\leq C,\quad \|\Lambda_tf\|_{L^\infty}+k^{-1}\|\Lambda_tf\|_{C^1}\leq Ck,\label{bt1}\\
\big\|\dot f+\frac\sigma2\Delta_\Gamma\Lambda_tf\big\|_{L^\infty}&\leq Ck^2,\label{bt2}\\
\|H_t\dot f\|_{L^2(\Omega)}\leq Ck^{5/2},\quad \|\nabla H_t\dot f\|_{L^\infty(\Omega)}&\leq Ck^4,\label{bt3}\\
\|\pa_t(H_tf)-H_t\dot f\|_{L^\infty(\Omega)}&\leq Ck,\label{bt4}
\end{align}
where the time derivative in \eqref{bt4} is Eulerian and is taken in the open phases. Moreover, for every $m_1\in W^{1,1}(\Gamma_{t_1})$,
\begin{align}\label{bt5}
\Big|\int_{\Gamma_{t_1}}m_1\big(f(t_1)-f_1\big) dS\Big|\leq C\ell\,\|m_1\|_{W^{1,1}(\Gamma_{t_1})}.
\end{align}
All the constants are independent of $f_1$, $\ell$, $t_0$ and $t_1$.
\end{lemma}

\subsection{The bulk defect and the terminal test}\label{subsec:terminal}
Note that the equation involves $u$, while the projected stress involves $z$. To compare them, we set $z(r)=\Phi(\max\{-1,\min\{1,r\}\})$, so that $z=z(u)$, and
\begin{align*}
Q(r)=\frac{1-r^2}{2\sqrt2}\quad(|r|\leq1),\quad Q(r)=\sqrt2\log\frac{1+|r|}{2}\quad(|r|>1).
\end{align*}
It is easy to verify that $Q$ is Lipschitz and $Q(\pm1)=0$. Moreover, $z(r)=\frac12(3r-r^3)$ on $[-1,1]$ and $z(r)=\sgn r$ otherwise. For $|r|<1$, one has $\sqrt{2W(r)}=\frac{1-r^2}{\sqrt2}$ and $Q'(r)=-\frac r{\sqrt2}$, and for $|r|>1$, one has $\sqrt{2W(r)}=\frac{r^2-1}{\sqrt2}$ and $Q'(r)=\frac{\sqrt2\sgn r}{1+|r|}$. Thus
$$
\sqrt{2W(r)}\,Q'(r)=\frac{r^3-r}2\quad(|r|<1),\qquad \sqrt{2W(r)}\,Q'(r)=r-\sgn r\quad(|r|>1),
$$
that is,
\begin{align}\label{Q}
\sqrt{2W(r)}\,Q'(r)=r-z(r)\qquad(Q'(\pm1):=0).
\end{align}
Here the chain rule applies, since $\nabla u=0$ a.e.\ on $\{u=\pm1\}$. By \eqref{CS} and \eqref{wells}, we have
\begin{align}\label{Qbounds}
\|u-z-\ve\,\xi\cdot\nabla Q(u)\|_{L^2}\leq C(\ve G)^{1/2},\quad \|Q(u)\|_{L^1}+\|u-z\|_{L^1}\leq CI_\ve.
\end{align}
Let $f$ be the test function in Lemma~\ref{lem:backward}. Since $H_t\dot f$ is continuous across $\Gamma_t$, integration by parts yields
\begin{align*}
\int_\Omega(u-z)\,H_t\dot f dx=\int_\Omega\big(u-z-\ve\,\xi\cdot\nabla Q(u)\big)H_t\dot f dx-\ve\int_\Omega Q(u)\Div\big(\xi H_t\dot f\big) dx.
\end{align*}
This together with \eqref{Qbounds}, \eqref{bt3} and $\|H_t\dot f\|_{L^\infty}\leq\|\dot f\|_{L^\infty}$ implies
\begin{align}\label{defect}
\Big|\int_\Omega(u-z)\,H_t\dot f dx\Big|\leq CI_\ve k^{5/2}+C\ve I_\ve k^4.
\end{align}

Next, let
$$
m_t(y)=\int_{-2b}^{2b}\chi(s)J(y,s)(z-U)(y,s) ds\qquad(y\in\Gamma_t).
$$
We claim that
\begin{align}\label{mt}
Z(t)\leq\|m_t\|_{L^1(\Gamma_t)}+CI_\ve,\quad \|m_t\|_{W^{1,1}(\Gamma_t)}\leq CI_\ve^{1/2}.
\end{align}
Indeed, the second bound follows from $m_t\circ Y_t=-2h_z$ and \eqref{col1}, \eqref{col2}, \eqref{col4}. For the first one, let $h$ be as in Lemma~\ref{lem:Lip}, and set $U_h=U$ outside $N_b$. By \eqref{Lip1}, $B\leq CI_\ve$ and \eqref{wells}, one has
$$
\|u-U_h\|_{L^1}\leq CI_\ve.
$$
Notice that, on each normal line, $U_h-U$ does not change sign and vanishes where $\chi\neq1$. Thus, we get by \eqref{Qbounds} that
\begin{align*}
\|U_h-U\|_{L^1}=\Big\|\int_{-2b}^{2b}\chi J(U_h-U) ds\Big\|_{L^1(\Gamma_t)}\leq\|m_t\|_{L^1(\Gamma_t)}+CI_\ve,
\end{align*}
which together with $Z\leq\|u-U_h\|_{L^1}+\|U_h-U\|_{L^1}$ gives the first bound.

Now we fix $t_1$ and apply Lemma~\ref{lem:backward} with $f_1=\sgn m_{t_1}$ and $\ell=I_\ve^{1/2}$. Let $v(t)=H_tf(t)$. It follows from \eqref{bt5} and \eqref{mt} that
$$
Z(t_1)\leq\int_{\Gamma_{t_1}}m_{t_1}f(t_1) dS+CI_\ve.
$$
Then we use \eqref{harmnormal} with $\phi=f(t_1)$, together with $\|u-z\|_{L^1}\leq CI_\ve$ and $|v|\leq C$, to obtain
\begin{align}\label{terminal}
Z(t_1)\leq\int_\Omega e(t_1)\,v(t_1) dx+CI_\ve+CI_\ve^{\alpha}\big(I_\ve+Z(t_1)\big).
\end{align}

\subsection{Proof of Theorem~\ref{thm:main2}}\label{subsec:proof-main2}

\begin{proof}[Proof of Theorem~\ref{thm:main2}]
In what follows, we always assume $t_1-t_0\leq\frac12$, and estimate the pairing in \eqref{terminal} on $[t_0,t_1]$.

\step{1}{The estimate of the pairing}
Since $\pa_te=\Delta_Np_\ve$, we get by Green's formula in the two phases that
\begin{align}\label{pairderiv}
\frac{d}{dt}\int_\Omega e\,v dx=-\int_{\Gamma_t}p_\ve\,\Lambda_tf dS+\int_\Omega e\,\pa_tv dx.
\end{align}
Notice that for fixed $I_\ve$, $v$ is continuous and piecewise smooth. Moreover,
\begin{align*}
v\in L^2(0,T;H^1(\Omega))\cap H^1(0,T;L^2(\Omega)),\quad e\in H^1(0,T;H^1(\Omega)')\cap C([0,T];L^2(\Omega)),
\end{align*}
so the pairing is absolutely continuous. For the first term of \eqref{pairderiv}, we apply \eqref{weaktrace} with $\phi=\Lambda_tf$. The second term can be split into three parts:
\begin{align*}
\int_\Omega e\,\pa_tv dx=\int_\Omega e\big(\pa_tv-H_t\dot f\big) dx+\int_\Omega(u-z)H_t\dot f dx+\int_\Omega(z-U)H_t\dot f dx.
\end{align*}
Thanks to \eqref{bt4}, the first part is bounded by $CkZ$, and the second part has been estimated in \eqref{defect}. The third part and the leading term in \eqref{weaktrace} together give, by Lemma~\ref{lem:harm},
\begin{align*}
\int_{N_{2b}}\chi(z-U)\Big(\dot f+\frac\sigma2\Delta_\Gamma\Lambda_tf\Big)\circ\pi dx+O\big(k^3I_\ve^{\alpha}(I_\ve+Z)\big),
\end{align*}
where the integral is bounded by $Ck^2(I_\ve+Z)$ by \eqref{bt2}. Then it follows from \eqref{bt1}, \eqref{Rt} and the above estimates that
\begin{equation}\label{pairineq}
\begin{aligned}
\Big|\frac{d}{dt}\int_\Omega e\,v dx\Big|
&\leq C(k^2+I_\ve^{\alpha}k^3)(I_\ve+Z)+Ck(I_\ve+Z)^{1/2}\cD^{1/2}+CI_\ve\big(k^{5/2}+\ve k^4\big)\\
&\leq C(k^2+I_\ve^{\alpha}k^3)(I_\ve+Z)+C\cD+CI_\ve\big(k^{5/2}+\ve k^4\big).
\end{aligned}
\end{equation}

\step{2}{The estimate of $Z(t)$}
A direct computation shows that
$$
\begin{aligned}
\int_{t_0}^{t_1}k^2 dt&\leq3(t_1-t_0)^{1/3}, &\qquad \int_{t_0}^{t_1}k^3 dt&\leq C(1+|\log I_\ve|),\\
\int_{t_0}^{t_1}k^{5/2} dt&\leq6(t_1-t_0)^{1/6}, &\qquad \ve\int_{t_0}^{t_1}k^4 dt&\leq3\ve I_\ve^{-1/2},
\end{aligned}
$$
and $\int_0^T\cD dt\leq CI_\ve$ by \eqref{gronwall}. Moreover, at the left endpoint, one has
$$
\Big|\int_\Omega e(t_0)\,v(t_0) dx\Big|\leq CZ(t_0).
$$
Integrating \eqref{pairineq} over $[t_0,t_1]$ and using \eqref{terminal}, we arrive at
\begin{align}\label{Zstep}
Z(t_1)\leq C\big(Z(t_0)+I_\ve\big)+C\Big((t_1-t_0)^{1/3}+I_\ve^{\alpha}(1+|\log I_\ve|)\Big)\sup_{t_0\leq t\leq t_1}Z(t).
\end{align}
We first fix an upper bound on $t_1-t_0$ and then an upper bound on $I_\ve$ such that
$$
C\Big((t_1-t_0)^{1/3}+I_\ve^{\alpha}(1+|\log I_\ve|)\Big)\leq\frac12.
$$
The estimate \eqref{Zstep} also holds for every terminal time in $[t_0,t_1]$, with a new test for each terminal time. Taking the supremum, absorbing the last term and iterating over finitely many intervals, we obtain
\begin{align}\label{Zfinal}
\sup_{0\leq t\leq T}Z(t)\leq C_T\big(I_\ve+Z(0)\big).
\end{align}

\step{3}{Proof of \eqref{T2-phase}--\eqref{T2-mu}}
Recall that $J_\ve=I_\ve+Z(0)$. It follows from \eqref{wells} and $R\leq CI_\ve$ that $\|\Phi(u)-u\|_{L^1}\leq CI_\ve$. For $1\leq r\leq4$ and $v=\pm1$, it holds that
$$
|s-v|^r\leq C_r\big(|s-v|+W(s)\big),
$$
which along with $\int_\Omega W(u) dx\leq M_0\ve$ gives \eqref{T2-phase}. Let $\zeta\in C^1(\bar\Omega)$. Then
\begin{align*}
\Big|\int_\Omega\zeta\,dF_\ve(t)-c_0\int_{\Gamma_t}\zeta dS\Big|\leq\|\zeta\|_{L^\infty}G+\|\Div(\zeta\xi)\|_{L^\infty}\|\psi(u)-\psi(U)\|_{L^1}\leq C\|\zeta\|_{C^1}J_\ve,
\end{align*}
and \eqref{T2-energy} follows. Taking $r=2$ in \eqref{T2-phase}, we also have
$$
\int_0^T\|e\cB\|_{L^2}^2 dt\leq CJ_\ve,
$$
and then \eqref{T2-mu} for $\mu_\ve-\bar\mu$ and for $\pa_te=\Delta_Np_\ve$ follows from \eqref{gronwall}.

\step{4}{Proof of \eqref{T2-lower}}
We take a smooth function $\vartheta$ such that $\vartheta=0$ on $(-\infty,-\frac12]$ and $\vartheta=1$ on $[\frac12,\infty)$. By integration by parts, and replacing $u$ by $U$, we find that
$$
\int_\Omega\xi\cdot\nabla\vartheta(u) dx=\Hd(\Gamma_t)+O(Z(t)).
$$
Recall from \eqref{six-bounds} that $Z(t)\leq CI_\ve^{1/2}$. So the left-hand side is not less than $\frac12\inf_t\Hd(\Gamma_t)>0$ if $I_\ve$ is small. On the other hand, the Cauchy--Schwarz inequality and the energy bound give
\begin{align*}
\int_\Omega\xi\cdot\nabla\vartheta(u) dx\leq C\int_{\{|u|<\frac12\}}|\nabla u| dx\leq C\ve^{-1/2}\big|\{|u|<\frac12\}\big|^{1/2}.
\end{align*}
Therefore,
$$
\big|\{|u(t)|<\frac12\}\big|\geq c\ve\qquad(0\leq t\leq T).
$$
Note that $u$ and $\Phi(u)$ are away from $\pm1$ on this set. Then \eqref{T2-lower} follows.
\end{proof}

\subsection{Projection of the stress onto the reference surface}\label{subsec:projection}
\begin{proof}[Proof of Lemma~\ref{lem:trace}]
We denote
\begin{align*}
u=u_\ve,\quad \mu=\mu_\ve,\quad \tilde\phi=\phi\circ\pi,\quad \beta=\chi\tilde\phi\,n,
\end{align*}
where $\beta$ is extended by zero outside the tube.

\step{1}{Subtraction of two stress identities}
Let $T_*=c_0(\Id-n\otimes n)\Hd\mres\Gamma$. Using the surface divergence formula, $\bar\mu|_\Gamma=\sigma H$ and the diffuse stress identity, we get
\begin{align*}
\int_\Omega\nabla\beta:\,dT_*=-c_0\int_\Gamma H\phi dS=\int_\Omega U\Div(\bar\mu\beta) dx,\quad \int_\Omega T_\ve:\nabla\beta dx=\int_\Omega u\Div(\mu\beta) dx.
\end{align*}
Then we subtract the two identities and use $DU=2n\Hd\mres\Gamma$, where the trace is understood in the sense of $H^1(\Omega)$. This gives
\begin{align}\label{tracesub}
-2\int_\Gamma p_\ve\phi dS=\int_\Omega T_\ve:\nabla\beta dx-\int_\Omega\nabla\beta:\,dT_*-\int_\Omega e\Div(\mu\beta) dx.
\end{align}
By \eqref{Requiv}, \eqref{gronwall} and $|z_0-U|\leq2|e|$, it holds that
$$
R\leq CI_\ve,\quad \|e\|_{L^2}^2\leq C(\ve+Z).
$$
We write
\begin{align*}
\mu=\bar\mu+p_\ve,\quad \nabla p_\ve=(\nabla p_\ve+e\cB)-e\cB,\quad \Div\beta=(\chi'+\chi\Div n)\tilde\phi,
\end{align*}
and then get
\begin{align*}
\Big|\int_\Omega e\Div(\mu\beta) dx\Big|\leq C\Big(I_\ve+Z+(I_\ve+Z)^{1/2}\cD^{1/2}\Big)\|\phi\|_{L^\infty}.
\end{align*}

\step{2}{Projection of the diffuse stress}
Set $Y=\xi\Div\beta-\chi\nabla\tilde\phi$. We first show that
\begin{align}\label{proj}
\Big|\int_\Omega T_\ve:\nabla\beta dx-\int_\Omega Y\cdot\nabla\psi(u_c) dx\Big|\leq CI_\ve\|\phi\|_{C^1(\Gamma)}.
\end{align}
For the isotropic part of $T_\ve$, it is clear that
\begin{align*}
\Big|\int_\Omega\Big(\frac12(a_1^2+a_2^2)-\xi\cdot\nabla\psi(u)\Big)\Div\beta dx\Big|\leq G\|\Div\beta\|_{L^\infty}.
\end{align*}
For the anisotropic part, direct calculations show that
\begin{align*}
n_\ve\cdot(\nabla\beta)n_\ve=\chi\tilde\phi\,n_\ve\cdot(\nabla n)n_\ve+\chi\,(n\cdot n_\ve)\,n_\ve\cdot\nabla\tilde\phi+\chi'\tilde\phi\,(n\cdot n_\ve)^2.
\end{align*}
Due to $(\nabla n)n=0$, the first term is $O(\|\phi\|_{L^\infty}|n_\ve-\xi|^2)$. The last term vanishes for $|s|<b$. After multiplying by $a_1^2$, these two terms are controlled by \eqref{Gcontrol}. For the middle term, we replace $a_1^2(n\cdot n_\ve)$ by $a_1a_2$. Notice that
\begin{align*}
n_\ve\cdot\nabla\tilde\phi=(n_\ve-\xi)\cdot\nabla\tilde\phi,\quad |1-n\cdot n_\ve|\leq2|n_\ve-\xi|.
\end{align*}
So the error is at most
\begin{align*}
C\|\phi\|_{C^1}\int_{N_{2b}}\Big(a_1^2|n_\ve-\xi|^2+a_1|a_1-a_2|\,|n_\ve-\xi|\Big) dx\leq CG\|\phi\|_{C^1}.
\end{align*}
Thus, \eqref{proj} holds with $\psi(u)$ in place of $\psi(u_c)$. To deal with the clipping, we use the nonnegativity of the calibrated density, the chain rule and $|\psi(u)-\psi(u_c)|\leq CW(u)$ to get
\begin{align*}
\int_\Omega|\nabla(\psi(u)-\psi(u_c))| dx=\int_{\{|u|>1\}}|\nabla\psi(u)| dx\leq G+\int_\Omega\xi\cdot\nabla\big(\psi(u)-\psi(u_c)\big) dx\leq G+C\ve.
\end{align*}
Then \eqref{proj} follows.

\step{3}{The estimate of the leading term}
Notice that $Y\cdot n=\Div_\Gamma\beta$ on $\Gamma$. Hence,
$$
\int_\Omega\nabla\beta:\,dT_*=\sigma\int_\Omega Y\cdot\,d(DU).
$$
By $\psi(u_c)=\sigma(z+1)$ and integration by parts, we have
\begin{align*}
\int_\Omega Y\cdot\nabla\psi(u_c) dx-\int_\Omega\nabla\beta:\,dT_*
&=-\sigma\int_\Omega(z-U)\Div(\xi\Div\beta) dx\\
&\quad+\sigma\int_{N_{2b}}\chi(z-U)\Delta\tilde\phi dx.
\end{align*}
Since $\xi=\eta n$, $\Div\beta=(\chi'+\chi\Div n)\tilde\phi$ and $\pa_s\tilde\phi=0$, we have
$$
\Div(\xi\Div\beta)=\Big(\pa_s\big(\eta(\chi'+\chi\Div n)\big)+\eta(\chi'+\chi\Div n)\Div n\Big)\tilde\phi,
$$
which is bounded by $C\|\phi\|_{L^\infty}$. Then by $\|z-U\|_{L^1}\leq2Z+C\ve$ and $\ve\leq I_\ve$, one has
\begin{align*}
\Big|\sigma\int_\Omega(z-U)\Div(\xi\Div\beta) dx\Big|\leq C(I_\ve+Z)\|\phi\|_{L^\infty}.
\end{align*}

\step{4}{Comparison of the Laplacians}
In the coordinates $x=y+s\,n(y)$ with $y\in\Gamma$, we denote
\begin{align*}
S=D_\Gamma n,\quad J=\det(\Id+sS),\quad A_s=(\Id+sS)^{-2}\qquad\text{on the tangent bundle.}
\end{align*}
Then $A_s=\Id-2sS+O(s^2)$ and $J=1-sH+O(s^2)$, which imply
$$
|A_s-\Id|+|\nabla_\Gamma J|\leq C|s|.
$$
In these coordinates, we have
$$
\Delta=J^{-1}\pa_s\big(J\pa_s\,\cdot\,\big)+J^{-1}\Div_\Gamma\big(JA_s\nabla_\Gamma\,\cdot\,\big).
$$
As $\pa_s\tilde\phi=0$, it follows that
\begin{align*}
J\big(\Delta\tilde\phi-(\Delta_\Gamma\phi)\circ\pi\big)&=\Div_\Gamma\big(JA_s\nabla_\Gamma\phi\big)-J\Delta_\Gamma\phi\\
&=\Div_\Gamma\big(J(A_s-\Id)\nabla_\Gamma\phi\big)+\nabla_\Gamma J\cdot\nabla_\Gamma\phi.
\end{align*}
For the divergence term, we integrate by parts on $\Gamma$ at fixed $s$ and get
\begin{align*}
\Big|\int_{N_{2b}}\chi(z-U)\big(\Delta\tilde\phi-(\Delta_\Gamma\phi)\circ\pi\big) dx\Big|\leq C\|\phi\|_{C^1}\Big(\|z-U\|_{L^1}+\int_{N_{2b}}|s|\,|(\Id-n\otimes n)\nabla z| dx\Big).
\end{align*}
Since $\sigma|\nabla z|=|\nabla\psi(u_c)|$, $\eta\geq\frac12$ and $1-\eta\geq c_1s^2$ in the tube, we have
\begin{align*}
\int_{N_{2b}}|s|\,|(\Id-n\otimes n)\nabla z| dx\leq C\Big(\int_{N_{2b}}s^2|\nabla z| dx\Big)^{1/2}\Big(\int_{N_{2b}}\big(|\nabla z|-\pa_sz\big) dx\Big)^{1/2}\leq CG.
\end{align*}
Inserting the above bounds into \eqref{tracesub}, we obtain \eqref{weaktrace} and \eqref{Rt}.
\end{proof}

\subsection{Comparison of the harmonic and normal extensions}\label{subsec:harm-normal}
Fix $t$ and write $\Gamma=\Gamma_t$. We use the coordinates $x=y+s\,n(y)$ with $y\in\Gamma$ and $dx=J(y,s) dS_t(y) ds$, where $S$ and $A_s$ are given in the proof of Lemma~\ref{lem:trace}.

\begin{proof}[Proof of Lemma~\ref{lem:harm}]
\step{1}{Localization and the weighted tilt}
Let $a=I_\ve^{1/(6d)}$. Without loss of generality, we assume $2a<b$. Using \eqref{wells}, $|z-z_0|\leq CW(u)$ and $1-|\xi|\geq ca^2$ outside $N_a$, we get
\begin{align*}
\|z-U\|_{L^1}\leq C(I_\ve+Z),\quad \int_{\Omega\setminus N_a}W(u) dx\leq Ca^{-2}\ve G.
\end{align*}
Then we get by \eqref{Pa} and $Z\leq CI_\ve^{1/2}$ that
\begin{align}\label{outsideNa}
\int_{\Omega\setminus N_a}|z-U| dx\leq Ca^{-2}\big(Z^{1/d}R+\ve G\big)\leq CaI_\ve.
\end{align}
In the tube, we set $q=|\nabla z|-\pa_sz$. Similar to the proof of Lemma~\ref{lem:columns}, one has
\begin{align*}
\int_{N_{2b}}q dx\leq CI_\ve,\quad |\nabla_\Gamma z(y,s)|^2\leq C|\nabla z|\,q,
\end{align*}
where the surface derivative is taken at fixed $s$. Next, we choose a smooth cutoff $\beta_a\geq0$ such that $\beta_a=1$ on $[-a,a]$, $\supp\beta_a\subset(-2a,2a)$ and $|\beta_a'|\leq C/a$. It holds that
\begin{align*}
\int_{N_a}s^2|\nabla z| dx\leq Ca^2I_\ve+\int_{N_{2a}}s^2\beta_a(s)\,\pa_sz dx\leq Ca^2I_\ve+Ca\|z-U\|_{L^1}\leq Ca(I_\ve+Z),
\end{align*}
where we used $|\pa_s(s^2\beta_aJ)|\leq Ca$, and subtracted $U$ before integrating by parts in $s$ (note that $s^2\pa_sU=0$). Then the Cauchy--Schwarz inequality gives
\begin{align}\label{wtilt}
\int_{N_a}|s|\,|\nabla_\Gamma z| dx\leq C\big(I_\ve\,a(I_\ve+Z)\big)^{1/2}\leq Ca^{1/2}(I_\ve+Z).
\end{align}

\step{2}{An identity for the harmonic extension}
Denote $v=H_t\phi$. Taking the positive parts of $\pm v-\|\phi\|_{L^\infty}$ as test functions in the weak harmonic equation, we find
$$
|v|\leq\|\phi\|_{L^\infty}.
$$
In the normal coordinates, the harmonic equation on each side takes the form
\begin{align}\label{harm-coords}
\pa_s(J\pa_sv)=-\Div_\Gamma(JA_s\nabla_\Gamma v).
\end{align}
For $0<|r|<b$, we set $s_*=b\sgn r$ and
\begin{align*}
w_r=\int_r^{s_*}(JA_\rho\nabla_\Gamma v)(\cdot,\rho) d\rho,\quad L_*=J(\cdot,s_*)\,\pa_sv(\cdot,s_*).
\end{align*}
Integrating \eqref{harm-coords} from $r$ to $s_*$ gives
$$
J(\cdot,r)\pa_sv(\cdot,r)=L_*+\Div_\Gamma w_r.
$$
Applying the interior gradient estimate for harmonic functions on balls of radius $|\rho|/2$, we have
\begin{align*}
|\nabla v(\cdot,\rho)|\leq C\|\phi\|_{L^\infty}/|\rho|\qquad(0<|\rho|\leq b),
\end{align*}
which implies
\begin{align*}
|L_*|\leq C\|\phi\|_{L^\infty},\quad |w_r|\leq C\|\phi\|_{L^\infty}\log(b/|r|).
\end{align*}
We divide by $J$ and integrate from $0$ to $s$ on the same side to get
\begin{align}\label{harm-id}
v(\cdot,s)-\phi=\Div_\Gamma\omega_s+\varrho_s,
\end{align}
where
\begin{align*}
\omega_s=\int_0^sJ(\cdot,r)^{-1}w_r dr,\quad
\varrho_s=\int_0^s\Big(J(\cdot,r)^{-1}L_*-\nabla_\Gamma\big(J(\cdot,r)^{-1}\big)\cdot w_r\Big) dr.
\end{align*}
Then we have
\begin{align*}
|\omega_s|+|\varrho_s|\leq C\|\phi\|_{L^\infty}|s|\big(1+\log(b/|s|)\big)\qquad(0<|s|\leq a).
\end{align*}

\step{3}{Proof of \eqref{harmnormal}}
We multiply \eqref{harm-id} by $J(z-U)$ and integrate over $\Gamma$ at fixed $s$. As $\nabla_\Gamma U=0$, integration by parts gives
$$
\int_\Gamma J(z-U)\big(v(\cdot,s)-\phi\big) dS=-\int_\Gamma\big(J\nabla_\Gamma z+(z-U)\nabla_\Gamma J\big)\cdot\omega_s dS+\int_\Gamma J(z-U)\varrho_s dS.
$$
Integrating over $|s|<a$ and using $|\nabla J|\leq C$, we see that the contribution of $N_a$ to the left-hand side of \eqref{harmnormal} is bounded by
\begin{align*}
C\|\phi\|_{L^\infty}\int_{N_a}|s|\big(1+\log(b/|s|)\big)\big(|\nabla_\Gamma z|+|z-U|\big) dx.
\end{align*}
We split $N_a$ into $\{|s|<I_\ve^2\}$ and $\{I_\ve^2\leq|s|<a\}$. In the first part, the weight is bounded by $CI_\ve^2(1+|\log I_\ve|)$, and by the energy bound, we have
$$
\int_{N_{2b}}|\nabla_\Gamma z| dx\leq CM_0.
$$
In the second part, the logarithm is bounded by $C(1+|\log I_\ve|)$. Then by \eqref{wtilt} and $\|z-U\|_{L^1}\leq C(I_\ve+Z)$, we get
\begin{align*}
&\int_{N_a}|s|\big(1+\log(b/|s|)\big)\big(|\nabla_\Gamma z|+|z-U|\big) dx\\
&\leq CI_\ve^2(1+|\log I_\ve|)\big(M_0+I_\ve+Z\big)+C(1+|\log I_\ve|)\,a^{1/2}(I_\ve+Z).
\end{align*}
Outside $N_a$, by \eqref{outsideNa}, the contribution is bounded by $C\|\phi\|_{L^\infty}aI_\ve$. Combining these estimates with
$$
(1+|\log I_\ve|)\,a^{1/2}\leq CI_\ve^{\alpha},
$$
we obtain \eqref{harmnormal}.
\end{proof}

\subsection{Approximate backward tests on a moving surface}\label{subsec:backward}
\begin{proof}[Proof of Lemma~\ref{lem:backward}]
\step{1}{Construction of the test}
Let $M=\bigcup_iO_i$ be covered by finitely many charts, $(\rho_i)$ be a subordinate partition of unity, and $\tilde\rho_i\in C_c^\infty(O_i)$ with $\tilde\rho_i=1$ near $\supp\rho_i$. In the $i$-th chart, we extend $f_{1,i}=\rho_i\,(f_1\circ Y_{t_1})$ by zero to $\R^{d-1}$, and set
\begin{align*}
a=a_t(y,\zeta)=\big(1+g_t^{ij}(y)\zeta_i\zeta_j\big)^{1/2},\quad \Theta_q=\exp(-\sigma q\,a^3),
\end{align*}
where $g_t^{ij}$ is the inverse metric induced by $Y_t$, extended outside the chart smoothly and uniformly elliptically. For the quantization
\begin{align*}
\Op(A)\varphi(y)=(2\pi)^{-(d-1)}\int_{\R^{d-1}}\int_{\R^{d-1}}e^{i(y-z)\cdot\zeta}A(y,\zeta)\varphi(z) dz d\zeta,
\end{align*}
we define the test on $M$ by
$$
f=\sum_i\tilde\rho_i\Op(\Theta_q)f_{1,i}.
$$
It is clear that $\Theta_q$ is real, even in $\zeta$ and smooth in $t$. Moreover, for each $q>0$, $\Theta_q$ decays as $|\zeta|\to\infty$.

\step{2}{Estimates of the kernels}
Choose $\omega_1\in C_c^\infty(\R^{d-1})$ which equals one on the unit ball, and set
\begin{align*}
\omega_N(\zeta)=\omega_1(\zeta/N)-\omega_1(2\zeta/N)\qquad(N=2,4,\dots).
\end{align*}
It is clear that
\begin{align*}
\sum_N\omega_N=1,\quad \supp\omega_N\subset\{|\zeta|\simeq N\}\quad(N\geq2).
\end{align*}
Denote by $A_N$ the symbol of the $N$-th piece (including its cutoff). If
\begin{align}\label{symb}
|\pa_\zeta^\beta A_N|\leq C_\beta LN^{-|\beta|}\qquad\text{up to order }2d+2,
\end{align}
then the kernel of $\Op(A_N)$ is bounded by
\begin{align}\label{kernel}
CLN^{d-1}\big(1+N|y-z|\big)^{-2d-2},
\end{align}
and the $L^\infty$ operator norm of $\Op(A_N)$ is at most $CL$. Indeed, \eqref{kernel} can be proved by rescaling $\zeta=N\zeta'$ and integrating by parts with $(1-\Delta_{\zeta'})^{d+1}$, and the same argument works for differentiated amplitudes. Notice that on $\supp\omega_N$,
\begin{align*}
|\pa_y^\gamma\pa_t^j\pa_\zeta^\beta a|\leq C_{\gamma,j,\beta}N^{1-|\beta|}.
\end{align*}
Hence, we have \eqref{symb} with the following values of $L$:
$$
\renewcommand{\arraystretch}{1.3}
\begin{array}{c|cccc}
\text{amplitude before the dyadic cutoff} & \Theta_q & \Theta_q-1 & \pa_t\Theta_q-\sigma a^3\Theta_q & \pa_t\Theta_q\\ \hline
L & Ce^{-cqN^3} & C\min\{qN^3,1\} & Ce^{-cqN^3} & CN^3e^{-cqN^3}
\end{array}
$$
By the chain rule, these bounds still hold after any fixed number of $y$-derivatives on the amplitude, where the factors $qN^3$ are absorbed by decreasing $c$. Each $y$-derivative on the oscillation gives a factor $N$. Moreover, it holds that
$$
\sum_NN^\kappa e^{-cqN^3}\leq C_\kappa k^\kappa\qquad(\kappa>0).
$$
For $f$ itself, we regard the identity symbol summed over $N\leq k$ as one low-frequency cutoff. By rescaling, its kernel has bounded $L^1$ norm. The other low-frequency errors sum to
$$
O\Big(\sum_{N\leq k}qN^3\Big)=O(1),
$$
and the high frequencies are summed directly. Thus we get the bounds on $f$ and $\dot f$ in \eqref{bt1}.

\step{3}{Proof of \eqref{bt5}}
At $t=t_1$, we have $q=\ell^3$. Since $\tilde\rho_i=1$ on $\supp\rho_i$, the identity terms sum to $f_1$, i.e.,
$$
f(t_1)-f_1=\sum_i\tilde\rho_i\Op\big(\Theta_{\ell^3}-1\big)f_{1,i}
$$
in the charts. So it suffices to estimate the pairing of $m_1$ with each piece of $\Theta_{\ell^3}-1$. For an annular piece, we use
\begin{align*}
e^{i(y-z)\cdot\zeta}=\frac{\zeta\cdot\nabla_ye^{i(y-z)\cdot\zeta}}{i|\zeta|^2}
\end{align*}
and integrate by parts in $y$. This gains a factor $N^{-1}$, and one derivative falls on $m_1$, the cutoff or the amplitude. Then by \eqref{kernel}, the annular pairing is bounded by
$$
CN^{-1}\min\{\ell^3N^3,1\}\|m_1\|_{W^{1,1}},
$$
and the low-frequency pairing is bounded by $C\ell^3\|m_1\|_{L^1}$. Since $\sum_N\omega_N=1$ in the sense of distributions and
$$
\sum_{N\leq1/\ell}\ell^3N^2+\sum_{N>1/\ell}N^{-1}\leq C\ell,
$$
we obtain \eqref{bt5}.

\step{4}{Comparison with the true harmonic lift}
We fix one chart and one dyadic piece. Let the amplitude be $A=\Theta_q$ or $A=\pa_t\Theta_q$, and correspondingly $L_N=e^{-cqN^3}$ or $L_N=N^3e^{-cqN^3}$. Let
\begin{align*}
v_N^0(y,s)=\chi(s)\,\tilde\rho_i(y)\Op\big(e^{-|s|a}A\,\omega_N\big)f_{1,i}(y)
\end{align*}
in the tube, and $v_N^0=0$ outside. Let $v_N$ be the harmonic extension of the same trace with the Neumann condition on $\pa\Omega$. We claim that for $0\leq j\leq3$,
\begin{align}\label{v0N}
|\nabla^jv_N^0|\leq C_jL_NN^je^{-cN|s|},\quad |\nabla^j\Delta v_N^0|\leq C_jL_NN^{j+1}e^{-cN|s|}
\end{align}
uniformly up to either side of $\Gamma_t$.
The first bound follows from \eqref{kernel}, since the $y$-derivatives of $e^{-|s|a}$ only give powers of $N|s|$, which are absorbed by decreasing $c$. For the second one, note that the principal part of $\Delta$ in tubular coordinates is
$$
\pa_s^2+g_{t,s}^{ij}\pa_i\pa_j,\quad g_{t,s}^{ij}=g_t^{ij}+O(|s|).
$$
For the exponential factor, it holds that
$$
a^2-g_{t,s}^{ij}\zeta_i\zeta_j=1+O(|s|N^2),
$$
where the factor $|s|N$ is absorbed by $e^{-cN|s|}$. All the other terms put at most one tangential derivative on the oscillation.

Let $w_N=v_N-v_N^0$ be the correction. Then
\begin{align*}
\Delta w_N=-\Delta v_N^0\ \text{ in }\Omega_t^\pm,\quad w_N=0\ \text{ on }\Gamma_t,\quad \pa_\nu w_N=0\ \text{ on }\pa\Omega.
\end{align*}
Next, we show that
\begin{align}\label{wN}
\|\nabla^jw_N\|_{L^\infty(\Omega_t^\pm)}\leq C_jL_NN^{j-1},\quad 0\leq j\leq3.
\end{align}
We first consider $j=0$. Let $r\geq0$ be a function which is smooth on each closed phase, such that $r=|s|$ on $N_{2b}$, $r\geq b$ outside $N_{2b}$, and $r$ is constant near $\pa\Omega$. Let $H_D$ be the solution of
\begin{align*}
-\Delta H_D=1\ \text{ in the phase},\quad H_D=0\ \text{ on }\Gamma_t,\quad \pa_\nu H_D=0\ \text{ on }\pa\Omega.
\end{align*}
Since the boundary of each component of a phase contains a part of $\Gamma_t$, and $\Gamma_t$ stays away from $\pa\Omega$, we get $0\leq H_D\leq C$ uniformly in $t$, by the Poincar\'e inequality and elliptic regularity after pulling back by the flow. In $N_{2b}$, direct calculations give
\begin{align*}
-\Delta\Big(N^{-1}\big(1-e^{-\gamma_0Nr}\big)\Big)=(\gamma_0^2N-\gamma_0\Delta r)e^{-\gamma_0Nr}.
\end{align*}
If $N$ is large and $\gamma_0>0$ is small, it follows from \eqref{v0N} that
\begin{align*}
|\Delta v_N^0|\leq CL_N(\gamma_0^2N-\gamma_0\Delta r)e^{-\gamma_0Nr}\qquad\text{in }N_{2b}.
\end{align*}
On the other hand, $\Delta\big(N^{-1}(1-e^{-\gamma_0Nr})\big)=O(Ne^{-\gamma_0Nb})$ outside $N_{2b}$. Therefore, the function
$$
CL_N\Big(N^{-1}\big(1-e^{-\gamma_0Nr}\big)+C'Ne^{-\gamma_0Nb}H_D\Big)
$$
is a supersolution for $\pm w_N$, which vanishes on $\Gamma_t$ and has zero normal derivative on $\pa\Omega$. Then \eqref{wN} for $j=0$ follows from the comparison principle. For the finitely many small $N$, a multiple of $L_NH_D$ can be used instead.

For $1\leq j\leq3$, we rescale balls of radius $c_1/N$ to unit size. Note that each such ball meets at most one type of boundary. On these balls, the solution and the $C^{1,1/2}$ norm of the right-hand side are $O(L_N/N)$ by \eqref{v0N}. Thus, \eqref{wN} follows from the interior and boundary Schauder estimates \cite[Chapter~6]{GT}.

When $A=\pa_t\Theta_q$, we integrate $e^{-cN|s|}$ in $s$ and use \eqref{wN} to get
\begin{align*}
\|v_N\|_{L^2}\leq CL_NN^{-1/2},\quad \|\nabla v_N\|_{L^\infty}\leq CL_NN.
\end{align*}
Then \eqref{bt3} follows by summing over $N$. When $A=\Theta_q$, the rest of \eqref{bt1} is a consequence of \eqref{v0N} and \eqref{wN} with $j=1,2$.

\step{5}{Proof of \eqref{bt2}}
For each piece with $A=\Theta_q$, we have
\begin{align*}
(\pa_nv_N^0)^--(\pa_nv_N^0)^+=2\tilde\rho_i\Op\big(a\Theta_q\omega_N\big)f_{1,i}.
\end{align*}
By \eqref{wN}, we also have
\begin{align*}
\big\|\Delta_\Gamma\big((\pa_nw_N)^--(\pa_nw_N)^+\big)\big\|_{L^\infty}\leq CN^2e^{-cqN^3}.
\end{align*}
For $v_N^0$, the only third-order term in $\frac\sigma2\Delta_\Gamma\Lambda_t$ has the amplitude $-\sigma(a^2-1)a\Theta_q$. In the other terms, a derivative falls on the metric, the cutoff or the amplitude, so they are bounded by $CN^2e^{-cqN^3}$ by the kernel estimate. Note that
\begin{align*}
\pa_t\Theta_q=\sigma a^3\Theta_q+\big(\pa_t\Theta_q-\sigma a^3\Theta_q\big).
\end{align*}
Thus, the cubic term cancels after adding $\dot f$, and \eqref{bt2} follows by summing up all the pieces.

\step{6}{Proof of \eqref{bt4}}
By difference quotients in time and elliptic estimates, $H_tf$ pulled back to fixed domains by the flow is smooth in $t$. In each phase, $\pa_t(H_tf)$ is harmonic, satisfies the Neumann condition on $\pa\Omega$, and
$$
\pa_t(H_tf)=\dot f-V\,\pa_n(H_tf)^\pm\qquad\text{on }\Gamma_t.
$$
Thus $\pa_t(H_tf)-H_t\dot f$ is harmonic in each phase, satisfies the Neumann condition on $\pa\Omega$, and equals $-V\pa_n(H_tf)^\pm$ on $\Gamma_t$. By the maximum principle and the first-derivative bounds for $A=\Theta_q$, we have
$$
\|\pa_t(H_tf)-H_t\dot f\|_{L^\infty(\Omega)}\leq\|V\|_{L^\infty}\sup_\pm\|\pa_n(H_tf)^\pm\|_{L^\infty(\Gamma_t)}\leq Ck,
$$
which is \eqref{bt4}. Here we notice that $\pa_t(H_tf)$ has no singular part on $\Gamma_t$, since $H_tf$ is continuous across $\Gamma_t$.
\end{proof}

\section{Initial chemical layer and sharpness}\label{sec:layer}

In this section, we study the initial chemical layer for the centered data \eqref{centered}, and prove the sharpness of the main results. For the centered data, the interface is located correctly, but with $s=d_{\Gamma_0}$,
$$
|\mu_\ve(0)|\leq Ce^{-c|s|/\ve},\quad \bar\mu(0)=\sigma H\ \ \text{on }\Gamma_0.
$$
We will show that this mismatch relaxes on the scale $t=\ve\theta$ through the heat equation \eqref{L-heat} in the two initial phases. For a time-dependent field $v$, we denote
$$
v^\flat(\theta)=v(\ve\theta).
$$

\subsection{The initial chemical layer for centered data}\label{subsec:centered-layer}

\begin{theorem}\label{thm:layer}
Assume that the reference solution satisfies the assumptions of Theorem~\ref{thm:main1}, and let the initial data be given by
\begin{align*}
u_\ve(0)=\chi(s)\,q(s/\ve)+(1-\chi(s))U(0),\quad q(z)=\tanh(z/\sqrt2),\quad s=d_{\Gamma_0}.
\end{align*}
Then for $\Pi(r)=r$ and for $\Pi=\Phi$, it holds that
\begin{align}\label{L-phase}
\lim_{\ve\downarrow0}\frac{\|\Pi(u_\ve(0))-U(0)\|_{L^1}}{\ve}=\Hd(\Gamma_0)\int_\R|\Pi(q(z))-\sgn z| dz>0.
\end{align}
Let $m=\bar\mu(0)$ and $p_\ve=\mu_\ve-\bar\mu$. Then for every $\theta_0>0$,
\begin{align}\label{L-weak}
p_\ve^\flat\rightharpoonup p\qquad\text{in }L^2(0,\theta_0;H^1(\Omega)),
\end{align}
where $p$ solves
\begin{equation}\label{L-heat}
\left\{
\begin{aligned}
&\pa_\theta p=2\Delta p &&\text{in }\Omega_0^\pm,\\
&p=0 &&\text{on }\Gamma_0,\\
&\pa_\nu p=0 &&\text{on }\pa\Omega,\\
&p(0)=-m &&\text{in }L^2(\Omega).
\end{aligned}
\right.
\end{equation}
Here the initial value is understood in $L^2(\Omega)$, without any trace compatibility at $\theta=0$. In particular, $e=u_\ve-U$ satisfies
\begin{align}
\liminf_{\ve\downarrow0}\frac1\ve\int_0^T\|\nabla p_\ve\|_{L^2}^2 dt&\geq\frac14\|m\|_{L^2}^2>0,\label{L-lb1}\\
\liminf_{\ve\downarrow0}\frac1\ve\int_0^T\|\nabla p_\ve+e\cB\|_{L^2}^2 dt&\geq\frac14\|m\|_{L^2}^2,\label{L-lb2}\\
\liminf_{\ve\downarrow0}\frac1\ve\int_0^T\|p_\ve\|_{L^2}^2 dt&\geq\int_0^\infty\|p(\theta)\|_{L^2}^2 d\theta>0.\label{L-lb3}
\end{align}
These estimates also hold for stationary reference solutions.
\end{theorem}

\begin{proof}
\step{1}{Proof of \eqref{L-phase}}
We take $s=\ve z$ in the normal coordinates. As both functions $\Pi$ are Lipschitz on $[-1,1]$ and fix the two wells, one has
$$
\big|\Pi(q(z))-\sgn z\big|\leq Ce^{-c|z|}.
$$
Moreover, $J(y,\ve z)\to1$. Then \eqref{L-phase} follows from dominated convergence, and the positivity follows from $\Pi(q(0))=0$ and continuity. By the estimates for the centered profile in Section~\ref{subsec:main-results}, we also have $I_\ve=O(\ve)$.

\step{2}{Compactness and the boundary condition on $\Gamma_0$}
It follows from \eqref{T1-sup}, \eqref{T1-mu} and \eqref{corrdiss} that
\begin{align*}
\sup_{0\leq\theta\leq\theta_0}\|e^\flat\|_{L^2}^2\leq C\ve^{1/2},\quad \int_0^{\theta_0}\Big(\|p_\ve^\flat\|_{L^2}^2+\|\nabla p_\ve^\flat+e^\flat\cB^\flat\|_{L^2}^2\Big) d\theta\leq C.
\end{align*}
Thus, there exists a subsequence such that $p_\ve^\flat\rightharpoonup p$ in $L^2(0,\theta_0;H^1(\Omega))$. As $\bar\mu$ is continuous and smooth on both sides, by dominated convergence, we get
\begin{align*}
\bar\mu^\flat\to m\qquad\text{strongly in }L^2(0,\theta_0;H^1(\Omega)).
\end{align*}
Moreover, the region swept by $\Gamma_t$ for $t\leq\ve\theta_0$ has volume $O(\ve)$, and hence
$$
u_\ve^\flat\to U(0)\qquad\text{in }L^\infty(0,\theta_0;L^2(\Omega)).
$$

For $Y\in C_c^\infty(\Omega;\R^d)$, the diffuse stress identity gives
\begin{align}\label{stress-flat}
\int_\Omega u_\ve^\flat\Div(\mu_\ve^\flat Y) dx=\int_\Omega T_\ve^\flat:\nabla Y dx.
\end{align}
Let $\beta\in C_c^\infty((0,\theta_0))$. We multiply \eqref{stress-flat} by $\beta(\theta)$ and integrate in $\theta$. Since $u_\ve^\flat\to U(0)$ strongly in $L^\infty(0,\theta_0;L^2(\Omega))$ and $\mu_\ve^\flat=p_\ve^\flat+\bar\mu^\flat\rightharpoonup p+m$ weakly in $L^2(0,\theta_0;H^1(\Omega))$, the left-hand side converges to
$$
\int_0^{\theta_0}\beta\int_\Omega U(0)\Div\big((p+m)Y\big) dx d\theta=-2\int_0^{\theta_0}\beta\int_{\Gamma_0}(p+m)\,Y\cdot n dS d\theta.
$$
By \eqref{T1-measures}, which is uniform in time, the right-hand side converges to
$$
c_0\int_0^{\theta_0}\beta\int_{\Gamma_0}\Div_{\Gamma_0}Y dS d\theta,\quad c_0\int_{\Gamma_0}\Div_{\Gamma_0}Y dS=-c_0\int_{\Gamma_0}H\,Y\cdot n dS=-2\int_{\Gamma_0}m\,Y\cdot n dS,
$$
where we used integration by parts on the closed surface $\Gamma_0$ and $m=\sigma H=\frac{c_0}2H$ on $\Gamma_0$. Here the integrals on $\Gamma_0$ are understood by the $H^1$ trace. Since $\beta$ and the normal component of $Y$ on $\Gamma_0$ are arbitrary, we get
$$
p=0\quad\text{on }\Gamma_0\ \text{ for a.e.\ }\theta.
$$

\step{3}{The equation in the bulk and the initial value}
Let $\varphi\in C^\infty(\bar\Omega)$ vanish near $\Gamma_0$. Note that no boundary condition is imposed on $\pa\Omega$. For $\ve$ small, there is a fixed $a\in(0,b)$ with $\supp\varphi\cap N_a(\ve\theta)=\emptyset$ for $0\leq\theta\leq\theta_0$, and on $\supp\varphi$,
\begin{align*}
1-|\xi|\geq c_a>0,\quad |\xi\cdot\nabla\psi(u_\ve)|\leq|\xi|\,\frac12(a_1^2+a_2^2),
\end{align*}
which implies
$$
\int_{\supp\varphi}W(u_\ve^\flat) dx\leq C_a\ve G^\flat\leq C_a\ve^2.
$$
Thanks to \eqref{Pa} and \eqref{Requiv}, the measure of the wrong phase $\{z_0\neq U\}$ on $\supp\varphi$ is at most $C_a\ve^{1+1/(2d)}$. For $v=\pm1$, it holds that
$$
|W'(r)-2(r-v)|\leq CW(r)+C\,\mathbf 1_{\{\sgn r\neq v\}},
$$
because the left-hand side vanishes quadratically at $v$ and grows cubically. Hence, uniformly for $0\leq\theta\leq\theta_0$, we get
$$
\int_{\supp\varphi}|W'(u_\ve^\flat)-2e^\flat| dx=o(\ve).
$$
We test the chemical relation with $\varphi$. Notice that the gradient term is $O(\ve^{1/2})$ by the energy bound. Then we obtain
\begin{align}\label{b-eps}
b_\ve(\theta):=\frac1\ve\int_\Omega e^\flat\varphi dx=\frac12\int_\Omega\mu_\ve^\flat\varphi dx+o(1)\qquad\text{in }L^\infty(0,\theta_0).
\end{align}
By the equation $\pa_te=\Delta_Np_\ve$ and the exponential decay of the centered profile away from $\Gamma_0$, we have
\begin{align*}
b_\ve'=-\int_\Omega\nabla p_\ve^\flat\cdot\nabla\varphi dx,\quad b_\ve(0)\to0.
\end{align*}
Thus, by \eqref{b-eps}, along the subsequence we have
\begin{align*}
b_\ve\rightharpoonup\frac12\int_\Omega(p+m)\varphi dx\qquad\text{weakly in }H^1(0,\theta_0).
\end{align*}
Passing to the limit in $b_\ve'$ and $b_\ve(0)$, we get
\begin{align}\label{L-weakform}
\int_\Omega\big(p(\theta)+m\big)\varphi dx=-2\int_0^\theta\int_\Omega\nabla p(r)\cdot\nabla\varphi dx dr.
\end{align}
Moreover, such $\varphi$ are dense in
$$
H^1_{\Gamma_0}(\Omega)=\{v\in H^1(\Omega):\ v=0\text{ on }\Gamma_0\}.
$$
Indeed, let $v\in H^1_{\Gamma_0}(\Omega)$, and let $\chi_a$ be a cutoff with $\chi_a=0$ for $|s|<a$ and $\chi_a=1$ for $|s|>2a$. As $v$ has zero trace on $\Gamma_0$, integrating along the normals gives
$$
a^{-2}\int_{N_{2a}(0)}|v|^2 dx\leq C\int_{N_{2a}(0)}|\nabla v|^2 dx,
$$
which implies
$$
\|\nabla(\chi_av-v)\|_{L^2}\leq\|\nabla v\|_{L^2(N_{2a}(0))}+\frac Ca\|v\|_{L^2(N_{2a}(0))}\leq C\|\nabla v\|_{L^2(N_{2a}(0))}\to0
$$
as $a\downarrow0$. Thus $\chi_av\to v$ in $H^1(\Omega)$. Then we use a smooth approximation up to $\pa\Omega$ and a second cutoff. As a result, \eqref{L-weakform} holds for all $\varphi\in H^1_{\Gamma_0}(\Omega)$ and a.e.\ $\theta$. This is the weak form of \eqref{L-heat} with the Neumann condition on $\pa\Omega$.

\step{4}{Uniqueness and the dissipation}
As $H^1(\Omega)\hookrightarrow L^2(\Omega)$ is compact and nonzero constants are not in $H^1_{\Gamma_0}(\Omega)$, a standard contradiction argument gives
\begin{align*}
\|v\|_{L^2}^2\leq C\int_\Omega|\nabla v|^2 dx\qquad(v\in H^1_{\Gamma_0}(\Omega)).
\end{align*}
Since $|\Gamma_0|=0$, $H^1_{\Gamma_0}(\Omega)$ is dense in $L^2(\Omega)$, and the inverse of the Dirichlet form is a compact, positive and self-adjoint operator on $L^2(\Omega)$. Let $(\varphi_k)$ be the orthonormal eigenbasis:
\begin{align*}
\int_\Omega\nabla\varphi_k\cdot\nabla v dx=\lambda_k\int_\Omega\varphi_kv dx\quad(v\in H^1_{\Gamma_0}(\Omega)),\quad 0<\lambda_1\leq\lambda_2\leq\cdots.
\end{align*}
Taking $\varphi=\varphi_k$ in \eqref{L-weakform} and setting $p_k(\theta)=\int_\Omega p(\theta)\varphi_k dx$, we find
$$
p_k(\theta)+m_k=-2\lambda_k\int_0^\theta p_k(r) dr,\quad m_k=\int_\Omega m\varphi_k dx,
$$
which gives $p_k(\theta)=-m_ke^{-2\lambda_k\theta}$, i.e.,
\begin{align*}
p(\theta)=-\sum_{k\geq1}m_k\,e^{-2\lambda_k\theta}\varphi_k.
\end{align*}
The series is continuous in $L^2$ up to $\theta=0$, where its value is $-m$. Moreover, by orthogonality, we have
$$
\int_0^\infty\Big\|\nabla\sum_{k\geq K}m_ke^{-2\lambda_k\theta}\varphi_k\Big\|_{L^2}^2 d\theta=\sum_{k\geq K}\lambda_k|m_k|^2\int_0^\infty e^{-4\lambda_k\theta} d\theta=\frac14\sum_{k\geq K}|m_k|^2\to0
$$
as $K\to\infty$. So the partial sums converge in $L^2(0,\infty;H^1_{\Gamma_0}(\Omega))$. So the limit is unique, \eqref{L-weak} holds for the whole family and all $\theta_0$, and
\begin{align}\label{heat-energy}
\int_0^{\theta_0}D(p(\theta)) d\theta=\frac14\big(\|m\|_{L^2}^2-\|p(\theta_0)\|_{L^2}^2\big),\quad \int_0^\infty\|p(\theta)\|_{L^2}^2 d\theta=\frac14\sum_k\frac{|m_k|^2}{\lambda_k}.
\end{align}
Next, we show that $m\neq0$. Otherwise, $H=0$ on $\Gamma_0$, and then $\Delta_{\Gamma_0}x=Hn=0$. So the coordinate functions are harmonic on the compact hypersurface $\Gamma_0$, and they are constant on each component of $\Gamma_0$, which is impossible.

Fix $\theta_0$. We restrict the time integrals in \eqref{L-lb1}--\eqref{L-lb3} to $(0,\ve\theta_0)$ and change variables. Notice that
\begin{align*}
e^\flat\cB^\flat\to0\qquad\text{strongly in }L^2(0,\theta_0;L^2(\Omega)).
\end{align*}
Thus, the three lower bounds follow from weak lower semicontinuity and \eqref{heat-energy}, by letting $\theta_0\to\infty$.
\end{proof}

\subsection{Strong convergence on the initial timescale}\label{subsec:strong-layer}
We keep the assumptions and notation of Theorem~\ref{thm:layer}. The next theorem shows that, on every bounded interval of the rescaled time, the whole dissipation of the chemical potential difference comes from the bulk heat equation.

\begin{theorem}\label{thm:layer-energy}
For every $\theta_0>0$,
\begin{align}
p_\ve^\flat&\to p\qquad\text{strongly in }L^2(0,\theta_0;H^1(\Omega)),\label{L-strong}\\
\sup_{0\leq\theta\leq\theta_0}\Big|\frac{G^\flat(\theta)}{\ve}-\frac14\|m+p(\theta)\|_{L^2}^2\Big|&\to0.\label{L-G}
\end{align}
Consequently,
\begin{align*}
\lim_{\theta_0\to\infty}\lim_{\ve\downarrow0}\frac1\ve\int_0^{\ve\theta_0}D(p_\ve(t)) dt=\frac14\|m\|_{L^2}^2,
\end{align*}
and the same iterated limit holds with $\|\nabla p_\ve+e\cB\|_{L^2}^2$ in place of $D(p_\ve)$.
\end{theorem}

\begin{proof}
\step{1}{The uniform moment estimate}
It follows from \eqref{Zfinal} that $Z\leq C\ve$ on $[0,T]$. Let $a=I_\ve^{1/(6d)}$ as before. We use $\|z-U\|_{L^1}\leq C\ve$ in $N_a$ and \eqref{outsideNa} outside $N_a$ to get, uniformly for $0\leq t\leq T$,
\begin{align}\label{L-moment}
\int_\Omega\tau|z-U| dx=o(\ve).
\end{align}

\step{2}{The lower bound of $G$}
Recall that $Q$ is given in \eqref{Q} and satisfies $|Q'|\leq1/\sqrt2$. Writing $u=u_\ve$, we set
\begin{align*}
r_\ve=\frac{\sqrt{2W(u)}}{\ve}-\xi\cdot\nabla u,\quad \omega_\ve=Q'(u)\,r_\ve.
\end{align*}
Thanks to \eqref{CS} and the chain rule, it holds that
\begin{align}\label{omega}
\|\omega_\ve\|_{L^2}^2\leq\frac12\|r_\ve\|_{L^2}^2\leq\frac G\ve,\quad \frac{u-z}{\ve}=\omega_\ve+\xi\cdot\nabla Q(u).
\end{align}
Note that the values of $Q'$ at the two wells do not matter in the chain rule, as $\nabla u=0$ a.e.\ on these level sets. In addition, \eqref{wells} gives
\begin{align*}
\|\omega_\ve\|_{L^2}\leq C,\quad \|Q(u)\|_{L^1}\leq C\|u-z_0\|_{L^1}\leq C\ve.
\end{align*}
Hence, after integration by parts, the gradient term in \eqref{omega} only contributes $O(\ve)$ when it is tested against functions with uniformly bounded $W^{1,\infty}$ norm.

For every fixed $\varphi\in L^2(\Omega)$, we claim that
\begin{align}\label{omega-lim}
\sup_{0\leq\theta\leq\theta_0}\Big|\int_\Omega\Big(\omega_\ve^\flat(\theta)-\frac12\big(m+p(\theta)\big)\Big)\varphi dx\Big|\to0.
\end{align}
We first consider smooth $\varphi$ vanishing near $\Gamma_0$. Then \eqref{L-moment} gives
$$
\int_{\supp\varphi}|z-U| dx=o(\ve)\qquad\text{uniformly in }\theta.
$$
Thus, uniformly in $\theta$, we get
$$
\int_\Omega\omega_\ve^\flat(\theta)\varphi dx=b_\ve(\theta)+o(1),
$$
where $b_\ve$ is defined in \eqref{b-eps}. As the embedding of $H^1(0,\theta_0)$ into $C([0,\theta_0])$ is compact, the weak convergence of $b_\ve$ in $H^1(0,\theta_0)$ yields
\begin{align*}
b_\ve\to\frac12\int_\Omega(p+m)\varphi dx\qquad\text{uniformly on }[0,\theta_0].
\end{align*}
So the claim holds on a dense class, and then for all $\varphi$ by the uniform $L^2$ bounds. Moreover, a finite approximation argument shows that the convergence is also uniform for tests in compact subsets of $L^2(\Omega)$.

Now let $w=m+p$. It is clear that $\{w(\theta)\}_{0\leq\theta\leq\theta_0}$ is compact in $L^2(\Omega)$. We expand $\|\omega_\ve^\flat-w/2\|_{L^2}^2\geq0$ and use \eqref{omega} and \eqref{omega-lim} to get, uniformly on $[0,\theta_0]$,
\begin{align}\label{G-lower}
\frac{G^\flat}{\ve}\geq\int_\Omega\omega_\ve^\flat w dx-\frac14\|w\|_{L^2}^2=\frac14\|w\|_{L^2}^2+o(1).
\end{align}

\step{3}{The balance of the excess energy}
We define
$$
\cL=F_\ve(u)-F_*-\int_\Omega e\bar\mu dx.
$$
It follows from \eqref{Wout} and $|\psi(u)-\sigma(z+1)|\leq CW(u)\mathbf 1_{\{|u|>1\}}$ that
$$
\|\psi(u)-\sigma(z+1)\|_{L^1}=O(\ve^2).
$$
After integrating the calibration term by parts as in \eqref{calib-ibp}, we find
\begin{align*}
\cL=G-\int_\Omega(z-U)(\sigma\Div\xi+\bar\mu) dx-\int_\Omega(u-z)\bar\mu dx+O(\ve^2).
\end{align*}
By $\sigma\Div\xi+\bar\mu=0$ on the interface and \eqref{L-moment}, the first integral is $o(\ve)$. For the second one, we use \eqref{omega} with the Lipschitz test $\bar\mu$, \eqref{omega-lim} and $\bar\mu^\flat\to m$ uniformly. Then we have, uniformly in $\theta$,
\begin{align}\label{excess}
\frac{\cL^\flat}{\ve}=\frac{G^\flat}{\ve}-\frac12\int_\Omega m\,w dx+o(1)\geq\frac14\big(\|p(\theta)\|_{L^2}^2-\|m\|_{L^2}^2\big)+o(1).
\end{align}
At $\theta=0$, it holds that $w(0)=0$ and $G(0)=O(\ve^2)$, and then $\cL(0)/\ve\to0$ by the equality in \eqref{excess}.

By the energy identities of both flows and the equation for $e$, we have
\begin{align*}
\cL'=-D(p_\ve)-\int_\Omega\nabla p_\ve\cdot\nabla\bar\mu dx-\int_\Omega e\,\pa_t\bar\mu dx.
\end{align*}
Here the product rule follows by time regularization, using
\begin{align*}
e\in H^1(0,T;H^1(\Omega)')\cap C([0,T];L^2(\Omega)),\quad \bar\mu\in L^2(0,T;H^1(\Omega))\cap H^1(0,T;L^2(\Omega)).
\end{align*}
After rescaling, the last integral tends to zero uniformly by \eqref{T1-sup}. For the mixed gradient term, we use $\bar\mu^\flat\to m$ strongly in $L^2(0,\theta_0;H^1(\Omega))$ and
\begin{align*}
\int_\Omega\nabla p(\theta)\cdot\nabla m dx=0\qquad\text{for almost every }\theta,
\end{align*}
which follows from the harmonicity of $m$, the condition on $\pa\Omega$ and the zero trace of $p$. The time primitives converge at every time by weak convergence, and the Cauchy--Schwarz inequality gives them a uniform $\frac12$-H\"older bound. Thus, we obtain
\begin{align*}
\sup_{0\leq\theta\leq\theta_0}\Big|\int_0^\theta\int_\Omega\nabla p_\ve^\flat\cdot\nabla\bar\mu^\flat dx dr\Big|\to0.
\end{align*}
Combining this with the identity for $\cL'$, we deduce that, uniformly on $[0,\theta_0]$,
\begin{align}\label{excess-diss}
\frac{\cL^\flat(\theta)}{\ve}=-\int_0^\theta D(p_\ve^\flat(r)) dr+o(1).
\end{align}

\step{4}{Proof of \eqref{L-strong} and \eqref{L-G}}
Taking $\theta=\theta_0$ in \eqref{excess} and \eqref{excess-diss}, and using \eqref{heat-energy}, we get
\begin{align*}
\limsup_{\ve\downarrow0}\int_0^{\theta_0}D(p_\ve^\flat) d\theta\leq\int_0^{\theta_0}D(p) d\theta,
\end{align*}
which, together with the weak convergence, implies that the gradients converge strongly. In order to recover the spatial constants, we fix a smooth compactly supported vector field $Y$ with $Y=n$ on $\Gamma_0$, and claim that
\begin{align*}
\int_{\Gamma_0}p_\ve^\flat dS\to0\qquad\text{strongly in }L^2(0,\theta_0).
\end{align*}
Indeed, in the stress identity \eqref{stress-flat}, the stress term converges uniformly. Replacing $u_\ve^\flat$ by $U(0)$ in the other term costs in $L^2(0,\theta_0)$ at most
\begin{align*}
C\|u_\ve^\flat-U(0)\|_{L^\infty(0,\theta_0;L^2(\Omega))}\,\|\mu_\ve^\flat\|_{L^2(0,\theta_0;H^1(\Omega))}=o(1),
\end{align*}
and $\bar\mu^\flat\to m$ strongly in $L^2(0,\theta_0;H^1(\Omega))$. By Poincar\'e's inequality and the trace estimate (subtracting the volume mean), we have
\begin{align*}
\|v\|_{H^1}\leq C\Big(\|\nabla v\|_{L^2}+\Big|\int_{\Gamma_0}v dS\Big|\Big).
\end{align*}
This proves \eqref{L-strong}. As the gradients converge strongly, the time integrals in \eqref{excess-diss} converge uniformly. Then \eqref{L-G} follows from the equality in \eqref{excess} and \eqref{heat-energy}. The iterated limits follow from the same formulas and
$$
e^\flat\cB^\flat\to0\qquad\text{in }L^2(0,\theta_0;L^2(\Omega)).
$$
\end{proof}

Let us explain why the initial order of the calibration is lost. For each fixed $\theta>0$, we infer from \eqref{L-G} and the eigenfunction expansion in the proof of Theorem~\ref{thm:layer} that
\begin{align*}
\lim_{\ve\downarrow0}\frac{G(\ve\theta)}{\ve}=\frac14\sum_{k\geq1}|m_k|^2\big(1-e^{-2\lambda_k\theta}\big)^2>0,
\end{align*}
since $m\neq0$ and $\lambda_k>0$. Hence, even for centered data with $G(0)=O(\ve^2)$, the bound $\sup_{0\leq t\leq T}G=O(\ve^2)$ fails, and so does the same bound for any functional bounded from below by $cG$ with $c>0$. Still, we have $Z\leq C\ve$ by \eqref{Zfinal}.

\begin{corollary}\label{cor:correction}
Let $P(\theta)=\int_0^\theta p(r) dr$, and assume the same conditions as in Theorem~\ref{thm:layer-energy}. Then for every $\theta_0>0$,
\begin{align}\label{L-correction}
\frac{e(\ve\theta)}{\ve}\to\Delta_NP(\theta)=\frac12\big(p(\theta)+m\big) dx+[\pa_nP(\theta)]\,\Hd\mres\Gamma_0\qquad\text{in }C([0,\theta_0];H^1(\Omega)'),
\end{align}
and also against continuous tests, uniformly in $\theta\in[0,\theta_0]$. Moreover, the two terms on the right-hand side of \eqref{L-correction} have opposite masses.
\end{corollary}

\begin{proof}
For the centered data, we claim that
\begin{align}\label{e0dual}
\|e(0)\|_{H^1(\Omega)'}\leq C\ve^{3/2}.
\end{align}
Indeed, let $\varphi$ be smooth. In the normal integral of $e(0)\varphi$, we split $\varphi(y,s)=\varphi(y,0)+(\varphi(y,s)-\varphi(y,0))$. Since
\begin{align*}
|\varphi(y,s)-\varphi(y,0)|\leq|s|^{1/2}\|\pa_s\varphi(y,\cdot)\|_{L^2(-2b,2b)},\quad |e(0)|\leq Ce^{-c|s|/\ve},
\end{align*}
the second part is bounded by
\begin{align*}
C\int_M\|\pa_s\varphi(y,\cdot)\|_{L^2(-2b,2b)} dS_0\int_\R|s|^{1/2}e^{-c|s|/\ve} ds\leq C\ve^{3/2}\|\varphi\|_{H^1}.
\end{align*}
For the first part, we use the oddness of $q-\sgn$ on the core, $J-1=O(|s|)$ and the exponential tails to get the bound $C\ve^2\|\varphi\|_{H^1}$. This proves \eqref{e0dual}. Note that
\begin{align*}
\frac{e(\ve\theta)}{\ve}=\frac{e(0)}{\ve}+\Delta_N\int_0^\theta p_\ve^\flat(r) dr.
\end{align*}
Then the convergence in $C([0,\theta_0];H^1(\Omega)')$ follows from \eqref{e0dual} and \eqref{L-strong}. Moreover, it follows from \eqref{L-weakform} that
\begin{align*}
2\Delta P(\theta)=p(\theta)+m\ \text{ in }\Omega_0^\pm,\quad P(\theta)=0\ \text{ on }\Gamma_0,\quad \pa_\nu P(\theta)=0\ \text{ on }\pa\Omega.
\end{align*}
As $\Gamma_0$ stays away from $\pa\Omega$, we know from elliptic regularity that $P(\theta)$ is piecewise $H^2$, uniformly for $\theta\in[0,\theta_0]$. Then the formula in \eqref{L-correction} follows from integration by parts, where the jump is taken as exterior minus interior. Taking the test function $1$, we get
\begin{align*}
\frac12\int_\Omega\big(p(\theta)+m\big) dx+\int_{\Gamma_0}[\pa_nP(\theta)] dS=0.
\end{align*}
Finally, by \eqref{Zfinal}, $e(\ve\theta)/\ve$ is bounded in total variation, and thus the convergence against continuous tests follows by approximation.
\end{proof}

\subsection{Consequences for the original time interval}\label{subsec:consequences}
\begin{proof}[Completion of the proof of Corollary~\ref{cor:centered}]
By Theorem~\ref{thm:layer}, we already have the lower bounds for the potential and its gradient. For the time derivative, we take $p_\ve-\mean{p_\ve}$ as a test function in $\pa_te=\Delta_Np_\ve$, and get by Poincar\'e's inequality that
\begin{align*}
\|\nabla p_\ve\|_{L^2}^2=-\langle\pa_te,p_\ve-\mean{p_\ve}\rangle\leq C\|\pa_te\|_{H^1(\Omega)'}\|\nabla p_\ve\|_{L^2},
\end{align*}
which implies $\|\pa_te\|_{H^1(\Omega)'}\geq c\|\nabla p_\ve\|_{L^2}$.

For the energy, we first notice that
$$
F_\ve(u_\ve(0))-F_*(0)=O(\ve^2).
$$
This is because the density $q'(z)^2$ of the profile in \eqref{centered} is even, the term of $J(y,s)$ linear in $s$ integrates to zero on the core, and the cutoff errors are exponentially small. We subtract the sharp energy identity from the diffuse one and rescale time. Then it follows from \eqref{L-strong} and $\int_\Omega\nabla p\cdot\nabla m dx=0$ that, for each fixed $\theta_0>0$,
\begin{align}\label{L-energy-drop}
\lim_{\ve\downarrow0}\frac{F_\ve(u_\ve(\ve\theta_0))-F_*(\ve\theta_0)}{\ve}=-\int_0^{\theta_0}D(p(\theta)) d\theta=-\frac14\big(\|m\|_{L^2}^2-\|p(\theta_0)\|_{L^2}^2\big)<0,
\end{align}
where the strict inequality is due to $\lambda_1>0$ and $m\neq0$. Then the remaining lower bound follows.
\end{proof}

\begin{corollary}\label{cor:stationary}
Consider the data \eqref{centered}. If $V=0$ on $[0,T]$, then
\begin{align}\label{L-total}
\lim_{\ve\downarrow0}\frac1\ve\int_0^TD(\mu_\ve-\bar\mu) dt=\frac14\|\bar\mu(0)\|_{L^2}^2.
\end{align}
\end{corollary}

\begin{proof}
Since $V=0$, it follows from \eqref{dtU} that $\bar\mu$ is spatially constant. Its trace is fixed, so it does not depend on time either. Thus, $\bar\mu=m$ and
$$
\cL'=-D(p_\ve).
$$
Using the expansion of $\cL$ before \eqref{excess}, the identity \eqref{omega} and \eqref{L-moment} at $t=T$, we get
\begin{align*}
\frac{\cL(T)}{\ve}\geq\|\omega_\ve(T)\|_{L^2}^2-\int_\Omega\omega_\ve(T)\,m dx+o(1)\geq-\frac14\|m\|_{L^2}^2+o(1),
\end{align*}
where we only used $Z+R\leq C\ve$ at $t=T$. This along with $\cL(0)=o(\ve)$ gives
\begin{align*}
\frac1\ve\int_0^TD(p_\ve) dt=\frac{\cL(0)-\cL(T)}{\ve}\leq\frac14\|m\|_{L^2}^2+o(1).
\end{align*}
This is the upper bound in \eqref{L-total}. The lower bound is just \eqref{L-lb1}.
\end{proof}

For moving references, the above argument still gives a lower bound on $[0,T]$ and the exact limit on the initial timescale, but it misses the contribution of times of order one.

\subsection{Displaced initial layers}\label{subsec:displaced}
In this subsection, we shift the starting time of a fixed smooth motion.

\begin{proposition}\label{prop:displaced}
Assume that $V\not\equiv0$ on $[0,T]$. Then there exist smooth data, which are constant near $\pa\Omega$ and satisfy $I_\ve\leq C\ve$, such that for all sufficiently small $\ve$, we have
\begin{align*}
\min\Big\{\sup_t\|e(t)\|_{L^1},\ \sup_t\|e(t)\|_{L^2}^2,\ \sup_t|F_\ve(u_\ve(t))-F_*(t)|\Big\}&\geq c\ve^{1/2},\\
\|\mu_\ve-\bar\mu\|_{L^2L^2}\geq c\ve^{1/2},\quad \|\nabla(\mu_\ve-\bar\mu)\|_{L^2L^2}&\geq c\ve^{1/4},
\end{align*}
where $e=u_\ve-U$ and the norms are taken over $[0,T]$. The last bound also holds for $\|\pa_te\|_{L^2(H^1)'}$ with another constant. Hence the powers in \eqref{T1-sup}--\eqref{T1-grad} are optimal in the class $I_\ve=O(\ve)$. Compared with Corollary~\ref{cor:centered}, the difference comes from $Z(0)$, since this class allows $Z(0)$ of order $\ve^{1/2}$ by \eqref{Requiv}.
\end{proposition}

\begin{proof}
\step{1}{Time shifts of the sharp solution}
Take $[t_a,t_b]\subset(0,T)$ such that
$$
\int_{t_a}^{t_b}\int_{\Gamma_t}|V|^3 dS dt>0.
$$
For $t\in[t_a,t_b]$ and small $\ell>0$, we write $\Gamma_{t+\ell}$ as a normal graph over $\Gamma_t$:
$$
\Gamma_{t+\ell}=\big\{y+\big(\ell V(y,t)+O(\ell^2)\big)n(y,t):\ y\in\Gamma_t\big\}.
$$
Let $S_\ell(t)$ be the strip between $\Gamma_t$ and $\Gamma_{t+\ell}$. Then $|U(t+\ell)-U(t)|=2\cdot\mathbf 1_{S_\ell(t)}$, and
\begin{align*}
\|U(t+\ell)-U(t)\|_{L^1}=2|S_\ell(t)|=2\ell\int_{\Gamma_t}|V| dS+O(\ell^2)=\frac12\|U(t+\ell)-U(t)\|_{L^2}^2.
\end{align*}
Since $\bar\mu$ is continuous and $[\nabla\bar\mu]=[\pa_n\bar\mu]n=-2Vn$, by the smooth one-sided extensions, we have
$$
|\nabla\bar\mu(t+\ell)-\nabla\bar\mu(t)|=\left\{
\begin{aligned}
&2|V|+O(\ell)&&\text{in }S_\ell(t),\\
&O(\ell)&&\text{outside }S_\ell(t),
\end{aligned}
\right.
$$
where $V$ is evaluated at the foot point on $\Gamma_t$. As
$$
\int_{S_\ell(t)}4|V|^2 dx=4\ell\int_{\Gamma_t}|V|^3 dS+O(\ell^2),
$$
we get
\begin{align}\label{shift-grad}
\int_{t_a}^{t_b}\|\nabla\bar\mu(t+\ell)-\nabla\bar\mu(t)\|_{L^2}^2 dt=4\ell\int_{t_a}^{t_b}\int_{\Gamma_t}|V|^3 dS dt+O(\ell^2).
\end{align}
Since $\bar\mu^+=\bar\mu^-$ on $\Gamma_t$ and $\pa_tY_t=Vn$, one has
$$
0=\frac{d}{dt}\big(\bar\mu^+-\bar\mu^-\big)(Y_t(y),t)=[\pa_t\bar\mu]+V[\pa_n\bar\mu],
$$
which gives $[\pa_t\bar\mu]=-V[\pa_n\bar\mu]=2V^2$. Thus $\pa_t\bar\mu\neq0$, and
$$
\frac{\bar\mu(t+\ell)-\bar\mu(t)}{\ell}\to\pa_t\bar\mu\qquad\text{in }L^2((t_a,t_b)\times\Omega).
$$
In addition, $F_*'=-\|\nabla\bar\mu\|_{L^2}^2<0$ if $V\neq0$. Therefore, the sharp differences in the first two lines of the proposition are not less than $c_0'\ell$ for some $c_0'>0$.

\step{2}{Construction of the displaced data}
Let $\ell=L\ve^{1/2}$, where $L$ is large and fixed. Let $u_\ve(0)$ be the profile \eqref{centered} centered on $\Gamma_\ell$. Then
$$
\cX\big(\ell,u_\ve(0)\big)\leq C\ve,\quad \|u_\ve(0)-U(\ell)\|_{L^1}\leq C\ve
$$
uniformly in $\ell$. Relative to $\Gamma_0$, as $\tau\leq C\ell$ in $S_\ell(0)$, one has
$$
\int_\Omega\tau|u_\ve(0)-U(0)| dx\leq2\int_{S_\ell(0)}\tau dx+\|u_\ve(0)-U(\ell)\|_{L^1}\leq C(\ell^2+\ve).
$$
For the calibration, let $n_\ell$ be the normal of $\Gamma_\ell$. As the normal fields are smooth and $\eta'(0)=0$, at distance $s$ along a normal to $\Gamma_\ell$, we have
$$
1-\xi(\cdot,0)\cdot n_\ell\leq C(s^2+\ell^2).
$$
Then up to exponentially small cutoff errors, it holds that
\begin{align*}
G(0)\leq C\int_\Omega\ve^{-1}q'(s/\ve)^2(s^2+\ell^2) dx\leq C(\ell^2+\ve^2).
\end{align*}
Together with the above bound, we get $I_\ve\leq C(\ell^2+\ve)=C(1+L^2)\ve$.

\step{3}{Comparison with the shifted reference}
On $[\ell,T]$, we compare $u_\ve(t-\ell)$ with the reference solution at time $t$. The constants do not depend on $\ell$. Indeed, the coordinates, the averaging operators and the differential inequality are the same as on $[0,T]$, and the Gr\"onwall argument can start at any time. So for $t\in[t_a,t_b]$, the errors of $u_\ve(t)$ relative to the reference at time $t+\ell$ satisfy the upper bounds of Theorem~\ref{thm:main1} with initial error at most $C\ve$, independently of $L$. For example, by \eqref{T1-sup} and the reverse triangle inequality, we have
$$
\|u_\ve(t)-U(t)\|_{L^1}\geq\|U(t+\ell)-U(t)\|_{L^1}-\|u_\ve(t)-U(t+\ell)\|_{L^1}\geq\|U(t+\ell)-U(t)\|_{L^1}-C\ve^{1/2}.
$$
In the same way, we get the lower bounds
$$
\begin{aligned}
&c_1\ell-C_1\ve^{1/2} &&\text{for the phase in }L^1\text{, the energy and the potential},\\
&c_2\ell^{1/2}-C_2\ve^{1/4} &&\text{for the phase in }L^2\text{ and the potential gradient}.
\end{aligned}
$$
We first take $L$ large, and then take $\ve$ small such that $t_b+\ell<T$. Finally, we have $\pa_te=\Delta_N(\mu_\ve-\bar\mu)$. For every $w\in H^1(\Omega)$, testing with $w-\mean{w}$ gives
$$
\|\Delta_Nw\|_{H^1(\Omega)'}\geq c\|\nabla w\|_{L^2},
$$
which implies the bound for $\pa_te$.
\end{proof}

We give an example of a nonstationary reference solution. Let $\Omega=B_{R_1}(0)$ and
$$
\Omega_t^-=\{r_-(t)<|x|<r_+(t)\},\quad 0<r_-(0)<r_+(0)<R_1.
$$
Let $\Upsilon(r)=\log r$ for $d=2$ and $\Upsilon(r)=r^{2-d}/(2-d)$ for $d\geq3$, so that $\Upsilon'(r)=r^{1-d}$. Then
\begin{align*}
\bar\mu=\frac{\sigma(d-1)}{r_-}\ \text{ in the core},\quad \bar\mu=-\frac{\sigma(d-1)}{r_+}\ \text{ in the outer phase},\quad \bar\mu=a+b\,\Upsilon(|x|)\ \text{ in the shell},
\end{align*}
where $a$ is determined by the continuity of $\bar\mu$, and
$$
b=-\frac{\sigma(d-1)\big(r_-^{-1}+r_+^{-1}\big)}{\Upsilon(r_+)-\Upsilon(r_-)}<0.
$$
On the inner sphere, $n=-x/|x|$ and $r_-'=-V$; on the outer sphere, $n=x/|x|$ and $r_+'=V$. Since $\pa_r\bar\mu=0$ in the core and in the outer phase, by $V=-\frac12[\pa_n\bar\mu]$, \eqref{MS} becomes
\begin{align*}
r_-'=\frac12\,\pa_r\bar\mu^-(r_-)=\frac b2\,r_-^{1-d},\quad r_+'=\frac12\,\pa_r\bar\mu^-(r_+)=\frac b2\,r_+^{1-d}.
\end{align*}
For $0<r_-<r_+<R_1$, the right-hand sides are smooth and negative. Hence we obtain a smooth nonstationary solution for a short time.

\begin{corollary}\label{cor:obstruction}
Assume that the reference solution is nonstationary. Then there is no nonnegative, absolutely continuous functional $\mathcal Y_\ve$ such that, uniformly on the data class of Proposition~\ref{prop:displaced},
\begin{align*}
\mathcal Y_\ve(0)\leq CI_\ve,\quad \mathcal Y_\ve'+c\,D(\mu_\ve-\bar\mu)\leq C\,\mathcal Y_\ve+C\ve
\end{align*}
with fixed $c>0$ and $C<\infty$.
\end{corollary}

\begin{proof}
Suppose that such $\mathcal Y_\ve$ exists. Then
$$
\frac{d}{dt}\big(e^{-Ct}\mathcal Y_\ve\big)+c\,e^{-Ct}D(\mu_\ve-\bar\mu)\leq C\ve e^{-Ct}.
$$
Integrating over $(0,T)$ and using $\mathcal Y_\ve\geq0$, we get
$$
c\,e^{-CT}\int_0^TD(\mu_\ve-\bar\mu) dt\leq\mathcal Y_\ve(0)+C\ve\leq C(I_\ve+\ve)=O(\ve).
$$
However, by Proposition~\ref{prop:displaced}, the integral on the left-hand side is bounded below by $c\ve^{1/2}$, which is a contradiction for small $\ve$.
\end{proof}

\appendix

\section{Two initial layers}\label{app:layers}

In this appendix, we test two simpler comparison functionals on initial layers, namely $\mathcal Q_\ve$ in \eqref{A-functionals} and $R_\ve$ in Section~\ref{subsec:A-fixed}. For $e$ with zero mean, let
$$
\|e\|_{-1}=\|\nabla(-\Delta_N)^{-1}e\|_{L^2},
$$
where the Neumann inverse has zero mean. We show that the initial derivative of $\mathcal Q_\ve$ can stay bounded while $\|\nabla(\mu_\ve(0)-\bar\mu)\|_{L^2}^2$ is of order $\ve^{-1}$, and that the initial derivative of $R_\ve$ can be positive. In Section~\ref{subsec:A-optimized}, both examples are compared with the optimized comparison \eqref{Eeps}.

\subsection{A pointwise obstruction for the surface calibration}\label{subsec:A-obstruction}
Let $d\geq2$, $\Omega=B_{R_1}(0)$, $0<R_0<R_1$, $\Gamma=\pa B_{R_0}(0)$ and $U=1-2\cdot\mathbf 1_{B_{R_0}}$. We take the outer normal $n$ and $H=-\Div n=-(d-1)/R_0$. Then
$$
\Gamma_t=\Gamma,\quad \bar\mu=\sigma H=-\sigma(d-1)/R_0
$$
is a stationary solution of the Mullins--Sekerka flow. In a fixed tube, let $s(x)=|x|-R_0$ and $\xi=\eta(s)n$, extended smoothly by zero, where
\begin{align*}
0\leq\eta\leq1,\quad \eta(0)=1,\quad \eta'(0)=0,\quad 1-\eta(s)=O(s^2)\ \text{ near zero.}
\end{align*}
Let $\tilde s$ be a smooth truncated signed distance, which equals $s$ near $\Gamma$, has the sign of $s$, and is constant near the center and the outer boundary. We define
\begin{equation}\label{A-functionals}
\begin{aligned}
G_\ve(u)&=F_\ve(u)-\int_\Omega\xi\cdot\nabla\psi(u) dx,\quad \mathcal H_\ve(u)=\frac12\|u-U\|_{-1}^2,\\
\mathcal V_\ve(u)&=\int_\Omega\Big|\min\big\{1,\max\{0,\frac{u+1}2\}\big\}-\mathbf 1_{\Omega\setminus B_{R_0}}\Big|\,|\tilde s| dx,
\end{aligned}
\end{equation}
where $\mathcal H_\ve$ is only defined for data with the mass of $U$. For fixed $\lambda_1,\lambda_2\geq0$, let $\mathcal Q_\ve=G_\ve+\lambda_1\mathcal H_\ve+\lambda_2\mathcal V_\ve$.

\begin{proposition}\label{prop:A1}
There exist smooth initial data with exactly matched mass, satisfying all Neumann compatibility conditions, whose energy solutions have the initial regularity of Proposition~\ref{prop:B}, such that
\begin{align}\label{A-initial}
G_\ve(0)+\mathcal V_\ve(0)=O(\ve^2),\quad \mathcal H_\ve(0)=O(\ve^3),\quad F_\ve(u_\ve(0))\to c_0|\Gamma|,\quad |\mathcal Q_\ve'(0)|\leq C,
\end{align}
whereas
\begin{align}\label{A-diss}
\|\nabla(\mu_\ve(0)-\bar\mu)\|_{L^2}^2=\frac{4\sqrt2}{15\,\ve}\int_\Gamma H^2 dS+O(1).
\end{align}
Hence, if $r_\ve(0)$ is uniformly bounded, an inequality of the form
\begin{align}\label{A-ineq}
\mathcal Q_\ve'(t)+c\|\nabla(\mu_\ve-\bar\mu)\|_{L^2}^2\leq C\mathcal Q_\ve(t)+r_\ve(t)
\end{align}
with fixed $c>0$ and $C$ cannot hold for all these evolutions from $t=0$. This is still true if \eqref{A-ineq} is only assumed a.e.\ on a right neighborhood of zero where $r_\ve$ is bounded above by a constant independent of $\ve$.
\end{proposition}

\begin{proof}
\step{1}{Construction of the data}
Recall that $q(z)=\tanh(z/\sqrt2)$. Let $\zeta$ be a smooth cutoff with $0\leq\zeta\leq1$, which equals one near $s=0$, is positive in a slightly larger tube and vanishes outside it. For $h\in\R$, we define
\begin{align}\label{A-profile}
u_{\ve,h}=\zeta(s)\,q\big((s-h)/\ve\big)+(1-\zeta(s))\sgn s.
\end{align}
Then $u_{\ve,h}$ is smooth, takes values in $[-1,1]$, and is constant near the center and the outer boundary. If $|h|=O(\ve^2)$, then the cutoff errors and finitely many of their derivatives are exponentially small. By the oddness of $q(z)-\sgn z$ and the expansion of the radial Jacobian, we have
\begin{align*}
\int_\Omega(u_{\ve,0}-U) dx=O(\ve^2),\quad \pa_h\int_\Omega u_{\ve,h} dx=-\int_\Omega\frac{\zeta}{\ve}\,q'\big((s-h)/\ve\big) dx=-2|\Gamma|+o(1),
\end{align*}
where the second one holds uniformly for bounded $h/\ve^2$. So there is $h_\ve=O(\ve^2)$ such that
$$
\int_\Omega u_{\ve,h_\ve} dx=\int_\Omega U dx,
$$
and we set $u_\ve(0)=u_{\ve,h_\ve}$. By Proposition~\ref{prop:B}, the solution has a right derivative in $L^2$ at zero, and the chemical dissipation is continuous at zero. This is enough for the differentiations below.

\step{2}{The estimate of the initial errors}
In the core tube, let
$$
z=(s-h_\ve)/\ve,\quad \kappa(s)=\Delta s=(d-1)/(R_0+s).
$$
By $q''=W'(q)$ and the exact equipartition $q'=\sqrt{2W(q)}$, we have
\begin{align*}
G_\ve(0)=\int_\Omega\big(1-\eta(s)\big)\ve^{-1}\big(q'(z)\big)^2 dx+O(e^{-c/\ve})=O(\ve^2).
\end{align*}
Here and below, we decrease $c>0$ if necessary, so that the exponentially small terms absorb fixed powers of $\ve^{-1}$. By the same change of variables, one has
\begin{align*}
\mathcal V_\ve(0)=O(\ve^2),\quad F_\ve(u_\ve(0))\to c_0|\Gamma|,\quad \|u_\ve(0)-U\|_{L^1}=O(\ve).
\end{align*}
For the metric term, we denote $e(r)=u_\ve(0,r)-U(r)$ and
\begin{align*}
w(r)=r^{1-d}\int_0^r\rho^{d-1}e(\rho) d\rho=-r^{1-d}\int_r^{R_1}\rho^{d-1}e(\rho) d\rho,
\end{align*}
where the second equality follows from the exact mass matching. We use the first form for $r\leq R_0$ and the second one for $r\geq R_0$. Then by the exponential tails of the profile, we have
\begin{align*}
|w(r)|\leq C\ve\,e^{-c|r-R_0|/\ve}\ \text{ in the tube},\quad w=0\ \text{ outside the cutoff region.}
\end{align*}
Since $\pa_r(-\Delta_N)^{-1}e=-w$ for the radial Neumann solution, we get
$$
\mathcal H_\ve(0)=O(\ve^3),\quad \mathcal Q_\ve(0)=O(\ve^2).
$$

\step{3}{The dissipation and the derivative of $G_\ve$}
In the core, direct calculation gives
\begin{align}\label{A-mu}
\mu_\ve=-q'(z)\kappa(s),\quad \nabla\mu_\ve=-\big(\ve^{-1}q''(z)\kappa(s)+q'(z)\kappa'(s)\big)n.
\end{align}
As $\bar\mu$ is constant, we get \eqref{A-diss} from the tubular Jacobian, $h_\ve=O(\ve^2)$ and $\int_\R(q'')^2 dz=\frac{4\sqrt2}{15}$.

Next, let $h_\xi=\Div\xi=\eta\kappa+\eta'$. Recall from Proposition~\ref{prop:B} that $u(t)\to u(0)$ in $L^4$. Since
$$
|\psi'(a)-\psi'(b)|\leq C(|a|+|b|)|a-b|,
$$
the average of $\psi'$ on the segment from $u(0)$ to $u(t)$ converges to $\psi'(u(0))$ in $L^2$. Pairing it with the right difference quotient of $u$, which converges strongly in $L^2$, and using stationarity, we obtain
\begin{align*}
G_\ve'(0)=-\int_\Omega\nabla\mu_\ve\cdot\nabla\big(\mu_\ve+h_\xi\,\psi'(u_\ve)\big) dx.
\end{align*}
In the core, we have $\psi'(u_\ve)=q'(z)$, and then
\begin{align*}
\mu_\ve+h_\xi\,\psi'(u_\ve)=q'(z)\,\gamma(s),\quad \gamma(s)=\big(\eta(s)-1\big)\kappa(s)+\eta'(s).
\end{align*}
Since $\gamma(s)=O(s)$, $\gamma'(s)=O(1)$ and $|s|\leq C\ve(1+|z|)$, we have
$$
|\nabla(q'\gamma)|\leq\ve^{-1}|q''(z)||\gamma(s)|+|q'(z)||\gamma'(s)|\leq C(1+|z|)e^{-c|z|}.
$$
Integrating with $dx=J\,dS\,ds$ and $ds=\ve dz$, and using \eqref{A-mu}, we get
\begin{align*}
\|\nabla(q'\gamma)\|_{L^2}\leq C\ve^{1/2},\quad \|\nabla\mu_\ve\|_{L^2}\leq C\ve^{-1/2}.
\end{align*}
The cutoff contributions are negligible. Then by the Cauchy--Schwarz inequality, we obtain
$$
|G_\ve'(0)|\leq\|\nabla\mu_\ve\|_{L^2}\|\nabla(q'\gamma)\|_{L^2}+C\leq C.
$$

\step{4}{The derivatives of $\mathcal H_\ve$ and $\mathcal V_\ve$}
Since $u'(0+)=\Delta_N\mu_\ve(0)$ and $e=u_\ve(0)-U$ has zero mean, we have
\begin{align*}
\mathcal H_\ve'(0)=\big\langle\Delta_N\mu_\ve,(-\Delta_N)^{-1}e\big\rangle=-\int_\Omega e\,\mu_\ve dx=-\int_\Omega e(\mu_\ve-\bar\mu) dx,
\end{align*}
where we used that $\bar\mu$ is constant. Thus $|\mathcal H_\ve'(0)|\leq\|e\|_{L^1}\|\mu_\ve(0)\|_{L^\infty}=O(\ve)$. For $\mathcal V_\ve$, notice that the phase error has the sign $-\sgn s$ wherever it is nonzero, independently of $h_\ve$. Moreover,
$$
\pa_tu(0)=0\qquad\text{on open sets where }u_\ve(0)=\pm1.
$$
Since $\mathcal V_\ve$ is Lipschitz with respect to $u$ in $L^1$, replacing $u(t)$ by $u(0)+t\,\pa_tu(0)$ in the difference quotient of $\mathcal V_\ve$ only causes an error $o(1)$. Moreover, the boundary of the cutoff tube is a null set. Then we get by dominated convergence with the majorant $|\tilde s\,\pa_tu(0)|/2$ that
\begin{align*}
\mathcal V_\ve'(0)=-\frac12\int_\Omega\tilde s\,\Delta\mu_\ve dx=-\frac12\int_\Omega\mu_\ve\Delta\tilde s dx=O(\ve).
\end{align*}
Here both boundary terms vanish, and we used $\|\mu_\ve(0)\|_{L^1}=O(\ve)$ in the last estimate. This finishes the proof of \eqref{A-initial}.

\step{5}{Proof of the obstruction}
At $t=0$, it follows from \eqref{A-initial} and \eqref{A-diss} that
\begin{align*}
\mathcal Q_\ve'(0)+c\|\nabla(\mu_\ve(0)-\bar\mu)\|_{L^2}^2\geq\frac{c_*}{\ve}-C,
\end{align*}
while the right-hand side of \eqref{A-ineq} remains bounded, which is impossible for $\ve$ small.

It remains to consider the case that \eqref{A-ineq} holds only almost everywhere. For fixed $\ve$, integrating it over $(0,\delta)$ and dividing by $\delta$, we have
$$
\frac{\mathcal Q_\ve(\delta)-\mathcal Q_\ve(0)}\delta+\frac c\delta\int_0^\delta\|\nabla(\mu_\ve-\bar\mu)\|_{L^2}^2 dt\leq\frac C\delta\int_0^\delta\mathcal Q_\ve dt+\frac1\delta\int_0^\delta r_\ve dt.
$$
Then we let $\delta\downarrow0$. To justify this, we note that $u\in H^1(0,T;L^2(\Omega))$ by Proposition~\ref{prop:B}, so the solution is absolutely continuous in $L^2$ near zero. Thanks to
$$
|\psi(a)-\psi(b)|\leq C(1+a^2+b^2)|a-b|,
$$
the calibration pairing is Lipschitz in $L^2$ on $L^4$-bounded sets. Combining this with the energy identity and the Lipschitz volume term, we know that the relative functional is absolutely continuous. As $\delta\downarrow0$, the left-hand side converges to $\mathcal Q_\ve'(0)+c\|\nabla(\mu_\ve(0)-\bar\mu)\|_{L^2}^2$ by the right derivative and the continuity of the dissipation, while the right-hand side is bounded by $C\mathcal Q_\ve(0)+C'$ with $C'$ independent of $\ve$. This gives the same contradiction. Here the remainder need not be continuous.
\end{proof}

\begin{remark}\label{rem:A2}
The same initial layers can also be used to test the candidate
\begin{align*}
G_\ve(u)+\frac12\int_\Omega\big(|v_\ve|^2+|\nabla v_\ve|^2\big) dx,\quad v_\ve=-\mu_\ve.
\end{align*}
By \eqref{A-diss}, its value at $t=0$ satisfies
$$
\frac12\int_\Omega|\nabla v_\ve(0)|^2 dx=\frac12\|\nabla(\mu_\ve(0)-\bar\mu)\|_{L^2}^2\geq\frac c\ve,
$$
although $G_\ve(0)=O(\ve^2)$ and the initial masses agree. It does not help to subtract the constant $\bar\mu$ inside the norm. Hence this candidate is not comparable to the error in Theorem~\ref{thm:main1}. In contrast, the corrected gradient in \eqref{corrdiss} enters the time-integrated dissipation.
\end{remark}

\subsection{A fixed smooth comparison}\label{subsec:A-fixed}
For the stationary sphere in Proposition~\ref{prop:A1}, we define
\begin{align}\label{A-k}
k=\chi(s)\big(-\sigma\Div\xi+s\big)+\big(1-\chi(s)\big)\bar\mu
\end{align}
in the tube, and $k=\bar\mu$ elsewhere. Since $\Div\xi=-H$ on $\Gamma$ and $\bar\mu=\sigma H$, $k$ is smooth and radial, and $k=\bar\mu$ on $\Gamma$ and outside the tube. Let
$$
R_\ve=F_\ve(u)-F_*-\int_\Omega k(u-U) dx+A\ve.
$$
Although $k$ has the correct trace, the following proposition shows that the initial growth rate of $R_\ve$ can be positive with bounded initial dissipation.

\begin{proposition}\label{prop:A3}
Consider the stationary sphere in Proposition~\ref{prop:A1} and the function $k$ in \eqref{A-k}. Then there exist smooth Neumann data with exactly the mass of $U$ and $I_\ve=O(\ve)$ such that
\begin{align*}
R_\ve(0)=O(\ve),\quad \mu_\ve(0)\to\frac12(\bar\mu+k)\ \text{ in }H^1(\Omega),\quad R_\ve'(0+)\to\frac14D(k)>0.
\end{align*}
In particular, a bound $R_\ve'\leq CR_\ve+o(1)$ with an error uniform in time cannot hold.
\end{proposition}

\begin{proof}
\step{1}{Construction of the data}
Let
\begin{align*}
\kappa(s)=(d-1)/(R_0+s),\quad m=\bar\mu=-\sigma\kappa(0),\quad a=\frac14(m+k).
\end{align*}
Near $s=0$, we have $\Div\xi=\eta'+\eta\kappa$, and by \eqref{A-k},
$$
k=-\sigma\big(\eta'+\eta\kappa\big)+s.
$$
As $\eta(0)=1$, $\eta'(0)=0$, $\eta''(0)\leq0$ and $\kappa'(0)=-(d-1)/R_0^2$, it follows that
$$
k'(0)=1-\sigma\big(\eta''(0)+\kappa'(0)\big)=1+\sigma\Big(\frac{d-1}{R_0^2}-\eta''(0)\Big)\geq1,
$$
which implies $D(k)>0$. Let $u_{\ve,h}$ be given by \eqref{A-profile}, and
$$
u_\ve(0)=u_{\ve,h}+\ve a.
$$
At $h=0$, we have
$$
\int_\Omega\big(u_\ve(0)-U\big) dx=\ve\int_\Omega a dx+O(\ve^2).
$$
By the change of variables $z=(s-h)/\ve$, one has
$$
\pa_h\int_\Omega u_{\ve,h} dx=-\int_\Omega\frac\zeta\ve\,q'\Big(\frac{s-h}\ve\Big) dx=-2|\Gamma|+O(\ve)
$$
uniformly for $|h|\leq C'\ve$ with any fixed $C'$. Thus for $C'$ large, we can find $h=O(\ve)$ such that $u_\ve(0)$ has exactly the mass of $U$. Since the data are constant near $\pa\Omega$ and the center, Proposition~\ref{prop:B} applies. Using the tails of the profile and the tubular Jacobian, we get
\begin{align*}
\|u_{\ve,h}-U\|_{L^1}+\|W'(u_{\ve,h})\|_{L^1}=O(\ve),\quad \|\nabla u_{\ve,h}\|_{L^1}=O(1),\quad F_\ve(u_{\ve,h})=F_*+O(\ve).
\end{align*}
Then a Taylor expansion gives
\begin{align*}
F_\ve(u_\ve(0))-F_\ve(u_{\ve,h})=\int_\Omega W'(u_{\ve,h})\,a dx+O(\ve)=O(\ve).
\end{align*}
So the initial estimates hold.

\step{2}{The estimate of the initial potential}
Notice that $u_{\ve,h}=q(z)$ in the core. A direct computation gives
\begin{align*}
W''(q)-2=3(q^2-1),\quad q'=\frac{1-q^2}{\sqrt2},\quad \sigma=\frac{\sqrt2}3,
\end{align*}
which implies $\frac12(W''(q)-2)m=\kappa(0)q'$. Then it holds that
\begin{align*}
\mu_\ve(0)-2a=\big(\kappa(0)-\kappa(s)\big)q'+3(q^2-1)\big(a-\frac m2\big)+3\ve qa^2+\ve^2\big(a^3-\Delta a\big).
\end{align*}
Note that $\kappa(0)-\kappa(s)$ and $a-\frac m2$ vanish at $s=0$, and $|s|\leq C\ve(1+|z|)$. Then the first two terms and their gradients are bounded by $C(1+|z|)e^{-c|z|}$, and thus their $H^1$ norm is $O(\ve^{1/2})$. By $\|\nabla u_{\ve,h}\|_{L^2}=O(\ve^{-1/2})$, the last two terms satisfy the same bound. Outside the core, $u_{\ve,h}$ is a pure well up to exponentially small errors in three derivatives, and hence $\mu_\ve(0)-2a=O(\ve)$ in $H^1$ there. Therefore, we have
$$
\mu_\ve(0)\to2a=\frac12(m+k)\qquad\text{in }H^1(\Omega).
$$
By the right derivative and stationarity, one has
\begin{align*}
R_\ve'(0+)&=-D(\mu_\ve(0))+\int_\Omega\nabla k\cdot\nabla\mu_\ve(0) dx\\
&\to-\frac14D(k)+\frac12D(k)=\frac14D(k).
\end{align*}
Finally, averaging over shrinking right intervals, we see that an a.e.\ bound with a uniform error implies the same bound at zero.
\end{proof}

\subsection{Response of the optimized comparison}\label{subsec:A-optimized}
We compute the initial derivative of the optimized comparison \eqref{Eeps} for the data in Propositions~\ref{prop:A1} and \ref{prop:A3}. Here we use the cutoffs of Section~\ref{subsec:calibration}, $Y_t=\Id$ and $\cB=0$. By \eqref{Ieps} and the estimates for the profiles, we have
$$
\cX(0,u_\ve(0))=O(\ve)
$$
for both families. As $V=0$, by \eqref{Lg} and \eqref{PgF}, we have
$$
\cF(y,r)=\lambda\Big(jr^2+r\int_{-2b}^{2b}\chi w ds\Big),
$$
which is strictly convex in $r$. Thus the active height $g_t$ is unique. By compactness and the continuity of the objective, $g_t\to g_0$ uniformly as $t\downarrow0$, which implies $K_{g_t}\to K_{g_0}$ in $L^2$. Since the reference is stationary, comparing the minima at $0$ and $t$, we get
\begin{align*}
\int_\Omega\big(u(t)-u(0)\big)K_{g_t} dx&\leq\cP_{g_t}(t,e(t))-\cP_{g_0}(0,e(0))\\
&\leq\int_\Omega\big(u(t)-u(0)\big)K_{g_0} dx.
\end{align*}
Dividing by $t$ and letting $t\downarrow0$, by $u'(0+)=\Delta_N\mu_\ve(0)$ in $L^2(\Omega)$ (see Proposition~\ref{prop:B}), we have
$$
\lim_{t\downarrow0}\frac1t\Big(\min_{g\in\cA}\cP_g(t,e(t))-\min_{g\in\cA}\cP_g(0,e(0))\Big)=\int_\Omega\Delta_N\mu_\ve(0)\,K_{g_0} dx=-\int_\Omega\nabla\mu_\ve(0)\cdot\nabla K_{g_0} dx.
$$
Together with the energy identity, this gives
\begin{align*}
\cE'(0+)=-D(\mu_\ve(0))+\int_\Omega\nabla\mu_\ve(0)\cdot\nabla K_{g_0} dx,
\end{align*}
where $\|K_{g_0}-\bar\mu\|_{H^1}=O(\ve^{1/2})$ by \eqref{Kg-approx} with $\cB=0$ and $\bar\mu$ constant. For the first family, by \eqref{A-diss}, we have
$$
\ve\,\cE'(0+)=-\ve D(\mu_\ve(0))+O\big(\ve\|\nabla\mu_\ve(0)\|_{L^2}\|\nabla(K_{g_0}-\bar\mu)\|_{L^2}\big)\to-\frac{4\sqrt2}{15}\int_\Gamma H^2 dS.
$$
For the second family, since $\mu_\ve(0)\to\frac12(\bar\mu+k)$ in $H^1(\Omega)$, we have
$$
\cE'(0+)\to-D\Big(\frac12(\bar\mu+k)\Big)=-\frac14D(k).
$$
Hence, in both examples, the translated comparison keeps the initial dissipation. In the second example, it also reverses the sign of the initial derivative of the fixed comparison.

\section{Solutions at fixed interface thickness}\label{app:fixed}

In this appendix, we fix $\ve>0$, and the constants may depend on $\ve$. For polynomial potentials, the global existence for \eqref{CH} was proved by Elliott--Zheng \cite{EZ}. For completeness, we give a short proof for energy solutions in the form used above. Recall $X=H^1(\Omega)\cap L^4(\Omega)$, and let $A_N=-\Delta_N\colon H^1(\Omega)\to H^1(\Omega)'$. For $z\in H^1(\Omega)'$ with $\langle z,1\rangle=0$, let $A_N^{-1}z$ be the solution with zero mean, and
$$
\|z\|_{-1}=\|\nabla A_N^{-1}z\|_{L^2}.
$$
On such functionals, this norm is equivalent to the dual norm. Moreover, for $z\in H^1(\Omega)$ with $\mean{z}=0$, we have
$$
\|z\|_{L^2}^2=\int_\Omega\nabla A_N^{-1}z\cdot\nabla z dx\leq\|z\|_{-1}\|\nabla z\|_{L^2}.
$$

\begin{proposition}\label{prop:B}
Let $d\geq2$ and $u_0\in X$. Then \eqref{CH} has a unique energy solution with $u(0)=u_0$. Moreover, \eqref{EI} holds with equality, and
\begin{align*}
u\in C([0,T];X),\quad u\in L^2(0,T;H^2(\Omega)),\quad u^3\in L^2(\Omega\times(0,T)).
\end{align*}
In particular, the diffuse stress identity holds at a.e.\ time. If in addition $u_0$ is smooth and constant near $\pa\Omega$, then
\begin{align*}
u\in H^1(0,T;H^1(\Omega)),\quad \mu(t)\to\mu_0=-\ve\Delta u_0+\ve^{-1}W'(u_0)\ \text{ strongly in }H^1(\Omega)\text{ as }t\downarrow0
\end{align*}
for a suitable representative, and $u'(0+)=\Delta_N\mu_0$ in $L^2(\Omega)$.
\end{proposition}

\begin{proof}
\step{1}{Construction of the solution}
We use the minimizing movement scheme in the $H^{-1}$ metric \cite{AGS}. Let $h=T/N$ and $u^0=u_0$. For $k=1,\dots,N$, let $u^k$ be a minimizer of
\begin{align*}
F_\ve(z)+\frac1{2h}\|z-u^{k-1}\|_{-1}^2,\qquad z\in X,\ \mean{z}=\mean{u_0}.
\end{align*}
The existence of $u^k$ follows from the direct method. Indeed, since $W(z)\geq\frac18z^4-\frac14$, we have
$$
F_\ve(z)\geq\frac\ve2\|\nabla z\|_{L^2}^2+\frac1{8\ve}\|z\|_{L^4}^4-\frac{|\Omega|}{4\ve},
$$
so the sublevel sets are bounded in $X$. Moreover,
$$
\int_\Omega W(z) dx=\frac14\|z\|_{L^4}^4-\frac12\|z\|_{L^2}^2+\frac14|\Omega|,
$$
where the first term is weakly lower semicontinuous in $L^4$, and the second one is continuous in $L^2$. Let
\begin{align*}
d^k=\frac{u^k-u^{k-1}}h,\quad \mu^k=-A_N^{-1}d^k+\ve^{-1}\mean{W'(u^k)}.
\end{align*}
For $\phi\in X$, the first variation in the direction $\phi-\mean{\phi}$ gives
$$
\ve\int_\Omega\nabla u^k\cdot\nabla\phi dx+\frac1\ve\int_\Omega W'(u^k)\big(\phi-\mean{\phi}\big) dx+\int_\Omega A_N^{-1}d^k\,\phi dx=0,
$$
which implies
\begin{align*}
&d^k=-A_N\mu^k,\\
&\int_\Omega\mu^k\phi dx=\ve\int_\Omega\nabla u^k\cdot\nabla\phi dx+\frac1\ve\int_\Omega W'(u^k)\phi dx\qquad(\phi\in X).
\end{align*}
Comparing $u^k$ with $u^{k-1}$, we have
$$
F_\ve(u^k)+\frac h2\|d^k\|_{-1}^2\leq F_\ve(u^{k-1}).
$$
Since $D(\mu^i)=\|d^i\|_{-1}^2$, summing these inequalities from $1$ to $k$ gives
$$
F_\ve(u^k)+\frac h2\sum_{i=1}^kD(\mu^i)\leq F_\ve(u_0).
$$
In addition, by the $L^4$ bound of $u^k$, one has
$$
|\mean{\mu^k}|=\ve^{-1}|\mean{W'(u^k)}|\leq C\big(1+\|u^k\|_{L^4}^3\big)\leq C.
$$
For $t\in((k-1)h,kh]$, we set
$$
u_h(t)=u^{k-1}+\big(t-(k-1)h\big)d^k,\quad \bar u_h(t)=u^k,\quad \bar\mu_h(t)=\mu^k.
$$
Then by the above estimates and the Poincar\'e inequality, we have
$$
\sup_{0\leq t\leq T}\big(\|u_h(t)\|_X+\|\bar u_h(t)\|_X\big)+\int_0^T\big(\|u_h'\|_{-1}^2+\|\bar\mu_h\|_{H^1}^2\big) dt\leq C.
$$
By the interpolation inequality above, it holds that
$$
\|u_h(t)-u_h(t')\|_{L^2}^2\leq C\|u_h(t)-u_h(t')\|_{-1}\leq C|t-t'|^{1/2},\quad \|\bar u_h(t)-u_h(t)\|_{L^2}\leq Ch^{1/4}.
$$
As $H^1\hookrightarrow L^2$ is compact, by the Arzel\`a--Ascoli theorem, there exist a subsequence and a function $u$ such that
\begin{align*}
u_h\to u\ \text{ in }C([0,T];L^2(\Omega)),\quad \bar u_h\to u\ \text{ in }L^\infty(0,T;L^2(\Omega)),\quad \bar\mu_h\rightharpoonup\mu\ \text{ in }L^2(0,T;H^1(\Omega)),
\end{align*}
and $\bar u_h^3\rightharpoonup u^3$ in $L^{4/3}(\Omega\times(0,T))$. Passing to the limit in the discrete equations, we find that $(u,\mu)$ satisfies \eqref{weak} with $u(0)=u_0$. Moreover, $u(t)$ is bounded in $X$ for each $t$. Since $X$ is separable, there is a null set $\mathcal N\subset(0,T)$ such that for $t\notin\mathcal N$, both equations in \eqref{weak} hold at $t$ for all $\phi\in X$. We call such $t$ a regular time.

\step{2}{Spatial regularity and the stress identity}
Let $t$ be a regular time. Then the chemical relation reads
$$
-\ve^2\Delta_Nu+u^3=\ve\mu+u.
$$
Let $T_L$ be the truncation to $[-L,L]$. As $r\mapsto T_L(r^3)$ is Lipschitz, bounded and nondecreasing, we can take $\phi=T_L(u^3)$ and get
$$
\ve^2\int_\Omega\nabla u\cdot\nabla T_L(u^3) dx+\int_\Omega u^3T_L(u^3) dx=\int_\Omega(\ve\mu+u)T_L(u^3) dx.
$$
Here the first term is
$$
\ve^2\int_\Omega\nabla u\cdot\nabla T_L(u^3) dx=3\ve^2\int_{\{|u|^3<L\}}u^2|\nabla u|^2 dx\geq0,
$$
and $u^3T_L(u^3)\geq|T_L(u^3)|^2$. Then by the Cauchy--Schwarz inequality, we have
$$
\|T_L(u^3)\|_{L^2}\leq\|\ve\mu+u\|_{L^2}.
$$
Letting $L\to\infty$ and integrating in time, we get
$$
\int_0^T\|u^3\|_{L^2}^2 dt\leq\int_0^T\|\ve\mu+u\|_{L^2}^2 dt\leq C.
$$
Thus the chemical relation holds for all $\phi\in H^1(\Omega)$, and by the Neumann elliptic regularity,
$$
\|u\|_{H^2}\leq C\big(\|\ve\mu+u-u^3\|_{L^2}+\|u\|_{L^2}\big),
$$
which implies $u\in L^2(0,T;H^2(\Omega))$. At a.e.\ time, we have $u\in H^2(\Omega)$ and $u^3\in L^2(\Omega)$. Hence $\nabla W(u)=W'(u)\nabla u$ in $L^1$ by the chain rule for truncations of $u$, and the product rule for $\nabla u\otimes\nabla u$ gives
\begin{align*}
\Div\Big(\Big(\frac\ve2|\nabla u|^2+\frac1\ve W(u)\Big)\Id-\ve\nabla u\otimes\nabla u\Big)=\Big(-\ve\Delta u+\frac1\ve W'(u)\Big)\nabla u=\mu\nabla u
\end{align*}
in the sense of distributions. Similarly, by the $X$ bound, $\nabla\psi(u)=\sqrt{2W(u)}\,\nabla u$ in $L^1$ at every time.

\step{3}{Proof of the energy identity}
Let $r$ be a regular time, $z\in X$ with $\mean{z}=\mean{u_0}$, and $e=z-u(r)$. By the chemical relation, we have
$$
F_\ve(z)-F_\ve(u(r))-\langle e,\mu(r)\rangle=\frac\ve2\|\nabla e\|_{L^2}^2+\frac1\ve\int_\Omega\big(W(z)-W(u(r))-W'(u(r))e\big) dx.
$$
Since $W''\geq-1$ and
$$
\|e\|_{L^2}^2\leq\|e\|_{-1}\|\nabla e\|_{L^2}\leq\ve^2\|\nabla e\|_{L^2}^2+\frac1{4\ve^2}\|e\|_{-1}^2,
$$
we get
\begin{align}
F_\ve(z)-F_\ve(u(r))-\langle e,\mu(r)\rangle&\geq\frac\ve2\|\nabla e\|_{L^2}^2-\frac1{2\ve}\|e\|_{L^2}^2\notag\\
&\geq-\frac1{8\ve^3}\|e\|_{-1}^2.\label{B-convex}
\end{align}
Let $r$ and $r+h$ be regular times. Applying \eqref{B-convex} with $z=u(r+h)$ at $r$, and with $z=u(r)$ at $r+h$, we have
\begin{align*}
F_\ve(u(r+h))-F_\ve(u(r))&\geq\big\langle u(r+h)-u(r),\mu(r)\big\rangle-C\|u(r+h)-u(r)\|_{-1}^2,\\
F_\ve(u(r+h))-F_\ve(u(r))&\leq\big\langle u(r+h)-u(r),\mu(r+h)\big\rangle+C\|u(r+h)-u(r)\|_{-1}^2.
\end{align*}
Let $\vartheta\in C_c^\infty((0,T))$ be nonnegative. We multiply the above inequalities by $\vartheta(r)/h$ and integrate in $r$. For small $h$, the middle terms give
$$
\int_0^T\vartheta(r)\frac{F_\ve(u(r+h))-F_\ve(u(r))}h dr=\int_0^TF_\ve(u(r))\frac{\vartheta(r-h)-\vartheta(r)}h dr\to-\int_0^T\vartheta'F_\ve(u) dr.
$$
Since
\begin{align*}
\int_0^{T-h}\|u(r+h)-u(r)\|_{-1}^2 dr\leq h^2\int_0^T\|u'(r)\|_{-1}^2 dr,
\end{align*}
the error terms tend to zero. On interior intervals, the difference quotients converge to $u'$ in $L^2(H^1)'$, and the translates of $\mu$ converge in $L^2H^1$. Thus we get
$$
-\int_0^T\vartheta'F_\ve(u) dr=\int_0^T\vartheta\,\langle u',\mu\rangle dr=\int_0^T\vartheta\,\langle\Delta_N\mu,\mu\rangle dr=-\int_0^T\vartheta D(\mu) dr,
$$
i.e., $\frac{d}{dt}F_\ve(u)=-D(\mu)$ in the sense of distributions.
Let $E$ be the absolutely continuous representative of $F_\ve(u)$. For each $t$, we take intervals $I_\rho$ of length $\rho$ adjacent to $t$ on one side, and choose regular points $r\in I_\rho$ with
\begin{align*}
F_\ve(u(r))=E(r),\quad \|\mu(r)\|_{H^1}\leq(2/\rho)^{1/2}\|\mu\|_{L^2(I_\rho;H^1)}.
\end{align*}
Note that
\begin{align*}
\|u(t)-u(r)\|_{-1}\leq\rho^{1/2}\Big(\int_{I_\rho}\|u'\|_{-1}^2 dr\Big)^{1/2}.
\end{align*}
Taking $z=u(t)$ in \eqref{B-convex}, we get
\begin{align*}
F_\ve(u(t))&\geq E(r)+\big\langle u(t)-u(r),\mu(r)\big\rangle-\frac1{8\ve^3}\|u(t)-u(r)\|_{-1}^2\\
&\geq E(r)-\sqrt2\Big(\int_{I_\rho}\|u'\|_{-1}^2 dr\Big)^{1/2}\|\mu\|_{L^2(I_\rho;H^1)}-\frac\rho{8\ve^3}\int_{I_\rho}\|u'\|_{-1}^2 dr.
\end{align*}
Letting $\rho\to0$, we obtain $F_\ve(u(t))\geq E(t)$. On the other hand, the reverse inequality follows from lower semicontinuity in $X$ and continuity in $L^2$. Hence the energy identity holds on every interval. Finally, $u$ is weakly continuous in $X$, and
\begin{align*}
t\mapsto\frac\ve2\|\nabla u(t)\|_{L^2}^2+\frac1{4\ve}\|u(t)\|_{L^4}^4=F_\ve(u(t))+\frac1{2\ve}\|u(t)\|_{L^2}^2-\frac{|\Omega|}{4\ve}
\end{align*}
is continuous. By lower semicontinuity, both terms are continuous. Then $u\in C([0,T];X)$ follows from uniform convexity.

\step{4}{Stability and initial derivatives}
Let $v$ have the same mass and satisfy the chemical relation with a potential $\mu_v$, and $v'=-A_N\mu_v+g$, where $g\in L^2(0,T;H^1(\Omega)')$ has zero mean. Then $w=u-v$ satisfies $w'=-A_N(\mu-\mu_v)-g$. Testing with $A_N^{-1}w$ and using $W''\geq-1$, we have
\begin{align*}
\frac12\big(\|w\|_{-1}^2\big)'&=-\langle\mu-\mu_v,w\rangle-\langle g,A_N^{-1}w\rangle\\
&\leq-\ve\|\nabla w\|_{L^2}^2+\frac1\ve\|w\|_{L^2}^2+\|g\|_{-1}\|w\|_{-1}.
\end{align*}
As $\|w\|_{L^2}^2\leq\|w\|_{-1}\|\nabla w\|_{L^2}$, it follows that
\begin{align}\label{B-stab}
\frac12\big(\|w\|_{-1}^2\big)'+\frac\ve2\|\nabla w\|_{L^2}^2\leq C_\ve\|w\|_{-1}^2+\|g\|_{-1}\|w\|_{-1}.
\end{align}
For $g=0$, this implies uniqueness. Dividing \eqref{B-stab} by $(\|w\|_{-1}^2+\delta^2)^{1/2}$, integrating in time and letting $\delta\downarrow0$, we obtain
\begin{align}\label{B-stab2}
\|w(t)\|_{-1}\leq e^{C_\ve t}\Big(\|w(0)\|_{-1}+\int_0^t\|g(r)\|_{-1} dr\Big).
\end{align}
Now we assume that the data are smooth and constant near $\pa\Omega$. Let $u_1=\Delta_N\mu_0$ and $v(t)=u_0+tu_1$. Then $v$ preserves the mass and is constant near $\pa\Omega$, and its forcing is
$$
g=u_1+A_N\mu_v=A_N(\mu_v-\mu_0),\quad \|g\|_{-1}=\|\nabla(\mu_v-\mu_0)\|_{L^2}=O(t).
$$
By \eqref{B-stab2}, we have $\|u(t)-v(t)\|_{-1}=O(t^2)$. Since $\|\nabla(u(t)-v(t))\|_{L^2}=o(1)$, we get
$$
\|u(t)-v(t)\|_{L^2}^2\leq\|u(t)-v(t)\|_{-1}\|\nabla(u(t)-v(t))\|_{L^2}=o(t^2),
$$
which implies $(u(t)-u_0)/t\to u_1$ in $L^2(\Omega)$.

Next, we apply \eqref{B-stab} with $g=0$ to $u(\cdot+h)$ and $u$. Then $w_h=(u(\cdot+h)-u)/h$ satisfies
$$
\|w_h(t)\|_{-1}^2+\ve\int_0^t\|\nabla w_h(r)\|_{L^2}^2 dr\leq e^{2C_\ve t}\|w_h(0)\|_{-1}^2.
$$
Since $w_h(0)\to u_1$ in the mean-zero dual norm, by the Poincar\'e inequality, $w_h$ is bounded in $L^2(0,T-h;H^1(\Omega))$. Hence $u'\in L^2(0,T;H^1(\Omega))$, and for a.e.\ $t$, one has
\begin{align*}
\|\nabla\mu(t)\|_{L^2}=\|u'(t)\|_{-1}\leq e^{C_\ve t}\|u_1\|_{-1}=e^{C_\ve t}\|\nabla\mu_0\|_{L^2}.
\end{align*}
By the chemical relation and $u\in C([0,T];X)$, every weak $H^1$ limit of the potentials as $t\downarrow0$ is $\mu_0$, including its mean. Combining this with the above upper bound, we get the strong convergence in $H^1$. At exceptional times, we define the potential as a weak limit from regular times. By the same bound and weak compactness, such a limit exists, and it is uniquely determined by the chemical relation. This proves the initial continuity.
\end{proof}
\section*{Acknowledgements}
The author used ChatGPT (OpenAI) and Claude (Anthropic) to explore mathematical
ideas, to develop parts of the proofs and to prepare the
manuscript. The author takes
full responsibility for the content of this work.

\section*{Declarations}

\noindent\textbf{Funding.}
The author did not receive support from any organization
for the submitted work.

\medskip

\noindent\textbf{Conflicts of interest/Competing interests.}
The author declares that there are no competing interests.

\medskip

\noindent\textbf{Author contributions.}
The author is responsible for all aspects of this work,
including the mathematical analysis and the preparation
of the manuscript.

\medskip

\noindent\textbf{Data availability.}
No datasets were generated or analysed during this study.

\medskip

\noindent\textbf{Code availability.}
Not applicable.

\end{document}